\documentclass[10.5pt]{article}

\usepackage{mathrsfs}
\usepackage{bbm}
\usepackage[leqno]{amsmath}
\usepackage{amsfonts}
\usepackage{graphicx}

\usepackage{amsmath}
\usepackage{amssymb}
\usepackage{latexsym}
\usepackage{amsmath, amsfonts,amssymb, amsthm, euscript,makeidx,color,mathrsfs}

\usepackage{enumerate}

\usepackage{indentfirst}

\def\sqr#1#2{{\vcenter{\vbox{\hrule height.#2pt
              \hbox{\vrule width.#2pt height#1pt \kern#1pt \vrule width.#2pt}
              \hrule height.#2pt}}}}
\def\signed #1{{\unskip\nobreak\hfil\penalty50
              \hskip2em\hbox{}\nobreak\hfil#1
              \parfillskip=0pt \finalhyphendemerits=0 \par}}
\def\endpf{\signed {$\sqr69$}}

\def\3n{\negthinspace \negthinspace \negthinspace }
\def\2n{\negthinspace \negthinspace }
\def\1n{\negthinspace }

\def\dbA{\mathbb{A}}
\def\dbB{\mathbb{B}}

\def\dbE{\mathbb{E}}
\def\dbF{\mathbb{F}}

\def\dbH{\mathbb{H}}

\def\dbN{\mathbb{N}}

\def\dbP{\mathbb{P}}

\def\dbR{\mathbb{R}}
\def\dbS{\mathbb{S}}

\def\dbU{\mathbb{U}}
\def\dbV{\mathbb{V}}
\def\dbW{\mathbb{W}}

\def\sA{\mathscr{A}}

\def\sH{\mathscr{H}}

\def\sL{\mathscr{L}}

\def\sW{\mathscr{W}}

\def\={\buildrel \triangle \over =}

\def\ds{\displaystyle}

\def\ns{\noalign{\ss}}
\def\a{\alpha}
\def\b{\beta}
\def\g{\gamma}
\def\d{\delta}
\def\e{\varepsilon}
\def\z{\zeta}
\def\k{\kappa}
\def\l{\lambda}
\def\m{\mu}

\def\si{\sigma}

\def\f{\varphi}
\def\th{\theta}
\def\o{\omega}

\def\i{\infty}
\def\Th{\Theta}
\def\L{\Lambda}

\def\F{\Phi}
\def\O{\Omega}

\def\cA{{\cal A}}
\def\cB{{\cal B}}

\def\cF{{\cal F}}

\def\cH{{\cal H}}

\def\cL{{\cal L}}
\def\cM{{\cal M}}
\def\cN{{\cal N}}

\def\cS{{\cal S}}

\def\cU{{\cal U}}

\def\cY{{\cal Y}}
\def\cZ{{\cal Z}}

\def\no{\noindent}

\def\ss{\smallskip}
\def\ms{\medskip}

\def\q{\quad}
\def\qq{\qquad}

\def\liminf{\mathop{\underline{\rm lim}}}

\def\lan{\mathop{\langle}}
\def\ran{\mathop{\rangle}}

\def\esssup{\mathop{\rm esssup}}

\def\argmax{\mathop{\rm argmax}}%%

\def\h{\widehat}
\def\wt{\widetilde}

\def\cd{\cdot}
\def\cds{\cdots}

\def\ae{\hbox{\rm a.e.{ }}}

\def\tr{\hbox{\rm tr$\,$}}

\def\les{\leqslant}
\def\ges{\geqslant}

\def\({\Big (}
\def\){\Big )}
\def\[{\Big[}
\def\]{\Big]}
\def\bde{\begin{definition}}
\def\ede{\end{definition}}
\def\be{\begin{equation}}
\def\bel{\begin{equation}\label}
\def\ee{\end{equation}}
\def\bt{\begin{theorem}}
\def\et{\end{theorem}}
\def\bc{\begin{corollary}}
\def\ec{\end{corollary}}
\def\bl{\begin{lemma}}
\def\el{\end{lemma}}
\def\bp{\begin{proposition}}
\def\ep{\end{proposition}}
\def\bas{\begin{assumption}}
\def\eas{\end{assumption}}
\def\br{\begin{remark}}
\def\er{\end{remark}}
\def\ba{\begin{array}}
\def\ea{\end{array}}
\def\ed{\end{document}}

\def\square#1{\vbox{\hrule\hbox{\vrule height#1%
     \kern#1\vrule}\hrule}}
\def\rectangle#1#2{\vbox{\hrule\hbox{\vrule height#1%
     \kern#2\vrule}\hrule}}

\font\tenbb=msbm10 \font\sevenbb=msbm7 \font\fivebb=msbm5

\newfam\bbfam
\scriptscriptfont\bbfam=\fivebb \textfont\bbfam=\tenbb
\scriptfont\bbfam=\sevenbb

\newtheorem{lemma}{Lemma}[section]
\newtheorem{remark}{Remark}[section]
\newtheorem{example}{Example}[section]
\newtheorem{theorem}{Theorem}[section]
\newtheorem{corollary}{Corollary}[section]

\newtheorem{definition}{Definition}[section]
\newtheorem{proposition}{Proposition}[section]
\newtheorem{assumption}{Assumption}[section]
\makeatletter
   
   \@addtoreset{equation}{section}
\makeatother

\begin{document}

\title{Sobolev Weak Solutions for a Class of Hamilton--Jacobi--Bellman Equations with Obstacles\thanks{
This work was supported by the National Key R\&D Program of China (Nos.~2022YFA1006101), the NSF of Shandong Province (ZR2023ZD35), the
NSF of P.R. China (W251102, 12031009, 12371443, 12371445), and the Changbai Talent Program of Jilin Province.
%%
%Juan Li is supported by the  National Key R\&D Program
%of China (No. 2018YFA0703900),  National
%Natural Science Foundation   of   China (Nos. 12031009, 11871037), NSFC-RS (Nos. 11661130148; NA150344). Qingmeng Wei is supported by the National Key R\&D Program of China (No. 2023YFA1009002), the National
%Natural Science Foundation of China (No. 12371443), the Changbai Talent Program of Jilin Province. Qi Zhang is supported by National Key R\&D Program of China (No. 2022YFA1006101), National Natural Science Foundation of China (No. 12371445).
}
}
%, A Project of Shandong Province Higher Educational Science and Technology Program (No. J17KA162)

\author{Juan Li \\
%EndAName
{\small School of Mathematics and Statistics, Shandong University, Weihai,
Weihai 264209, P. R. China.}\\
{\small Research Center for Mathematics and Interdisciplinary Sciences, Shandong University,
Qingdao 266237, P. R. China.}\\
{\small \textit{E-mail: juanli@sdu.edu.cn}}\\
Qingmeng Wei{\thanks{Corresponding author.}}
\\
{\small School of Mathematics and Statistics, Northeast Normal University,
Changchun 130024, P. R. China.}\\
{\small \textit{E-mail: weiqm100@nenu.edu.cn}}\\
Qi Zhang$^\dagger$\\
{\small School of Mathematical Sciences, Fudan University,
Shanghai 200433, P. R. China}\\
{\small Laboratory of Mathematics for Nonlinear Science, Fudan University, Shanghai 200433, P. R. China}\\
{\small \textit{E-mail: qzh@fudan.edu.cn}}}
\date{\today} 
\maketitle

\begin{abstract}
We establish a Sobolev theory for a class of Hamilton--Jacobi--Bellman
(HJB) obstacle equations arising from stochastic recursive control problems
with reflection. Assuming that the diffusion coefficient is independent of
the control variable, we formulate a Sobolev weak solution as a pair
$(W,\kappa)$, where $W$ is a Sobolev function and $\kappa$ is a positive
Radon measure supported on the contact set. The measure $\kappa$ encodes
the effect of the obstacle in the Sobolev formulation.

Two main issues arise in establishing such a Sobolev characterization.
The first is to prove the Sobolev regularity of the value function in the
presence of both control optimization and reflection. The second is to
identify the positive Radon measure appearing in the Sobolev formulation
and to provide its probabilistic interpretation. To address the first issue,
we develop a two-step approximation scheme combining penalization of the
obstacle with smoothing of the penalized control problem, which yields the
Sobolev regularity of the value function. We further construct the associated
Radon measure as a weak limit of the penalization measures. To address the
second issue, we derive a BSDE representation of the value function and its
spatial gradient along stochastic flows. Under open-loop controls, the drift
becomes a random field, so the stochastic-flow analysis is carried out for
SDEs with random coefficients. The reflection component of the increasing
process in the resulting BSDE representation provides a probabilistic
characterization of $\kappa$, thereby identifying the correspondence between
reflection in the stochastic control problem and the contact measure in the
HJB obstacle equation. Finally, we prove that the solution pair $(W,\kappa)$
is unique within the class of Sobolev weak solutions satisfying the
stochastic-flow representation.
\end{abstract}


\section{Introduction}

We study the following Hamilton--Jacobi--Bellman (HJB) obstacle equation:
 \bel{HJB}\left\{
 \ba{ll}
 \ds\!\!\!\! \min\!\Big\{\!W(t,x)\!-\!h(t,x), -\frac{\partial}{\partial t}W(t,x)\!- \!\sup\limits_{u\in U} \dbH\big(t,x,(W ,\nabla_x W ,\!\nabla_x ^2W)(t,x) ,u \big)\!\Big\}\!=\!0, \ (t,x)\!\in\![0,T]\!\times\!\dbR^n,\!\\
\ns\ds\!\!\! \!  W (T,x)=\F(x),\q  x\in \dbR^n,
 \ea
 \right.\ee
where,  for $(t,x)\in[0,T]\times\dbR^n$, $u\in U,$
 \bel{H}
 \ba{ll}
 \ds \dbH\big(t,x, (W ,\nabla_x W ,\!\nabla_x ^2W)(t,x)  ,u\big)\! : =   \sL_t^{u}W(t,x) +\!f \big(t,x,W(t,x),\si^\top(t,x,u )\nabla_x W(t,x),u\big) ,\\
 \ns\ds  \sL_t^{u}W (t,x):=   \sum\limits_{i=1}^n b_i(t,x,u)\frac{\partial}{\partial x_i} W(t,x) +\frac 12\sum\limits_{i,j=1}^n(\si\si^\top)_{ij}(t,x,u)\frac{\partial^2}{\partial x_i\partial x_j} W(t,x)  .
 \ea
 \ee
Equation~\eqref{HJB}    arises naturally from stochastic recursive control problems with reflection; see, e.g.,
 \cite{KKPPQ-1997, WY-2008, BL-2011}.  Classical solvability of such equations typically relies on strong
regularity assumptions on the coefficients and data.   Such assumptions are often too restrictive in
applications, which motivates the use of weaker notions of solutions.
 Viscosity solutions provide a natural framework for fully nonlinear HJB
equations, as they do not require differentiability of the candidate
solution.
The notion was introduced by Crandall and Lions \cite{CL-1983} for first-order
Hamilton--Jacobi equations and subsequently developed for second-order
equations by Crandall, Ishii and Lions \cite{CIL-1992}. Probabilistic representations within this framework have been established
for a broad class of equations arising from stochastic control; see, e.g.,
\cite{Peng-1997, BL-2008, LW-2014, LW-2015, LLW-2020}. More specifically, consider the controlled state equation
 \be\label{SDE-1}\left\{\ba{ll}
 \ds\!\!\!   dX_s^{t,\z,u   }
=b\big(s,X_s^{t,\z,u   } ,u_s\big)\mathrm  ds
+\sigma \big(s,X_s^{t,\z,u   },u_s \big)\mathrm dB_s,\q s\in [t,T],\\
 \ds\!\!\!  X_t^{t,\z,u   }=\z\in L_{\cF_t}^2(\O;\dbR^n),
\ea\right.
\ee
together with the associated reflected backward stochastic differential equation (RBSDE)
  \be\label{RBSDE-1}\left\{\ba{ll}
 \ds\!\!\!  (Y^{t,\z,u },Z^{t,\z,u },K^{t,\z,u })\in \cS^2_\dbF(t,T;\dbR)\times \cM^2_\dbF(t,T;\dbR^n)\times \cA_{\dbF }^2(t,T;\dbR)  ;\\
 \ns\ds \!\!\!    Y_s^{t,\z,u }
\!=\!\F(X_T^{t,\z,u })\!+\!\int_s^Tf \big(r,X_r^{t,\z,u },Y_r^{t,\z,u },Z_r^{t,\z,u },u_r\big)\mathrm dr\!+\!K_T^{t,\z,u }\!-\!K_s^{t,\z,u } \!-\!\int_s^TZ_r^{t,\z,u }\mathrm dB_r,\   s\in [t,T],\!\!\\
\ns\ds\!\!\!   Y_s^{t,\z,u }\ges h(s,X_s^{t,\z,u }),\mbox{ a.s., for all } s\in[t,T],\\
\ns\ds \!\!\!    \int_t^T\big(Y_r^{t,\z,u }\!-\!h(r,X_r^{t,\z,u })\big)\mathrm dK_r^{t,\z,u }=0.
\ea\right.
\ee
The corresponding value function
\bel{VF}W(t,x)=\esssup\limits_{u(\cd)\in\cU_{t,T}}Y_t^{t,x,u}, \q (t,x)\in[0,T]\times\dbR^n,\ee
is   known to be the viscosity solution of the HJB obstacle equation   \eqref{HJB};  see \cite{WY-2008, BL-2011}.

%Another  kind of weak solutions is the Sobolev solution. Different from  viscosity solutions, the idea of Sobolev solutions is to transfer the derivative of  the solution function   to the test function by using the integration by parts formula.
%    Barles, Lesigne \cite{BL-1997}   were the first to      use the concept of Sobolev solutions  to relate  PDEs with BSDEs.
% Later, the framework of  Sobolev weak solutions was developed further when studying PDEs related with stochastic systems, such as stochastic PDEs related with backward doubly stochastic differential equations  (see, e.g., \cite{BM-2001, ZZ-2007}),   PDEs   related with (coupled) forward-backward stochastic differential equations  (refer   to   \cite{OT-2006, FWZ-2018,  WXY-2023}),
%   PDEs related with RBSDEs   (see \cite{BCFK-2002, MX-2008,  ON-2008,  MSZ-2015}) as well as (stochastic) HJB equations related with some stochastic  controlled  systems (see \cite{WWZ-2014, Qiu-2017,  MDST-2023}).
%However, the HJB equation  with obstacle \eqref{HJB}  has not been investigated   in this direction.
%A natural question is whether the value function $W(\cd,\cd)$ in \eqref{VF} solves  HJB equation \eqref{HJB}  in   the Sobolev sense.
%

A complementary weak framework is provided by Sobolev weak solutions.
In this setting, derivatives of the solution are understood in the weak
sense and are transferred to test functions through integration by parts.
Barles and Lesigne \cite{BL-1997} were among the first to connect Sobolev
solutions of PDEs with backward stochastic differential equations (BSDEs).
This approach has subsequently been developed in several directions,
including stochastic PDEs associated with backward doubly stochastic
differential equations \cite{BM-2001,ZZ-2007}, PDEs associated with
forward--backward stochastic differential equations
\cite{OT-2006,FWZ-2018,WXY-2023}, obstacle problems related to reflected
BSDEs \cite{BCFK-2002,MX-2008,ON-2008,MSZ-2015}, and HJB-type equations
arising from stochastic control \cite{WWZ-2014,Qiu-2017,MDST-2023}.
Despite these developments, a Sobolev characterization of the value
function for the HJB obstacle equation \eqref{HJB} has not yet been
established. This raises a natural question: does the value function $W$ in \eqref{VF},
already known to solve \eqref{HJB} in the viscosity sense, also admit a
Sobolev characterization?

 We give an affirmative answer under the assumption that the diffusion
coefficient $\sigma$ is independent of the control variable. This condition
is needed for the stochastic-flow argument employed in the present paper.
Indeed, if $\sigma$ depended on the open-loop control $u(\cdot)$, the inverse
flow $\widehat X^{t,x,u}$ would formally involve a backward stochastic
integral with integrand
$
\sigma(r,\widehat X_r^{t,x,u},u_r),
$
whose adaptedness with respect to the backward filtration is not clear for
a general open-loop control. When $\sigma=\sigma(t,x)$, the stochastic part
of the inverse-flow formula retains the standard form needed for the random
test-function argument.

Under this assumption, the control enters only through the drift. For a
fixed admissible open-loop control $u(\cdot)$, the drift
$
b(s,x,u_s(\omega))
$
becomes a random field, and hence the corresponding state equation is in
general no longer Markovian. Nevertheless, the spatial regularity
assumptions on $b$, imposed uniformly with respect to the control, allow us
to apply the theory of stochastic flows for SDEs with random coefficients;
see \cite{K-1982}. Consequently, stochastic-flow estimates and the random
test-function method remain applicable in the present controlled setting,
in the spirit of \cite{BM-2001,OT-2006}.
The case of control-dependent diffusion is not covered by the present
approach and appears to require a different formulation, for instance,
within a feedback-control framework.

The simultaneous presence of control optimization and the obstacle makes
the Sobolev formulation nonstandard. Motivated by the Sobolev theory of
obstacle problems \cite{MX-2008, MSZ-2015, MDST-2023}, we define a Sobolev weak solution of \eqref{HJB} as a pair $(W,\kappa)$,
where $W$ is a Sobolev function and $\kappa$ is a positive Radon measure on
$[0,T]\times\mathbb R^n$ supported on the contact set
$
\{(t,x): W(t,x)=h(t,x)\}.
$
Thus, the obstacle is represented in the weak formulation by an additional
measure-valued component.

There are two main issues in establishing this Sobolev characterization.
The first is to prove the Sobolev regularity of the value function $W$.
The second is to identify the positive Radon measure $\kappa$ appearing in
the weak formulation and to give its probabilistic interpretation.

We first address the Sobolev regularity of the value function through a
two-stage approximation scheme. We first penalize the obstacle and obtain a
family of standard recursive control problems with value functions
$\{W^k\}_{k\geq1}$. For each fixed $k$, we then smooth the penalized
coefficients and obtain value functions $\{W_m^k\}_{m\geq1}$ associated
with smooth control problems. The latter are classical solutions of the
corresponding HJB equations.
The key point is that both approximation procedures are stable in the
weighted Sobolev topology: for every fixed $k$,
$$
W_m^k \rightharpoonup W^k,
\qquad m\to\infty,
$$
and subsequently
$$
W^k \rightharpoonup W,
\qquad k\to\infty.
$$
Consequently, $W\in\mathcal W_x^1$. We emphasize that the stochastic-flow
argument is not needed for establishing this Sobolev regularity.

We then turn to the construction and probabilistic identification of the
measure $\kappa$. The penalization terms naturally generate a sequence of
positive measures. By establishing suitable uniform estimates and tightness,
we extract a limiting positive Radon measure $\kappa$ and show that
$(W,\kappa)$ satisfies the Sobolev formulation of the HJB obstacle equation.
The stochastic-flow method enters precisely at this stage. Using the
stochastic flow generated by the controlled state equation, we characterize
$$
W(s,X_s^{t,x,u})
\qquad\text{and}\qquad
\sigma^\top(s,X_s^{t,x,u})
\nabla_x W(s,X_s^{t,x,u})
$$
through a BSDE with an increasing process. The representation is first
established for the smooth approximations, then passed to the penalized
value functions, and finally to $W$. The limiting increasing process admits
a decomposition into a term associated with control optimization and a
reflection term. A change of variables along the stochastic flow links the
reflection term to the Radon measure $\kappa$, thereby providing a direct
probabilistic interpretation of the measure appearing in the Sobolev
formulation.

% In other hands,  as a part of
%  the Sobolev solution    of \eqref{HJB}  in the sense of Definition \ref{Def-weaksolution}, the probabilistic interpretation  of $W(\cd,\cd)$ is that it   is  the value function of stochastic recursive control problem.
%

%
%Thirdly, some ideas in Peng \cite{Peng-1999} about the Doob-Meyer's decomposition of $g$-supermartingale will be used in the existence of the weak solution.
%We make some adjustments of the results  in \cite{Peng-1999}   due to the Sobolev space is involved in our  framework.

The remainder of the paper is organized as follows.
Section~2 introduces the stochastic recursive control problem with reflection
and the two approximation schemes, and establishes the Sobolev regularity of
the value function.
Section~3 develops the stochastic-flow representation and the characterization
of the value functions through BSDEs with increasing processes.
In Section~4, we show that the value function $W$, together with a suitable
positive Radon measure $\kappa$, forms a Sobolev weak solution of the HJB
obstacle equation. We further establish a probabilistic characterization of
$\kappa$ and prove the uniqueness of the solution pair $(W,\kappa)$ in the
corresponding class. We conclude with an explicit one-dimensional example
illustrating the main results.

\section{Stochastic recursive control problems with reflection}

  Let $(\Omega, \mathcal{F}, \dbF, P) $ be a complete probability space,    which is endowed with a $n$-dimensional Brownian motion $B=\{B_{t}\}_{t\in[0, T]}$, and
  the natural filtration $\dbF=\{\mathcal{F}_{t}\}_{t\in[0, T]}$ generated by  $B$ and augmented with all $P$-null sets of $\mathcal{F}$, where $T>0$ is a fixed time horizon.
 For any $t\in[0,T]$, we also introduce $\dbF^t=\{\cF_s^t\}_{s\in [t,T]}$ with  $\cF_s^t=\sigma\{B_r-B_t,t\les r\les s\}\vee\cN$, where $\mathcal N$ denotes the collection of all $P$-null sets of $\mathcal F$.

Let   $H$ be a Hilbert space with the norm $\|\cd\|_{H}$ and the Borel $\si$-field $\sH$.  For any $s\in[0,T]$, we introduce the following spaces of random variables or stochastic processes.
\begin{itemize}
 \item $L_{\cF_s}^2(\O;H):=\Big\{\xi:\Omega\to H\mid \xi \mbox{ is } \cF_s/\sH\mbox{-measurable, and }\dbE\big[\|\xi\|_H^2\big]<\i\Big\}$;
   \item $ L^2(s,T;H):=\Big\{\phi:[s,T]\to H\mid \phi(\cdot)\mbox{ is } \cB[s,T]/\sH\mbox{-measurable, and }\int_s^T\|\phi(r)\|_H^2\,\mathrm dr<\i\Big\}$;
  \item $  \cS^2_\dbF(s,T;H):=\Big\{\phi:  [s,T]\times\O\to H\mid   \phi(\cd,\cd)  \mbox{ is  } \dbF  \mbox{-progressively measurable,}  $ $ \phi  \mbox{ has continuous paths,}$\\
           $\mbox{ } \hskip5.5cm \mbox{and }  \dbE\[\sup\limits_{r\in [s,T]}\|\phi(r)\|_H^2\]<\i \Big\} $;
  \item  $ \cM^2_\dbF(s,T;H):=\Big\{\phi:[s,T]\times\O\to H\mid      \phi(\cd,\cd)  \mbox{ is  } \dbF  \mbox{-progressively measurable,} $ $\mbox{and } \dbE\int_s^T\|\phi(r)\|_H^2\,\mathrm dr<\i \Big\}; $
\item $\cA_\dbF ^2(s,T;H) :=  \Big\{ \phi:[s,T]\times
\Omega\rightarrow H\mid \phi(\cd,\cd) \mbox{ is } \mathbb
F\mbox{-adapted, continuous, increasing, } \phi(s)=0,$

     $\ds\mbox{ }\hskip5.5cm\mbox{and } \dbE\|\phi(T)\|_H^2<\i  \Big\}; $
   \item $\ds\cU_{s,T}:=\big\{u:[s,T]\times\O\to U\mid     u(\cd,\cd)  \mbox{ is  } \dbF  \mbox{-progressively   measurable}\big\}, $ where $U\subset\dbR^{l}$ is   compact.
\end{itemize}

\ss

Let $q>\frac{n+2}{2} $  and set $
\rho(x)=C_q(1+|x|^2)^{-q}, $ $x\in\mathbb R^n,
 $
where $C_q>0$ is chosen such that
$ \ds
\int_{\mathbb R^n}\rho(x)dx=1.
$
Then $\rho(\cd)$ is positive and continuous, and
$ \ds
\int_{\mathbb R^n}|x|^2\rho(x)dx<\infty.
$

\ss

In the following, we introduce several function spaces that will be used in the study of
Sobolev weak solutions.
For $s\in[0,T]$ and  $p$, $k\in\dbN^+$ (the set of all the positive integers),
\begin{itemize}
   \item
$\ds L^{k}_{\rho}\left(\dbR^{n};H\right):=\Big\{u:\mathbb{R}^n\to H\,  \big|\, \|u\|_{L^{k}_\rho\left(\dbR^{n}; H\right)}=\[\int_{\dbR^{n}}\|u(x)\|_H^{k} \,\rho(x)  \mathrm dx\]^{\frac{1}{k}}<\i
\Big\} $,
which is in fact a weighted $L^{k}$-space;

% \item  $C ^k(\dbR^n;H)=\Big\{\phi:\mathbb{R}^n\to H\ \Big|
% \ba{ll} \phi(\cd) {\rm \ is\ continuously\ differentiable\ up\ to\ the \ } k {\rm \ order}, \!\!\\\
%{\rm with \ a\  compact \ support\  in\ } \dbR^n  \ea\Big\}$;

   \item $C^{1,\i}_c ([s,T]\times \dbR^n;H)=\Bigg\{\f:[s,T]\times\dbR^n\to H\ \Bigg|
   \ba{ll}\f(\cd,\cd) {\rm \  is\ continuously \ differentiable \ in \ }t,\\
   {\rm infinitely \ differentiable \ in \ }x,  {\rm with \ compact } \!\!\\
  {\rm support\ on \ }[s,T]\times \dbR^n  \ea \Bigg\}$;

  \item $C^{p,k}_{l,b}([s,T]\times  \dbR^n;H)=\Bigg\{\f:[s,T]\times \dbR^n\to H\ \Bigg|
  \ba{ll}\f(\cd,\cd) {\rm\ is \ bounded,\ }p , k {\rm\ times\ continuously  \ differentiable}\!\!\\
  {\rm   in \ }t , x,  \mbox{ resp.;   all partial derivatives up to the prescribed }\\
     \mbox{orders are bounded}\ea  \!\!\! \!\!\Bigg\}$;

%  \item  $D=\Big\{u: \dbR^{n} \to \dbR \Big| u \in L^{2}\left(\dbR^{n}, \rho(x) \mathrm dx\right) \text { and } \frac{\partial u}{\partial x_{i}} \in L^{2}\left(\dbR^{n}, \rho(x) \mathrm dx\right)\Big\}$, which is equipped with  the following norm
%%
%$$
%\|u\|_{D}:=\left[\int_{\dbR^{n}}|u(x)|^{2} \rho(x) \mathrm dx+\sum_{1 \les i \les n} \int_{\dbR^{n}}\left|\frac{\partial u}{\partial x_{i}}\right|^{2} \rho(x) \mathrm dx\right]^{\frac{1}{2}},
%$$ where $\frac{\partial u}{\partial x_{i}}$ is derivative with respect to $x$ in the weak sense.

\item $\sW_x^1 \!=\!\Big\{\f:[0,T]\times \dbR^{n} \to\dbR\,\Big|\, \f (\cd,\cd)\in L^2\big(0,T;L^{2}_\rho(\dbR^{n}; \dbR)\big),\  \nabla_x  \f (\cd,\cd)\in L^2\big(0,T;L^{2}_\rho (\dbR^{n};\dbR^n )\big)\Big\}$ equipped
with the norm
$$
\|\f(\cd,\cd)\|_{\sW_x^1}:=\Big[\int_0^T\int_{\dbR^{n}}\big( |\f(r,x)|^{2}+\left|  \nabla_x\f(r,x) \right|^{2}\big) \rho(x) \mathrm dx\mathrm dr\Big]^{\frac{1}{2}} .
$$

 \end{itemize}
When $H$ is the Euclidean space, we also  denote its  norm $\|\cd\|_H$ by  $|\cd|$  if  it  does not cause confusions.

In the following,   we shall formulate rigorously  the stochastic  control problem associated with   SDE \eqref{SDE-1} and  RBSDE \eqref{RBSDE-1} and study some useful   results related with.

\subsection{Formulation of the reflected  control problem}

%Let $U\subset\dbR^l$ be compact.
%For all $t\in[0,T]$, we   introduce the  admissible control  on $[t,T]$ as  $u:\Omega\times[t,T] \to U$ which is $\dbF$-progressively measurable. The set of all such controls on $[t,T]$ is denoted by $\cU_{t,T}$.  If $t=0$, we shall  use $\cU\equiv\cU_{0,T}$.
%

First, we assume the  involved mappings
 $$\ba{ll}
 b:[0,T]\times\dbR^n\times U \to\dbR^n,\q \si:[0,T]\times\dbR^n \times U \to\dbR^{n\times n},\\
 f:[0,T]\times\dbR^n\times\dbR\times\dbR^n\times U \to\dbR,\q \F:  \dbR^n\to\dbR, \q
  h:[0,T]\times \dbR^n\to\dbR,
 \ea$$
  to satisfy the following conditions.

\begin{description}
  \item[{\bf(A1)}] (i)    $b $ and $\si $   are bounded;

  \ (ii)   $b\big(\cd,\cd,u\big) $ and  $\si(\cd,\cd,u) $ are Lipschitz in $(t,x)\in [0,T]\times\dbR^n$, uniformly w.r.t. $u\in U$.

  \item[{\bf(A2)}]   (i) $f$, $\F$ and $h$ are bounded;

\  (ii) $f(\cd,\cd,\cd,\cd,u)$ and $h(\cd,\cd)$ are   Lipschitz  continuous in $(t,x,y,z)\in[0,T]\times \dbR^n\times\dbR\times\dbR^n$ and $(t,x)\in [0,T]\times  \dbR^n$, resp.,  uniformly  w.r.t.  $ u \in U $;

 \  (iii) for all  $(t,x,y,z)\in [0,T]\times\dbR^n\times \dbR\times\dbR^n$,  $ f(t,x,y,z,\cd)$ is continuous on $U$;

 \   (iv)  $\F(\cd)$ is  Lipschitz  continuous in  $ x \in\dbR^n $, and $\F(\cd)\ges h(T,\cd)$.
\end{description}

 \ms
 %
%
%   For any $(t,\z)\in[0,T]\times L_{\cF_t}^2(\O;\dbR^n)$, $u(\cd)\in\cU_{t,T}$,   we consider the following SDE
%   %
% \be\label{SDE-1}\left\{\ba{ll}
%\ns\ds\!\!\! dX_s^{t,\z,u   }
%=b\big(s,X_s^{t,\z,u   } ,u_s\big)ds
%+\sigma \big(s,X_s^{t,\z,u   },u_s \big)dB_s,\q s\in [t,T],\\
%%
%\ns\ds\!\!\! X_t^{t,\z,u   }=\z,
%%
%\ea\right.
%\ee
%and the following  RBSDE
%  \be\label{RBSDE-1}\left\{\ba{ll}
% \ns\ds\!\!\! (Y^{t,\z,u },Z^{t,\z,u })\in \cS^2_\dbF(t,T;\dbR^n)\times \cM^2_\dbF(t,T;\dbR^n),\q K_T^{t,\z,u }\in L_{\cF_T}^2(\O;\dbR);\\
% %
% \ns\ds \!\!\!   Y_s^{t,\z,u }
%\!=\!\F(X_T^{t,\z,u })\!+\!\int_s^Tf \big(r,X_r^{t,\z,u },Y_r^{t,\z,u },Z_r^{t,\z,u },u_r\big)\mathrm dr\!+\!K_T^{t,\z,u }\!-\!K_s^{t,\z,u } \!-\!\int_s^TZ_r^{t,\z,u }\mathrm dB_r,\ \! s\in [t,T],\\
%%
%\ns\ds\!\!\! Y_s^{t,\z,u }\ges h(s,X_s^{t,\z,u }),\mbox{ a.s., for any } s\in[t,T],\\
%%
%\ns\ds \!\!\! K^{t,\z,u }\mbox { is continuous and increasing, } K_t^{t,\z,u }=0,\ \int_t^T\big(Y_r^{t,\z,u }\!-\!h(r,X_r^{t,\z,u })\big)dK_r^{t,\z,u }=0.
%%
%\ea\right.
%\ee
%%
%%
It is classical that, under   {\bf(A1)},
for any $(t,\z)\in [0,T]\times L_{\cF_t}^2(\O;\dbR^n)$ and  $ u(\cd)  \in\cU_{t,T} $,  the state equation
 \eqref{SDE-1}   admits a unique  solution $  X^{t,\z,u } \in \cS^2_\dbF(t,T;\dbR^n)$, and    {\bf(A2)} guarantees    the existence of a unique triple   $(Y^{t,\z,u } ,Z^{t,\z,u } ,K^{t,\z,u } )$ satisfying  \eqref{RBSDE-1}. Moreover, the following useful estimates  hold, for   $(t,\z,\z')\in [0,T]\times L_{\cF_t}^2(\O;\dbR^n)\times L_{\cF_t}^2(\O;\dbR^n)$ and  $ u(\cd)  \in\cU_{t,T} $, $P$-a.s.
  \bel{est-1}
  \ba{ll}
  \ds{\rm(i)}\ \ \dbE\[\sup\limits_{s\in[t,T]}|X_s^{t,\z,u}|^2\mid \cF_t\]\les C (1+|\z|^2),\\
  \ns\ds{\rm(ii)} \  \dbE\[\sup\limits_{s\in[t,T]}|X_s^{t,\z,u}-X_s^{t,\z',u}|^2\mid \cF_t\]\les C|\z-\z'|^2,
  \ea\ee
  and
  \bel{est-2}
\ba{ll}
  \ds {\rm(i)}\   \  \dbE\[\sup\limits_{s\in[t,T]}|Y_s^{t,\z,u}|^2+\int_t^T\big(|Y_s^{t,\z,u}|^2+|Z_s^{t,\z,u}|^2)\,\mathrm ds\mid \cF_t\]\les C(1+|\z|^2),\\
  \ns\ds {\rm(ii)}\ \dbE\[\sup\limits_{s\in[t,T]}|Y_s^{t,\z,u}-Y_s^{t,\z',u}|^2+\int_t^T\big(|Y_s^{t,\z,u}-Y_s^{t,\z',u}|^2
  +|Z_s^{t,\z,u}-Z_s^{t,\z',u}|^2)\,\mathrm ds\mid \cF_t\]\les C|\z-\z'|^2.
 \ea
 \ee
The above  results are classical in the theory of SDEs and RBSDEs. For them,  we    refer, e.g.,   to \cite{YZ, KKPPQ-1997, WY-2008, BL-2011}.

Now we   define the cost   functional with the help of   RBSDE \eqref{RBSDE-1} as follows: for any $(t,x)\in[0,T]\times  \dbR^n$ and  $u(\cd)\in\cU_{t,T}$,
$$
   J(t,x,u (\cd)):=Y_t^{t,x,u  }.
$$
Note that, for any $(t,\z)\in[0,T]\times L_{\cF_t}^2(\O;\dbR^n)$, $u(\cd)\in\cU_{t,T}$, we also have $ J(t,\zeta;u(\cd))=Y_t^{t,\zeta,u}$ (refer   to   \cite{BL-2011}).
The stochastic  recursive control problem with reflection  denoted by  Problem  {\bf (C)}  consists in maximizing $J(t,x,u(\cd))$  over   $u(\cd)\in\cU_{t,T}$.  Then the associated value function  $W(t,x)$  is in fact that  defined in \eqref{VF}.  Moreover, if we   set   $\cU^t_{t,T}:=\big\{u(\cd)\in \cU_{t,T}\!\mid \! u_s \mbox{ is } \cF^t_s \mbox{-measurable, }  s\in[t,T]\big\}$,
  then
$$W (t,x)  =\sup\limits _{u(\cd)\in \cU^t_{t,T}
 } Y_t^{t,x,u},\q (t,x)\in [0,T]\times \dbR^n,$$
  which is classical in the theory of BSDEs.

%
%\begin{equation}\label{VF-1}
%  W(t,x):= \esssup\limits _{u(\cd)\in \cU_{t,T}
% }J(t,x,u (\cd)) ,\q (t,x)\in[0,T]\times \dbR^n.
%\end{equation}
% %
%

\ss
 The following result   is known   for  Problem {\bf (C)},  we   refer to  \cite{WY-2008, BL-2011, BHL-2012}.

\bl\label{Le-W-o}\sl Assume  {\bf (A1)} and {\bf (A2)}.

 (i) There exists a constant $C>0$ such that, for all $t\in[0,T]$, $x,x'\in  \dbR^n$,
$$
 |W(t,x)| \les C, \q  |W(t,x)-W(t,x')| \les C|x-x'|.
$$

 (ii) For all $\d\in(0,T)$, there exists a constant $C_\d>0$ such that, for all $t,t'\in[0,T-\d]$, $x \in  \dbR^n$,
 $$
   |W(t,x)-W(t',x)| \les C_\d|t-t'| .
$$

(iii)
 $W(\cd,\cd)$ is the  unique viscosity solution
  of the  HJB equation with obstacle  \eqref{HJB}  in $C_p([0,T]\times\dbR^n) $  (the space
of continuous real functions over  $[0,T]\times\dbR^n$  with
polynomial  growth).
%%
% \bel{HJB}\left\{
% \ba{ll}
% \ds\!\!\!\! \min\!\Big\{\!W(t,x)\!-\!h(t,x), -\frac{\partial}{\partial t}W(t,x)\!- \!\cH\big(t,x,W(t,x),\nabla_x W(t,x),\!\nabla_x ^2W(t,x)  \big)\!\Big\}\!=\!0, \\
% %
% \ns\ds\hskip 10cm  (t,x)\!\in\![0,T]\!\times\!\dbR^n,\!\\
% %_o
%\ns\ds\!\!\! \!  W (T,x)=\F(x),\q  x\in \dbR^n,
% %
% \ea
% \right.\ee
%with
%%
% \bel{cH}\left\{
% \ba{ll}
% \ds\!\!\! \!\cH\big(t,x, W(t,x),\!\nabla_x W(t,x),\!\nabla_x ^2W(t,x)  \big)\\
% %
% \ns\ds: = \!\sup\limits_{u\in U} \!\Big\{\!\sL_t^{u}W(t,x)  \! +\!f \big(t,x,W(t,x),\si^\top(t,x,u)\nabla_x W(t,x),u \big)\! \Big\},\!\!\!\!\!\! \\
% %
%  \ds \!\!\!\!\sL_t^uW(t,x)\!:   =\! \sum\limits_{i=1}^n b_i(t,x,u)\frac{\partial}{\partial x_i} W(t,x) +\frac 12\sum\limits_{i,j=1}^n(\si\si^\top)_{ij}(t,x,u)\frac{\partial^2}{\partial x_i\partial x_j} W(t,x).
% %
% \ea\right.
% \ee
%% (\cite{KKPPQ-1997, WY-2008, BL-2011}).

\el

\subsection{Penalization approximation of the reflected control problem} \label{Subsec-o-k}

For any   $k\in\dbN^+$,   $(t,x,y,z,u)\in[0,T]\times\dbR^n\times \dbR\times \dbR^n\times U$, and with the notation
 $$f^k\big(t,x,y,z,u\big) := f \big(t,x,y,z,u\big)+k\big(y-h(t,x)\big)^-,$$
we  consider  the following BSDE
  \be\label{BSDE-k} \ba{ll}
 \ds    Y_s^{k,t,x,u}
=\F(X_T^{t,x,u})+\int_s^Tf^k\big(r,X_r^{t,x,u},Y_r^{k,t,x,u},Z_r^{k,t,x,u},u_r\big)\,\mathrm dr
  -\int_s^TZ_r^{k,t,x,u}\,\mathrm  dB_r,\q s\in [t,T],
\ea
\ee
where $X^{t,x,u}$ satisfies \eqref{SDE-1} with $\z=x\in\dbR^n$ and $u(\cd)\in\cU_{t,T}$.
Clearly, for each fixed $k\in\mathbb N^+$,  the conditions {\bf(A1)} and {\bf(A2)} also guarantee  the existence and uniqueness of the solution of \eqref{BSDE-k}  and its  corresponding  estimate \eqref{est-2}.
Then,  with the state process $X^{t,x,u} $   and BSDE \eqref{BSDE-k}, we can formulate a family of stochastic recursive  control problems parameterized by $k\in\dbN^+$ (denoted by Problem  {\bf(C)$^{k}$}), whose value functions are  defined as
\be\label{W-k}  W^{k}(t,x):= \esssup\limits _{u(\cd)\in \cU_{t,T}
 } Y_t^{k,t,x,u} ,\q (t,x)\in [0,T]\times \dbR^n,\ k\in\dbN^+.\ee
It is standard that $W^k(\cdot,\cdot)$ is deterministic. Moreover, it can be
equivalently represented by
$$W^{k}(t,x)  =\sup\limits _{u(\cd)\in \cU^t_{t,T}
 } Y_t^{k,t,x,u},\q (t,x)\in [0,T]\times \dbR^n,\q k\in\dbN^+.$$
We point out that,   as  penalization   of  Problem {\bf (C)},    Problem {\bf (C)$^{k}$}  is in fact a  standard stochastic recursive  control problem for every  $k\in\dbN^+$, which has been well studied, such as \cite{Peng-1997, WY-2008, BL-2011, BHL-2012}, etc. Hence, by   applying the existing results,  we  present   directly   some   properties of $W^{k}(\cd,\cd)$ which are needed later.

\bl\label{W-k-pro-1}\sl
Suppose   {\bf(A1)} and {\bf(A2)} hold true.

(i) For all $(t,x)\in[0,T]\times \dbR^n$, and $u(\cd)\in\cU_{t,T}$, the sequence $\{Y_t^{k,t,x,u}\}_{k\in\dbN^+}$ is increasing and converges  pointwise   to $Y_t^{t,x,u}$, as $k\to\i$.

(ii) For all $(t,x)\in[0,T]\times \dbR^n$, $\{W^{k}(t,x)\}_{k\in\dbN^+}$ is increasing and converges  pointwise   to $W(t,x)$ in \eqref{VF}, as $k\to\i$.

 %(iii)  \textcolor[rgb]{1.00,0.00,0.00}{For all $k\in\dbN^+$, we have}
%%
%$$W^{k}(t,x) = \esssup\limits _{u(\cd)\in \cU_{t,T}
% } Y_t^{k,t,x,u}=\sup\limits _{u(\cd)\in \cU^t_{t,T}
% } Y_t^{k,t,x,u},\q (t,x)\in [0,T]\times \dbR^n,$$
%%
%where  $\cU^t_{t,T}:=\big\{u(\cd)\in \cU_{t,T}\!\mid \! u_s \mbox{ is } \cF^t_s \mbox{-measurable}, \mbox{ }  s\in[t,T]\big\}$.

(iii)  For all $k\in\dbN^+$,  $W^{k}(\cd,\cd)$ in \eqref{W-k} is bounded, uniformly w.r.t. $k\in\dbN^+$. Moreover,   there exists   some constant $C>0$ such that, for all $k\in\dbN^+$, $t\in [0,T]$,  $x  ,x'\in \dbR^n$,
\bel{W-k-o-Lip}  |W^{k}(t,x)-W^{k}(t,x')|\les C|x -x'|. \ee

(iv)  For all $\d\in(0,T)$, there exists   some constant  $C_\d>0$ such that, for all $k\in\dbN^+$, $t,t'\in [0,T-\d]$,  $x   \in \dbR^n$,
$$ |W^{k}(t,x)-W^{k}(t',x)|\les C_\d|t-t'|. $$
%
%ㄗRefer to Buckdahn-Huang-Li-2012-Theorem 2.2)

%{\color{red}????If the following  additional condition
%\begin{description}
%  \item[\bf(A3)] For any  $(x,y,z)\in\dbR^n\times\dbR\times\dbR^n$ and  ${u}\in U$,  $f\big(\cd,x,y,z,u\big)$ and $h(\cd,x)$ are   continuously   differentiable   in $t\in[0,T]$, and $f$ and $h$ as well as  their derivatives are bounded;
%
%\end{description}
% %
% holds,  for all $\d >0$,  there exists   constants $  C_\d>0$ such that, for any $k\in\dbN^+$,   $t_1,t_2\in [0,T-\d]$, $x \in \dbR^n$,
%$ |W^{k}(t_1,x)-W^{k}(t_2,x)|\les C_\d |t_1-t_2|. $
%}

(v) For each $k\in\dbN^+$, $W^{k}(\cd,\cd)$ is the unique viscosity solution
in $C_p([0,T]\times\dbR^n) $ of the following  HJB equation without obstacle,
$$\left\{
 \ba{ll}
 \ds\!\!\!\! \frac{\partial}{\partial t}W^{k}(t,x) + \sup\limits_{{u}\in U} \dbH^k\big(t,x,( W^{k},\nabla_x W^{k},\nabla_x ^2 W^{k})(t,x) ,u \big)   = 0,\q (t,x)\!\in [0,T]\!\times \dbR^n,\!\!\\
\ns\ds \!\!\!\!   W^k (T,x)=\F(x),\q  x\in \dbR^n,
 \ea
 \right.$$
 where, for $k\in\dbN^+$, $(t,x)\in[0,T]\times\dbR^n$ and $u\in U$,
$$ \ba{ll}
 \ds \dbH^k\big(t,x, ( W^{k},\nabla_x W^{k},\nabla_x ^2 W^{k})(t,x) ,u \big) := \sL_t^{u}W^{k}(t,x)  \! +\!f ^k \big(t,x,W^{k}(t,x),\si^\top(t,x,u)\nabla_x W^{k}(t,x),u\big)  .
 \ea$$

\el
 %
% The details  are   referred to Proposition 2.1 Theorem 2.2 and Lemma 2.3 in \cite{BHL-2012}.

\subsection{Smoothing approximation of the penalized control problem}  \label{Subsec-o-k-m}

In this subsection, for every $k\in\dbN^+$, we   construct  a smooth sequence to approximate the value function  $W^{k}(\cd,\cd)$. For this, we introduce  the mollifier $K_d$  as
 $$K_d(x)=\left\{\ba{ll}
 \ds\!\! \! C_d\exp\(-\frac1{1-|x|^2}\),\q |x|<1,\\
\ns\ds\!\! \!  0,\qq\qq\qq\qq\q\ \  |x|\ges 1,
\ea\right.$$
 where $C_d$ is the constant chosen such that $\ds\int_{\dbR^d}K_d(x)\,\mathrm dx=1$.  For all $m>0$, put $K_d^m(x):=m^dK_d(mx)$. Let  $\phi:\dbR^n\to\dbR$ be a H\"{o}lder-continuous function with exponent $\g\in (0,1)$.  For every  $m>0$, we define
$$ \phi_m(x):=\int_{\dbR^n}K_d^m(x-x')\phi(x')\,\mathrm dx',\q x\in\dbR^n.$$
It is well known that  $\phi_m(\cd)$ is a $C^\i$ function and H\"{o}lder-continuous   with exponent $\g$. Moreover, $\phi_m\to\phi$ uniformly on $\dbR^n$ as $m\to\i$.  Similarly,  for the functions $h$, $\F$, $\{f^k\}_{k\in\dbN^+}$ satisfying {\bf(A2)}, and for every $m\in\dbN^+$,  we  define
$$\ba{ll}
 \ds \F_m(x):=\int_{\dbR^n} K_n^m(x-x')\F(x')\,\mathrm dx',\\
%
%\ns\ds h_m(r,x):=\int_{\dbR^n} K_n^m(x-x') h (r,x')\,\mathrm dx',  \\
%
%
%\ns\ds b_{m}\big(r,x,u\big)=\int_{\dbR^n}K_n^m(x-x')b^{u}\big(r,x',u ) \mathrm  dx',\\
%%%
%\ns\ds \si_{m}(r,x,u)=\int_{\dbR^n}K_n^m(x-x')\si (r,x',u )d\mathrm x',\\
%%
\ns\ds f _{m}^k(r,\chi,u):
=\int_{\dbR^{n+1+n}  }K_{2n+1}^m(\chi-\chi') f^k(r,\chi',u)\,\mathrm d\chi' ,
%
%\ns\ds\qq =\int_{\dbR^{n+1+d}  }K_{n+1+d}^m(\chi-\chi') f(r,\chi',u)d\chi'+k\int_{\dbR^{n+1}  }K_{n}^m(x-x')K_{1}^m(y-y')  (y'-h(s,x'))^-dx'dy',
\ea$$
where $\chi=(x,y,z)  \in \dbR^n\times\dbR\times \dbR^n$, $r\in[0,T]$ and $u\in U$.

\br\label{Re-fmk-conv}\sl

It is classical that, for each fixed $k\in\dbN^+$, $r\in[0,T]$ and
$u\in U$, the function $f_m^k(r,\cdot,u)$ is $C^\infty$ in
$\chi=(x,y,z)\in\dbR^n\times\dbR\times\dbR^n$, while
$\F_m(\cdot)$ is $C^\infty$ in the spatial variable. Moreover,
$$
|\F_m(x)-\F(x)|
+|f_m^k(r,\chi,u)-f^k(r,\chi,u)|
\les \frac{C_k}{m},
$$
where $C_k$ is independent of $m$, but may depend on $k$ and on the
Lipschitz constants of $f,h$ and $\F$. Thus,
$
\big(f_m^k(r,\cdot,u), \F_m(\cdot)\big)
\longrightarrow
\big(f^k(r,\cdot,u), \F(\cdot)\big)
$
uniformly as $m\to\infty$.

Furthermore, for each fixed $k\in\dbN^+$, the functions $f_m^k$ are globally
Lipschitz in $(x,y,z)$, with Lipschitz constants independent of $m$, and have
at most linear growth in $(y,z)$, uniformly in $(r,x,u)$ and $m$.
The functions $h_m$ and $\F_m$ remain bounded and Lipschitz uniformly in $m$.
 \er

 %

%
%$$\ba{ll}
%%
%\ns\ds |b^{{u},\mathbbm{v},m}(r,x_1)- b^{{u},\mathbbm{v},m}(r,x_2)| =\Big|\int_{\dbR^n}K_n^m(x_1-x')b^{{u},\mathbbm{v}}(r,x')dx'-\int_{\dbR^n}K_n^m(x_2-x')b^{{u},\mathbbm{v}}(r,x')dx'\Big| \\
%%
%\ns\ds=\Big|\int_{\dbR^n}K_n^m(x)b^{{u},\mathbbm{v}}(r,x_1-x)dx-\int_{\dbR^n}K_n^m(x)b^{{u},\mathbbm{v}}(r,x_2-x)dx\Big|
%%
%\\
%%
%\ns\ds\les \int_{\dbR^n} |K_n^m(x)|b^{{u},\mathbbm{v}}(r,x_1-x)-b^{{u},\mathbbm{v}}(r,x_2-x)  |dx \les L | x_1- x_2 |.
%%
%\ea$$
%

%
%
%\bl\sl
%$(b_{m},\si_{m},f_{m}^k,h^m)_{m\ges 1}$ are Lipschitz with respect to $(x,u)\in\dbR^n\times\dbR^{m_1}\times \dbR^{m_2}$ and  $C^\i$ smooth functions such that for any $t\in[0,T]$, $x\in\dbR^n$ and $(u)\in \dbU\times \dbV$, $(b^{{u}}_{m},\si^{{u}}_{m},f^k_{m},h_m)\to(b^{{u}},\si^{{u}},f^k,h)$ as $m\to\i$.
%
%\el
%
%\begin{proof}
%%
%$$\ba{ll}
%%
%\ns\ds |b^{{u}}_{m}(r,x_1)- b^{{u}}_{m}(r,x_2)| \\
%%
%\ns\ds=\Big|\int_{\dbR^n }K_n^m(x_1-x') b^{{u}}(r,x' )dx' -\int_{\dbR^n }K_n^m(x_2-x') b^{{u}}(r,x' )dx'\Big| \\
%%
%\ns\ds=\Big|\int_{\dbR^n}K_n^m(x)b^{{u}} (r,x_1-x )dx  -\int_{\dbR^n}K_n^m(x)b^{{u}} (r,x_2-x )dx \Big|
%%
%\\
%%
%\ns\ds\les \int_{\dbR^n} K_n^m(x) |b (r,x_1-x,{u}(x_1-x) )-b (r,x_2-x,{u}(x_2-x)) |dx \\
%%
%\ns\ds \les L  | x_1- x_2 | .
%%
%\ea$$
%%
%\end{proof}
%

For any $(t,x)\in[0,T]\times \dbR^n$, ${u}(\cd)\in\cU_{t,T}$  and $m,k\in\dbN^+$, let us consider  the following BSDE with the smooth coefficients $(\Phi_m,f_m^k)$,
  \be\label{BSDE-k-m}
 \ds   Y_s^{k,m,t,x,u}
=\F_m(X^{t,x,u}_T)+\int_s^T\! f^{k}_m\big(r,X_r^{t,x,u},Y_r^{k,m,t,x,u},Z_r^{k,m,t,x,u},u_r\big)\mathrm dr -\int_s^T\!Z_r^{k,m,t,x,u}\mathrm dB_r,\  s\in [t,T].
\ee
For every $m,k\in\dbN^+$, combining   \eqref{SDE-1} with $\z=x\in\dbR^n$, we can  formulate  Problem {\bf (C)$_m^{k}$} whose   value function is introduced as
\bel{W-km} W^{k}_{m} (t,x):= \esssup\limits _{u(\cd)\in \cU_{t,T}} Y^{k,m,t,x,u}_t ,\q (t,x)\in[0,T]\times \dbR^n.\ee
We remark that, under  {\bf(A1)} and {\bf (A2)}, for any $m,k\in\dbN^+$, $(t,x)\in[0,T]\times\dbR^n$, $u(\cd)\in\cU_{t,T}$,    BSDE \eqref{BSDE-k-m} has a unique solution $(Y^{k,m,t,x,u},Z^{k,m,t,x,u})\in \cS_\dbF^2(t,T; \dbR) \times \cM_\dbF^2(t,T; \dbR^n )$   and the corresponding estimate \eqref{est-2} holds. So, for all $k,m\in\dbN^+$, Problem {\bf (C)$_m^{k}$} is well formulated.
 Similarly, for all $k,m\in\dbN^+$, we   have
\bel{U=U^t} W^{k}_{m} (t,x) =\sup\limits _{u(\cd)\in \cU^t_{t,T}} Y^{k,m,t,x,u}_t ,\q (t,x)\in[0,T]\times \dbR^n.\ee

Taking into account Remark \ref{Re-fmk-conv}, we get the following result for $W^{k}_{m} (\cd,\cd)$,   refer   to \cite{Peng-1997, BL-2008, BHL-2012}.

\bl\label{W-m-k-de-b1}
\sl Let {\bf(A1)}  and  {\bf (A2)} hold. Then, for each fixed $k\in\dbN^+$, the following assertions hold.

  (i)   There exists a constant  $C_k>0$ independent of $m$ such that, for all $m\in\dbN^+$,   $t\in [0,T]$,  $x  ,x'\in \dbR^n$,
$$
 |W^{k}_{m}(t,x)| \les C_k, \q  |W^{k}_{m}(t,x)-W^{k}_{m}(t,x')| \les C_k|x-x'|;
$$

  (ii)    For all $\d\in(0,T)$,  there exists a constant $C_{\d,k}>0$ independent of $m$ such that, for all $m\in\dbN^+$,  $t, t'\in [0,T-\d]$,  $x  \in \dbR^n$,
$$
    |W^{k}_{m}(t,x)-W^{k}_{m}(t',x)| \les C_{\d,k}|t-t'| .
$$

\el

In order to obtain the classical regularity of the smooth approximating
HJB equations and to study the Sobolev solution later, we impose the strengthened regularity condition on  $b$ and $\sigma$.

\medskip

\begin{description}
  \item[{\bf (A1$'$)}] For all $(t,x)\in[0,T]\times\dbR^n$, $  b(t,x,\cd)
$ and $  \si(t,x,\cd)
$
are continuous in $u\in U$. Moreover, for every fixed $u\in U$,
$$
b(\cdot,\cdot,u)\in C_{l,b}^{1,3}([0,T]\times\mathbb R^n;\mathbb R^n),
\qquad
\sigma(\cdot,\cdot,u)\in C_{l,b}^{1,3}([0,T]\times\mathbb R^n;\mathbb R^{n\times n}),
$$
and the corresponding $C_{l,b}^{1,3}$-norms are bounded uniformly with respect to $u\in U$.
%
%There exists a constant $L>0$ such that
%$$
%\sup_{(t,x,u)\in[0,T]\times\mathbb R^n\times U}
%\sum_{|\alpha|\les 3}|D_x^\alpha b(t,x,u)|
%+
%\sup_{(t,x,u)\in[0,T]\times\mathbb R^n\times U}
%\sum_{|\alpha|\les 3}|D_x^\alpha \sigma(t,x,u)|
%\les L,
%$$
%and
%$$
%\sup_{(t,x,u)\in[0,T]\times\mathbb R^n\times U}
%|\partial_t b(t,x,u)|
%+
%\sup_{(t,x,u)\in[0,T]\times\mathbb R^n\times U}
%|\partial_t\sigma(t,x,u)|
%\les L.
%$$
\end{description}

\medskip

The  following non-degeneracy condition is also needed.

\begin{description}
\item[{\bf(ND)}] There exists a constant   $\l_0  >0$ such that, for all $(t,x )\in[0,T]\times\dbR^n$, $u\in U$ and $\xi\in\dbR^n$,
 $$ \sum\limits_{i,j=1}^n a_{ij} (t,x,u )\xi_i\xi_j\ges \l_0 |\xi|^2,$$
where $a(t,x,u):= \frac12 \si\si^\top   (t,x,u )$, $(t,x,u )\in[0,T]\times\dbR^n\times U$.

 \end{description}

It is clear that \textbf{(A1$'$)} is stronger than \textbf{(A1)}. Hence all the
results obtained above under \textbf{(A1)} and \textbf{(A2)} remain valid
under \textbf{(A1$'$)} and \textbf{(A2)}. In the sequel, we shall work under
\textbf{(A1$'$)} instead of \textbf{(A1)}.

\ss

Next,  for all $m,k\in\dbN^+$,  we  establish the following  result for $W^{k}_{m} (\cd,\cd)$.

\bl\label{Classical-W-mk}\sl Suppose {\bf(A1$'$)}, {\bf (A2)} and  {\bf(ND)}
hold.
Then, for all  $m,k\in\dbN^+$,
$W^{k}_{m} (\cd,\cd)$ defined in \eqref{W-km} is in $    C^{1,2}_b ([0,T]\times\dbR^n;\dbR)$ and  it is the unique  classical solution of the  following HJB  equation
\bel{HJB-mk}\left\{
 \ba{ll}
 \ds \!\!\!  \frac{\partial}{\partial t}W^{k}_{m} (t,x)+\sup\limits_{{u}\in U}\dbH_m^k\big(t,x,  (W^{k}_{m}   ,\nabla_x  W^{k}_{m}    , \nabla_x ^2 W^{k}_{m}) (t,x),u \big) =0,\q(t,x)\in[0,T]\times\dbR^n,\!\!\\
\ns\ds  \!\!\!  W^{k}_{m} (T,x)=\F_m(x),\q  x\in \dbR^n ,
 \ea
 \right.\ee
where $$ \ba{ll}\dbH_m^k\big(t,x,  (W^{k}_{m}   ,\nabla_x  W^{k}_{m}    , \nabla_x ^2 W^{k}_{m})  (t,x) ,u\big)\\
\ns\ds:=\mathscr{L}_t^u W^{k}_{m} (t,x)+f^{k}_{m} \big(t,x,W^{k}_{m} (t,x),\si^\top (t,x ,u)\nabla_x W^{k}_{m} (t,x),u\big).\ea$$

\el

\begin{proof} Fix $m,k\in\dbN^+$.
 For the   controlled FBSDE system \eqref{SDE-1} with $\z=x\in\dbR^n$ and  \eqref{BSDE-k-m}, by using classical results on control problems  (such as \cite{Peng-1997}),    we know that under {\bf(A1$'$)}-{\bf (A2)}, $  W^{k}_{m} (\cd,\cd) $  defined in \eqref{W-km} is the unique viscosity solution of  HJB equation \eqref{HJB-mk}  in  $C_p([0,T]\times\dbR^n)$.

On the other hand,  due to a result by Krylov \cite{Krylov-1987}, see, e.g., Theorem 6.4.3, or  Theorem 4.2 in  Fleming, Soner \cite{FS}, under {\bf(A1$'$)}, {\bf (A2)} and {\bf(ND)}, we know the HJB equation \eqref{HJB-mk} admits a unique classical solution in $    C^{1,2}_b ([0,T]\times\dbR^n;\dbR)\cap C_p([0,T]\times\dbR^n)$, which is, of course also a      viscosity solution. Therefore,  the uniqueness of the viscosity solution  of \eqref{HJB-mk} in $ C_p([0,T]\times\dbR^n)$ implies  that,  the value function  $  W^{k}_{m} (\cd,\cd) $ is also the unique   classical  solution of  \eqref{HJB-mk}.
 \end{proof}

 \subsection{Approximation results} \label{Sec-appro-W-o}

Next, we establish the approximation results for the value functions
associated with Problems {\bf (C)$_m^k$}, {\bf (C)$^k$} and {\bf (C)}.

\bl\label{W-m-k-de-b2}
\sl
% Under   {\bf (A1$'$)}, {\bf(A2)} and {\bf(ND)},    for each fixed
%$k\in\mathbb N^+$, there exists some constant $C_k>0$ depending on the Lipschitz constants of $b,\si, f$,  $\F$ and $h$, such that for all $(t,x)\in [0,T]\times \dbR^n$ and $  m\in \dbN^+ $,
%%
% \bel{m12} |W^{k}_{m} (t,x)-W^{k}(t,x)|\les C _km^{-\frac 12 }.\ee
%Moreover,  $\nabla_x W^{k}_{m} (\cd,\cd)$ is bounded, uniformly  w.r.t. $(t,x)\in[0,T]\times\dbR^n$ and  $m\in \dbN^+.$
%For all $\d\in(0,T)$, $\frac{\partial }{\partial t}W^{k}_{m} (\cd,\cd)$ is bounded over $[0,T-\d]\times\dbR^n$ and  $m\in \dbN^+.$
%

Under {\bf(A1$'$)}, {\bf(A2)} and {\bf(ND)}, for each fixed
$k\in\dbN^+$, the following assertions hold.

(i) There exists a constant $C_k>0$, independent of $m$, such that,
for all $(t,x)\in[0,T]\times\dbR^n$ and $m\in\dbN^+$,
\bel{m12}
|W_m^k(t,x)-W^k(t,x)|\les C_k m^{-\frac12}.
\ee
Here $C_k$ may depend on $k$, $T$, and the bounds and Lipschitz constants of
$b,\si,f,\F$ and $h$, but not on $m$.

\ss

(ii)  $\nabla_x W_m^k(\cdot,\cdot)$ is
bounded uniformly w.r.t. $(t,x)\in[0,T]\times\dbR^n$ and
$m\in\dbN^+$.
Moreover, for every $\delta\in(0,T)$, $\frac{\partial }{\partial t}W^{k}_{m} (\cd,\cd)$ is bounded over $[0,T-\d]\times\dbR^n$, uniformly w.r.t. $m\in\dbN^+$.
\el

In fact, \eqref{m12} stems  from Proposition 2 in \cite{Buckdahn-BRT-2010}, while the boundedness  of  $\nabla_x W^{k}_{m} (\cd,\cd)$ and $\frac{\partial }{\partial t}W^{k}_{m} (\cd,\cd)$  is due to the  Lemmas \ref{W-m-k-de-b1} and \ref{Classical-W-mk}.

\bp\label{Le-Wmk-Wk} \sl
Let {\bf(A1$'$)}, {\bf(A2)} and {\bf(ND)} hold true. Then

%{\color{red}(i)   For all $k\in\dbN^+$, $t\in[0,T]$ and $u(\cd)\in\cU_{t,T}$, we have the convergence
%%
%$(Y_\cd^{k,m,t,\cd,u},Z_\cd^{k,m,t,\cd,u})\to (Y_\cd^{k,t,\cd,u},Z_\cd^{k,t,\cd,u})$ in $\cM^2_\dbF(t,T;L_\rho^2(\dbR^n;\dbR)) \times \cM^2_\dbF(t,T;L_\rho^2(\dbR^n;\dbR^n))$, as $m\to\i$.
%}

(i)  for all $k\in\dbN^+$,  $W^{k}_{m} (\cd,\cd)\to  W^{k} (\cd,\cd)$ in $L^2 (0,T;L_\rho^2(\dbR^n;\dbR)) $ as $m\to\i$;

(ii) $W^{k}(\cd,\cd)\to  W(\cd,\cd)$ in $L^2 (0,T;L_\rho^2(\dbR^n;\dbR)) $ as $k\to\i$.
%\bel{Wk-W-u}
%  \lim\limits_{m\to\i} \int_{\dbR^n}\sup\limits_{r\in[0,T]} |W^k(r,x)-W(r,x)|^2 \rho(x)\mathrm dx=0.
%p\ee

\ep

\begin{proof} %%Applying It\^o's formula to $|Y_s^{k,m,t,x,u}-Y_t^{k,t,x,u}|^2$
From \eqref{m12}, we know, for all $k\in\dbN^+$,
 $$
   \int_0^T\int_{\dbR^n} |W^{k}_{m} (r,x)-W^{k}(r,x)|^2 \rho(x)\mathrm dx\mathrm dr \les \frac{CT}{m }\to 0,  \q \mbox{as }m\to\i,
  $$
which implies (i).
The    convergence in (ii) comes from the   monotone   convergence   of   $\{W^{k}(\cd,\cd)\}_{k\in\dbN^+}$   to $W(\cd,\cd)$  and the uniform  boundedness of  $W^{k}(\cd,\cd)$ w.r.t. $(t,x)\in[0,T]\times\dbR^n$ and $k\in\dbN^+$ (refer  to Lemma \ref{W-k-pro-1}).
\end{proof}
%
%\br\label{Wmk-wk-u}\sl
% We remark that, due to the uniformity in \eqref{m12},  the convergence of  $W^{k}_{m} (\cd,\cd)$ indicated in Lemma \ref{Le-Wmk-Wk} turns out to be more strong as
%  $$
%  \lim\limits_{m\to\i} \int_{\dbR^n}\sup\limits_{r\in[0,T]} |W^{k}_{m} (r,x)-W^k(r,x)|^2 \rho(x)\mathrm dx=0.
%  $$
%
%
%
%
%\er

%
%\bp\label{Cor-Wk to W}\sl Under {\bf(A1)} and  {\bf (A2)}, {\bf(ND)},   $W^{k}(\cd,\cd)\to  W(\cd,\cd)$ in $L^2 (0,T;L_\rho^2(\dbR^n;\dbR)) $ as $k\to\i$.
%%\bel{Wk-W-u}
%%  \lim\limits_{m\to\i} \int_{\dbR^n}\sup\limits_{r\in[0,T]} |W^k(r,x)-W(r,x)|^2 \rho(x)\mathrm dx=0.
%%p\ee
%
%
%%\ep
%
%This convergence comes from the   monotone   convergence   of   $\{W^k(\cd,\cd)\}_{k\in\dbN^+}$   to $W(\cd,\cd)$  and the uniformly boundedness of  $W^{k}(\cd,\cd)$ w.r.t. $(t,x)\in[0,T]\times\dbR^n$ and $k\in\dbN^+$ (refer  to Lemma \ref{W-k-pro-1}).
%%pThe uniformly convergence \ref{Wk-W-u} is due to the continuity of $W^k(\cd,\cd)$ and $W (\cd,\cd)$, as well as Dini Theorem.
%
%
%\ms

%Next, we have a look at the convergence behaviors of $\{W^{k}_{m} (\cd,\cd)\}_{m\in\dbN^+}$ and $\{W^k(\cd,\cd)\}_{k\in \dbN^+}$.

\bp\label{Cor-DWk to W}\sl Suppose {\bf(A1$'$)},  {\bf (A2)}  and {\bf(ND)}.

 (i) For each fixed $k\in\mathbb N^+$,  there exists  a subsequence  of  $\{\nabla_x W^{k}_{m} (\cd,\cd)\}_{m\in\dbN^+}$  converging weakly to  $   \nabla_xW^{k} (\cd,\cd)$   in $L^2 (0,T;L_\rho^2(\dbR^n;\dbR^n)) $,   as $m\to\i$. Moreover,  for all $k\in\dbN^+$,   $W^{k}(\cd,\cd)\in \sW_x^1$.

 (ii) There exists a subsequence  of  $\{\nabla_x W^{k}(\cd,\cd)\}_{k\in\dbN^+}$    converging weakly to  $   \nabla_xW(\cd,\cd)$    in $L^2 (0,T;L_\rho^2(\dbR^n;\dbR^n)) $,   as $k\to\i$, and  $W(\cd,\cd)\in \sW_x^1.$

  %(iii) For each $k\in\dbN^+$, $W^{k}(\cd,\cd)\in \cH$. Further,       $W(\cd,\cd)\in\cH$.
\ep

\begin{proof} (i) Thanks to Lemma \ref{W-m-k-de-b2},  for each fixed $k\in\mathbb N^+$,     $\{\nabla_x W^{k}_{m} (\cd,\cd)\}_{m\in\dbN^+}$ is  weakly compact in
$L^2 (0,T;$ $L_\rho^2(\dbR^n;\dbR^n)) $. So,   for every $k\in\dbN^+$, we have  a subsequence   (denoted in the same way)  of $\{\nabla_x W^{k}_{m} (\cd,\cd)\}_{m\in\dbN^+}$   converging weakly to some $V^k(\cd,\cd) \in L^2 (0,T;L_\rho^2(\dbR^n;\dbR^n)) $ which is obviously  bounded.
 %
% For convenience, the convergent subsequenceis still denoted by $\{\nabla_x W^{k}_{m} (\cd,\cd)\}_{m\in\dbN^+}$.
 %
  The convergence  $ W^{k}_{m} (\cd,\cd)\to  W^{k}(\cd,\cd)$ in $ L^2( 0,T;L^2_\rho(\dbR^n;\dbR))$  as $m\to\i$ (Proposition \ref{Le-Wmk-Wk})  and   the fact that  $\nabla_x$
 is a  closed operator  imply  that $V^k(\cd,\cd)=\nabla _x W^{k}(\cd,\cd) \in L^2 (0,T;L_\rho^2(\dbR^n;\dbR^n))  $.
Therefore,  for all $k\in\dbN^+$,  $W^k(\cd,\cd)\in  \sW_x^1$.

 (ii) From Lemma \ref{W-k-pro-1}-(iii) and Rademacher's theorem, $W^k(t,\cdot)$ is differentiable for a.e. $x\in\mathbb R^n$.
Moreover,   $ \nabla_x W^{k} (\cd,\cd) $ is  bounded on $  [0,T]\times\dbR^n$, uniformly w.r.t. $k\in\dbN^+$.
Hence, $\{\nabla_x W^{k} (\cd,\cd)\}_{k\in\dbN^+}$   is
 weakly compact in
$L^2 (0,T;L_\rho^2(\dbR^n;\dbR^n)) $.  By following the similar  arguments as in (i),
we can obtain the desired result.
 \end{proof}

As a byproduct, we present  the following result.  For  it, the following space  is introduced
  $$\sW_{t,\d}^1 \!=\!\Big\{\varphi\in L^2(0,T;L_\rho^2(\mathbb R^n;\mathbb R))\,\Big|\,   \frac{\partial}{\partial t}  \f (\cd,\cd)\in L^2\big(0,T-\d;L^{2}_\rho (\dbR^{n};\dbR )\big) \Big\},\q \d \in(0,T).$$

\bp\label{Cor-DWk to W-1}\sl Assume   {\bf(A1$'$)},  {\bf (A2)}  and {\bf(ND)}.

 (i) For all $k\in\dbN^+$ and $\d \in(0,T)$,  there exists  a subsequence  of   $\{\frac{\partial }{\partial t}W^{k}_{m} (\cd,\cd)\}_{m\in\dbN^+}$  converging weakly to    $ \frac{\partial }{\partial t}W^{k} (\cd,\cd)$   in   $L^2 (0,T-\d;L_\rho^2(\dbR^n;\dbR))   $,    as $m\to\i$. Moreover,  for all $k\in\dbN^+$ and $\d>0$,   $W^{k}(\cd,\cd)\in \sW_{t,\d}^1 $.

 (ii) For all $\d>0$, there exists a subsequence  of    $\{\frac{\partial }{\partial t}W^{k} (\cd,\cd)\}_{k\in\dbN^+}$  converging weakly to  $\frac{\partial }{\partial t}W (\cd,\cd)$   in   $L^2 (0,T-\d;L_\rho^2(\dbR^n;\dbR))   $,  as $k\to\i$. And for all  $\d \in(0,T)$,   $W(\cd,\cd)\in\sW_{t,\d}^1 .$

  %(iii) For each $k\in\dbN^+$, $W^{k}(\cd,\cd)\in \cH$. Further,       $W(\cd,\cd)\in\cH$.
\ep

\begin{proof}   Thanks to the Lemmas \ref{W-m-k-de-b2} and  \ref{W-k-pro-1}-(iv),   for all  $\d>0$,    $\{\frac{\partial }{\partial t}W^{k}_{m} (\cd,\cd)\}_{m\in\dbN^+}$  and $\{\frac{\partial }{\partial t}W^{k} (\cd,\cd)\}_{k\in\dbN^+}$  exist, and are   weakly compact in
$L^2 (0,T-\d;L_\rho^2(\dbR^n;\dbR )) $. Thus,   by a similar argument  as in the proof of Proposition \ref{Cor-DWk to W}, the stated  results can   be  proved.
 \end{proof}

 \section{Stochastic flows and BSDE characterization of the value function}

 \subsection{Stochastic flows}

To study Sobolev solutions, we need some stochastic flow results. For this, we  impose
the following condition on the diffusion coefficient $\sigma$.

\begin{description}
\item[{\bf (A3)}] The diffusion coefficient $\sigma$ is independent of the
control variable $u$.
\end{description}

This restriction is used to make the stochastic flow argument compatible with
our controlled state equation. If $\sigma$ depended on $u$, the inverse flow $\widehat X^{t,x,u} $
would formally involve a backward stochastic integral with integrand
$\sigma(r,\widehat X_r^{t,x,u},u_r)$, whose backward adaptedness is not clear
for a general open-loop control. Under {\bf (A3)}, the control appears only
in the drift term.  Under {\bf (A1$'$)} and {\bf (A3)},
the spatial regularity of $b^u$ and $\sigma$ is uniform with respect to
$u(\cdot)$. Hence the stochastic flow theory for SDEs
applies to
 \be\label{SDE-c}\left\{\ba{ll}
 \ds\!\!\!  \mathrm   dX_s
=b\big(s,X_s  , u_s\big)\mathrm  ds
+\sigma \big(s,X_s   \big)\mathrm  dB_s,\q s\in [t,T],\\
 \ds\!\!\!  X_t =x.
\ea\right.
\ee
More precisely, for every $s\in[t,T]$, the SDE (3.1) generates a stochastic
flow of diffeomorphisms
$
x\longmapsto X_s^{t,x,u}(\omega)
$
from $\mathbb R^n$ onto itself. We denote its inverse flow by
$
x\longmapsto \hat X_s^{t,x,u}(\omega),
$
and set
$$
J_s^X(t,x):=\det\big(D_xX_s^{t,x,u}\big),
\quad
J_s^{\hat X}(t,x):=\det\big(D_x\hat X_s^{t,x,u}\big),
\quad (s,x)\in[t,T]\times\dbR^n.
$$
Then, for every $s\in[t,T]$ and $x\in\mathbb R^n$,
$
J_s^X(t,x)>0,$ $
J_s^{\hat X}(t,x)>0,$ $ P\text{-a.s.}
$
Moreover,
$
J_t^X(t,x)=J_t^{\hat X}(t,x)=1,
$
and
 $
J_s^{\hat X}\big(t,X_s^{t,x,u}\big)J_s^X(t,x)=1,
$ $ P\text{-a.s.}
$

 For $t\in[0,T]$, $\varphi\in C_c^\infty(\mathbb R^n;\mathbb R)$ and
$u(\cdot)\in\mathcal U_{t,T}^t$, define
\bel{Psi-tu}
\Psi_t^u(s,x)
:=
\varphi\big(\hat X_s^{t,x,u}\big)J_s^{\hat X}(t,x),
\qquad
(s,x)\in[t,T]\times\mathbb R^n.
\ee
For any function $g\in L^2(\mathbb R^n;\mathbb R)$, we define the composition
of $g$ with the stochastic flow by
$
(g\circ X_s^{t,\cdot,u},\varphi)
:=
(g,\Psi_t^u(s,\cdot)).
$
Equivalently, by the pathwise change of variables formula,
 \bel{change}(g\circ X_s^{t,\cd,u },\f) :=\int_{\dbR^n}g(X_s^{t,x,u  })\f(x)\mathrm dx=\int_{\dbR^n}g(y)\f(\hat X_s^{t,y,u})J_s^{\hat X}(t,y)\mathrm dy.\ee

Note that the random test function $\Psi_t^u$ inherits its spatial regularity
from the inverse flow. However, the map
$s\mapsto\Psi_t^u(s,\cdot)$ is in general not differentiable in the classical
sense. Instead, it is an adapted random test function admitting a semimartingale decomposition in the time variable. We now recall this decomposition.
The interested reader is referred to \cite{BM-2001}.

\begin{lemma}\label{lem-1.1}\sl
Under {\bf (A1$'$)} and ${\bf (A3)}$, for any
$\varphi\in C_c^\infty(\mathbb R^n;\mathbb R)$ and
$u(\cdot)\in{\cal U}_{t,T}^t$, the random test function $\Psi_t^u$ satisfies, $P$-a.s.,
$$
\begin{aligned}
\Psi_t^u(s,x)
=&\ \varphi(x)
-\sum_{j=1}^n\int_t^s
\sum_{i=1}^n
\frac{\partial}{\partial x_i}
\left(\sigma_{ij}(r,x)\Psi_t^u(r,x)\right)\mathrm dB_r^j
+\int_t^s
({\sL}_r^u)^*\Psi_t^u(r,x)\,\mathrm dr,\q (s,x)\in[t,T]\times\mathbb R^n,
\end{aligned}
$$
where $({\sL}_r^u)^*$ is the    adjoint operator  of $\sL^u$, i.e.,
$$
({\sL}_r^u)^*\psi(x)
=
\sum_{i,j=1}^n
\frac{\partial^2}{\partial x_i\partial x_j}
\left(a_{ij}(r,x)\psi(x)\right)
-
\sum_{i=1}^n
\frac{\partial}{\partial x_i}
\left(b_i(r,x,u_r)\psi(x)\right).
$$

\end{lemma}

The role of $\Psi_t^u$ is to serve as a test function in the
uniqueness proof of Sobolev solutions. Since $s\mapsto\Psi_t^u(s,\cdot)$ is
not differentiable, the term $\partial_s\Psi_t^u(s,x)\mathrm ds$ should be replaced by
the It\^o differential $\mathrm d\Psi_t^u(s,x)$.

 \ss

   The second result   is the norm equivalence result   (refer  to Proposition 5.1 in \cite{BM-2001}, or Proposition 3.1 in \cite{OT-2006}).

 \bl\label{le-norm}\sl   Under {\bf(A1$'$)} and {\bf(A3)},
there exist two constants $c>0$ and $C>0$, independent of $u(\cdot)$,  such that, for all $u(\cdot)\in{\cal U}_{t,T}^t$, $s\in[t,T]$ and
$\varphi\in L_\rho^1(\mathbb R^n;\mathbb R)$,
 $$
 c\int_{\dbR^n}|\f(x)|\rho(x)\mathrm dx\les \int_{\dbR^n}\dbE \big[|\f(X_s^{t,x,u  })|\big]\rho(x)\mathrm dx\les C\int_{\dbR^n}|\f(x)|\rho(x)\mathrm dx.
 $$
 Moreover, for $\psi\in L^1 (0,T;L^1_\rho( \dbR^n;\dbR))  $,
 $$
 c\int_t^T\int_{\dbR^n}|\psi(s,x)|\rho(x)\mathrm dx\mathrm ds\les \int_t^T\int_{\dbR^n}\dbE \big[|\psi(s,X_s^{t,x,u })|\big]\rho(x)\mathrm dx\mathrm ds\les C\int_t^T\int_{\dbR^n}|\psi(s,x)|\rho(x)\mathrm dx\mathrm ds.
 $$
The constants $c$ and $C$ depend on $T$, $\rho(\cdot)$, and the uniform bounds
of the coefficients and their spatial derivatives appearing in the
stochastic flow estimates, but not on the admissible control $u(\cdot)$.
 \el

\subsection{The characterization of $W(\cd,\cd)$  by a BSDE  with increasing process}

In this part, we shall use BSDEs with   increasing process to characterize the processes $W(\cd,X_{\cd} ^{t,x,u}\big)$, $W^k(\cd,X_{\cd} ^{t,x, u}\big)$, $W_m^k(\cd,X_{\cd} ^{t,x,u}\big)$, $k,m\in\dbN^+$, respectively.
The following is the   characterization  of  $W_m^k\big(\cd,X_{\cd} ^{t,x,u}\big)$, $k,m\in\dbN^+$.
%p
%From now on, the following  additional condition  on $f$ is needed.
%
%\ss
% {\bf(H3)}  The function $f$ is linear in $z$.
%\ss
%
%\no Note that, $ f _{m}^k $ is still  linear in $z$ under  {\bf(H3)}.

\bp\label{Pro-2.1}  \sl Suppose {\bf(A1$'$)}, {\bf (A2)}, {\bf (A3)} and   {\bf(ND)}.  Then, for all $k,m\in\dbN^+$, $( t ,x)\in[0,T] \times \dbR^n$, and   $u(\cd)\in\cU_{t,T}^t$,
there exists a  unique   process $ \{ \bar A_r^{k,m,t,x,u}\}_{r\in[t,T]}\in \cA_{\dbF^t}^{2}(t,T;\dbR)$     such that
\bel{W-mk-Y}  W _m^k(s,X_s^{t,x,u } )=\bar Y_s^{k,m,t,x,u  }, \q      \si^\top (s,X_s^{t,x,{u} } ) \nabla_x W _m^k(s,X_s^{t,x,u })  =\bar Z_s^{k,m,t,x,u} \ee
holds for a.e. $ s\in[t,T],$
  $P$-a.s., where     $ (\bar Y^{k,m,t,x,u},\bar Z^{k,m,t,x,u})\in  \cS^{2}_{\dbF^t}(t,T; \dbR )\times \cM^{2}_{\dbF^t}(t,T; \dbR^n )$ is the unique solution   of the following BSDE
\bel{equ-2}\ba{ll}
 \ds \bar Y_s ^{k,m,t,x,u}=W_m^k(T,X_T^{t,x,u})+\int_s^T
 f_m^k \big(r,X_r^{t,x,u} ,\bar Y_r ^{k,m,t,x,u},\bar Z_r^{k,m,t,x,u},u_r \big)\mathrm dr \\
\ns\ds\qq\qq\q  +   \bar A_T^{k,m,t,x,u}- \bar A_{s}^{k,m,t,x,u} -\int_s^T \bar Z_{r}^{k,m,t,x,u}\mathrm  dB_r,\q  s\in[t,T].
\ea\ee

\ep

\begin{proof} Fix $k,m\in\mathbb N^+$, $(t,x)\in[0,T]\times\mathbb R^n$ and
$u(\cdot)\in{\cal U}_{t,T}^t$.  By Lemma \ref{Classical-W-mk}, we   apply It\^o's formula to $W_m^k (s,X_s^{t,x,u })$  and make full use of   \eqref{HJB-mk} to get  the following,
$$\ba{ll}
\ns\ds W_m^k (s,X_s^{t,x,u })  =W_m^k (T,X_T^{t,x,u })    -\int_s^T\si^\top(r,X_r^{t,x,u } )\nabla_xW_m^k (r,X_r^{t,x,u }) \mathrm dB_r  \\
\ns\ds\   -\int_s^T\(\frac{\partial}{\partial  r}W_m^k (r,X_r^{t,x,u })+b(r,X_r^{t,x,u } ,u_r)\cd\nabla_xW_m^k (r,X_r^{t,x,u })  +\tr\big[a (r,X_r^{t,x,u })\nabla_x ^2W^{k}_{m}  (r,X_r^{t,x,u })\big]\)\mathrm dr \\
\ns\ds=W_m^k (T,X_T^{t,x,u })   -\int_s^T\si^\top (r,X_r^{t,x,u } )\nabla_xW_m^k (r,X_r^{t,x,u }) \mathrm dB_r   \\
\ns\ds\q  + \int_s^T\( f_m^k \big(r,X_r^{t,x,u} , W _m^k(r,X_r^{t,x,u } ),\si^\top (r,X_r^{t,x,{u} } ) \nabla_x W _m^k(r,X_r^{t,x,u }),u_r \big)  \\
\ns\ds\qq\qq\q - \frac{\partial}{\partial  r}W_m^k (r,X_r^{t,x,u }) -\dbH_m^k\big(r,X_r^{t,x,u }, (W^{k}_{m} ,\nabla_xW^{k}_{m} ,\nabla_x ^2W^{k}_{m}) (r,X_r^{t,x,u }),u_r\big)     \)\mathrm dr\\
\ns\ds\q +\int_s^T\(\frac{\partial}{\partial  r}W_m^k (r,X_r^{t,x,u }) +\sup\limits_{v\in U } \dbH_m^k\big(r,X_r^{t,x,u }, (W^{k}_{m} ,\nabla_xW^{k}_{m} ,\nabla_x ^2W^{k}_{m}) (r,X_r^{t,x,u }),v\big)     \)\mathrm dr\\
\ns\ds=W_m^k (T,X_T^{t,x,u })+ \int_s^Tf_m^k \big(r,X_r^{t,x,u} , W _m^k(r,X_r^{t,x,u } ),\si^\top (r,X_r^{t,x,{u} }) \nabla_x W _m^k(r,X_r^{t,x,u }),u_r \big) \mathrm dr  \\
\ns\ds\q   +\bar A_{T}^{k,m,t,x,u}-\bar A_{s}^{k,m,t,x,u}-\int_s^T\si^\top(r,X_r^{t,x,u } )\nabla_xW_m^k (r,X_r^{t,x,u }) \mathrm dB_r   , \ s\in[t,T], \
 x\in\dbR^n,\ P\mbox{-a.s.},
\ea$$
where, for $s\in[t,T]$, $x\in\dbR^n$, $\bar A_s^{k,m,t,x,u}$ is introduced by
\bel{Int-A-mk}\ba{ll}
\ns\ds \bar A_{s}^{k,m,t,x,u}:=  \int_t^s\[ \sup\limits_{v\in U} \dbH_m^k\big(r,X_r^{t,x,u }, (W^{k}_{m} ,\nabla_xW^{k}_{m} ,\nabla_x ^2W^{k}_{m}) (r,X_r^{t,x,u }),v \big)\\
\ns\ds\qq\qq\qq\qq \q  -\dbH_m^k\big(r,X_r^{t,x,u }, (W^{k}_{m} ,\nabla_xW^{k}_{m} ,\nabla_x ^2W^{k}_{m}) (r,X_r^{t,x,u }),u_r\big)     \]\mathrm dr.
\ea\ee
From $W^{k}_{m}(\cd,\cd)\in C^{1,2}_b([0,T]\times\dbR^n ;\dbR)$ and the boundedness of the involved functions in $\dbH_m^k$,  we see that    $\bar A ^{k,m,t,x,u}\in \cA_{\dbF^t}^{2}(t,T;\dbR)$.  Moreover, the uniqueness of the solution of  BSDE implies that   \eqref{W-mk-Y} holds for a.e. $ s\in[t,T],$ $P$-a.s.
%$$  W _m^k(s,X_s^{t,x,u } )=\bar Y_s^{k,m,t,x,u  }, \q      \si^\top (s,X_s^{t,x,{u} },u_s) \nabla_x W _m^k(s,X_s^{t,x,u })  =\bar Z_s^{k,m,t,x,u}. $$
%%

   Next, we focus on the uniqueness of $\bar A ^{k,m,t,x,u}\in \cA_{\dbF^t}^{2}(t,T;\dbR)$.
Let us suppose there is another process $ \{ \dbA_r^{k,m,t,x,u}\}_{r\in[t,T]}\in \cA_{\dbF^t}^{2}(t,T;\dbR)$
  such that  $(W _m^k(s,X_s^{t,x,u } ), \si^\top (s,X_s^{t,x,{u} } ) \nabla_x W _m^k(s,X_s^{t,x,u }) )$ coincides with
$(\cY_s^{k,m,t,x,u  },  \cZ_s^{k,m,t,x,u})$,  a.e. $ s\in[t,T],$
  $ x\in\dbR^n,$ $P$-a.s., which  satisfies  the following BSDE
\bel{equ-cY}\ba{ll}
 \ds \cY_s ^{k,m,t,x,u}=W_m^k(T,X_T^{t,x,u})+\int_s^T
 f_m^k \big(r,X_r^{t,x,u} ,\cY_r ^{k,m,t,x,u},\cZ_r^{k,m,t,x,u},u_r \big)\mathrm dr \\
\ns\ds\qq\qq\q  +  \bar A_T^{k,m,t,x,u}-\bar A_{s}^{k,m,t,x,u} -\int_s^T \cZ_{r}^{k,m,t,x,u}\mathrm  dB_r,\q  s\in[t,T].
\ea\ee
Obviously, $(\bar Y_s^{k,m,t,x,u  },  \bar Z_s^{k,m,t,x,u}) =(\cY_s^{k,m,t,x,u  },  \cZ_s^{k,m,t,x,u})$, a.e. $ s\in[t,T],$   $P$-a.s. Then, by   \eqref{equ-2} and \eqref{equ-cY}, we get
$$
A_T^{k,m,t,x,u}-A_s^{k,m,t,x,u}
=
\bar A_T^{k,m,t,x,u}-\bar A_s^{k,m,t,x,u},
\qquad s\in[t,T].
$$
Taking $s=t$ and using
$A_t^{k,m,t,x,u}=\bar A_t^{k,m,t,x,u}=0$, we first obtain
$A_T^{k,m,t,x,u}=\bar A_T^{k,m,t,x,u}$, and then
$A_s^{k,m,t,x,u}=\bar A_s^{k,m,t,x,u}$ for all $s\in[t,T]$, $P$-a.s.
The uniqueness follows.
\end{proof}

 \br\label{Re-A-mk}\sl
For each fixed $k\in\mathbb N^+$, there exists a constant $C_{T,k}>0$,
independent of $m$, such that, for all $s\in[t,T]$,
$\ds
\dbE\int_{\mathbb R^n}
\left|\bar A_s^{k,m,t,x,u}\right|^2\rho(x)dx
\les C_{T,k}.
$
In fact, by Remark \ref{Re-fmk-conv},   Lemmas \ref{le-norm} and \ref{W-m-k-de-b2}, we have
 $$\ba{ll}
\ns\ds \dbE\int_{\dbR^n}|\bar A_{s}^{k,m,t,x,u}|^2\rho(x)\mathrm dx \les C_T \dbE \int_{\dbR^n} \int_t^T\Big| \sup\limits_{v\in U} \dbH_m^k\big(r,X_r^{t,x,u }, (W^{k}_{m} ,\nabla_xW^{k}_{m} ,\nabla_x ^2W^{k}_{m}) (r,X_r^{t,x,u }),v \big)\\
\ns\ds\hskip 5cm -\dbH_m^k\big(r,X_r^{t,x,u }, (W^{k}_{m} ,\nabla_xW^{k}_{m} ,\nabla_x ^2W^{k}_{m}) (r,X_r^{t,x,u }),u_r\big)    \Big|^2\rho(x)\mathrm dr\mathrm dx\\
%
%\ns\ds\les  C_T \dbE \int_{\dbR^n} \int_t^s\Big| \sup\limits_{u\in U} \big\{   b_m^k(r,X_r^{t,x,u },u)\nabla_xW^{k}_{m} (r,X_r^{t,x,u })\\
%%
%\ns\ds\qq\qq\qq\qq \qq +f^{k}_{m} \big(r,X_r^{t,x,u },W^{k}_{m} (r,X_r^{t,x,u }),\si^\top (r,X_r^{t,x,u }  )\nabla_x W^{k}_{m} (r,X_r^{t,x,u }),u \big)\big\}   \Big|^2\mathrm dr\rho(x)\mathrm dx \\
%%
\ns\ds\les  C_T \dbE\int_{\dbR^n}  \int_t^T\Big(\sup\limits_{v\in U}  |  b (r,X_r^{t,x,u },v )\cd \nabla_xW^{k}_{m} (r,X_r^{t,x,u })|^2 \\
\ns\ds\qq \qq\qq\q + \sup\limits_{v\in U}  |f^{k}_{m} \big(r,X_r^{t,x,u },W^{k}_{m} (r,X_r^{t,x,u }),\si^\top (r,X_r^{t,x,u }   )\nabla_x W^{k}_{m} (r,X_r^{t,x,u }),v \big)  |^2     \Big)\rho(x)\mathrm dr\mathrm dx \\
%
%\ns\ds\les  C_T \dbE\int_{\dbR^n}  \int_t^s\Big(\sup\limits_{u\in U}  |  b_m^k(r,x,u )\nabla_x W^{k}_{m} (r,x )|^2  + \sup\limits_{u\in U}  |f^{k}_{m} \big(r,x,W^{k}_{m} (r,x),\si^\top (r,x  )\nabla_x W^{k}_{m} (r,x),u \big)  |^2     \Big)\mathrm dr\rho(x)\mathrm dx \\
%%
%\ns\ds
\les C_{T,k}  \mbox{ (independent of }m).
\ea$$
% where $C_T>0$ is independent of $m\in\dbN^\ast$ and  we have used the boundedness of $b_m^k$, $f_m^k$ and $W_m^k$, $\nabla_x W^{k}_{m}$  in Remark \ref{Re-fmk-conv},  Lemmas \ref{W-m-k-de-b1} and \ref{W-m-k-de-b2}.
%
% Furthermore,   we can get (ii) only by paying  attention to the definition of $f_m^k$ and \eqref{W-mk-Y}.
%
 \er

 Next, we characterize  $W^k\big(\cd,X_{\cd} ^{t,x, u}\big)$, $k\in\dbN^+$.

\bp\label{Pro-2.2}  \sl Assume that {\bf(A1$'$)}, {\bf (A2)}, {\bf (A3)}  and  {\bf(ND)} hold true.   Then, for all $k\in\dbN^+$,  $t \in[0,T] $,   and   $u(\cd)\in\cU_{t,T}^t$,  for
$\rho(x)\mathrm dx$-a.e. $x\in\mathbb R^n$,
there exists a unique process $ \{\wt A_{r}^{k,t,x,u}\}_{r\in[t,T]}\in \cA_{\dbF^t}^{2}(t,T;\dbR)$ such that
 $$  W ^k(s,X_s^{t,x,u } )=\wt Y_s^{k,t,x,u  }, \q  \si^\top\big(s,X_s^{t,x,u} \big)\nabla_x W^k\big(s,X_{s}^{t,x,u}\big)=\wt Z_s^{k,t,x,u} $$
holds, $\mathrm d P\otimes \mathrm ds\otimes\rho(x)\mathrm dx$-a.e., where  $ (\tilde Y^{k,t,x,u},\tilde Z^{k,t,x,u})\in  \cS^{2}_{\dbF^t}(t,T; \dbR )\times \cM^{2}_{\dbF^t}(t,T; \dbR^n )$ satisfies  the following BSDE
\bel{BSDE-Wk}
\ba{ll}
 \ds \wt Y_s ^{k,t,x,u}=W^k(T,X_T^{t,x,u})+\int_s^T
 f^k \big(r,X_r^{t,x,u} ,\wt Y_r ^{k,t,x, u},\wt Z_r^{k,t,x, u},u_r \big)\mathrm dr\\
 \ns\ds\qq \qq+\big(  \wt A_T^{k,t,x,u}- \wt A_{s}^{k,t,x,u}\big)-\int_s^T \wt Z_{r}^{k,t,x,u}\mathrm dB_r,\q s\in[t,T], \ P\mbox{-a.s.}
\ea\ee
\ep

\begin{proof}
Fix $k\in\mathbb N^+$, $t\in[0,T]$ and
$u(\cdot)\in\mathcal U_{t,T}^t$.
Since  $W_m^k(\cd,\cd)\in C^{1,2}_b([0,T]\times\dbR^n)$, we have by Proposition \ref{Pro-2.1} and   Lemma \ref{le-norm} that, for all $m \in\dbN^+$,
$$ \dbE\int_t^T\int_{\dbR^n}\( |\bar Y_{s}^{k,m,t,x,u } |^2+  |\bar Z_{s}^{k,m,t,x,u } |^2 \)\rho(x) \mathrm dx  \mathrm  ds \les C_{T,k}  . $$
%
%
% $$\ba{ll}
% \ns\ds   \int_{\dbR^n}\dbE\(|\bar A_T^{k,m,t,x,u}|^2  +   \int_t^T|\bar Z_s^{k,m,t,x,u}| ^2\mathrm ds \)\rho(x)\mathrm dx \les  C\int_{\dbR^n}\(  1+  |x|^2 +  \int_{t}^{T} |f^{k}(s,x,0,0,u(s,X_s^{t,x,u} )|^2\mathrm ds\) \rho(x)\mathrm dx.
% \ea$$
%
Therefore,  we get the weak  compactness of   the sequences   $\{\bar Y_\cd^{k,m,t,\cd,u}\}_{m\in \dbN^+}$,   $\{\bar Z_\cd^{k,m,t,\cd,u}\}_{m\in \dbN^+}$ and $\{f_m^k (\cd,X_\cd^{t,\cd,u},$ $\bar Y_\cd^{k,m,t,\cd,u},\bar Z_\cd^{k,m,t,\cd,u},u_\cd )\}_{m\in\dbN^+}$ in  $\cM^{2}_{\dbF^t}(t,T;L^2_\rho(\dbR^n;\dbR))$, $\cM^{2}_{\dbF^t}(t,T;L^2_\rho(\dbR^n;\dbR^n))$ and $\cM^{2}_{\dbF^t}(t,T;L^2_\rho(\dbR^n;\dbR))$, resp.
Then,  there exist some common subsequences (we use the notation of the sequence also for the subsequence) converging weakly to some $\wt Y_\cd^{k,t,\cd,u}\in \cM^{2}_{\dbF^t}(t,T;L^2_\rho(\dbR^n;\dbR))$, $\wt Z_\cd^{k,t,\cd,u}\in \cM^{2}_{\dbF^t}(t,T;L^2_\rho(\dbR^n;\dbR^n))$ and  $\wt f^{k,u}(\cd,\cd)\in \cM^{2}_{\dbF^t}(t,T;L^2_\rho(\dbR^n;\dbR))$, resp.

Using $ W_m^k(\cd,\cd)\to  W^k(\cd,\cd)$ in $ L^2( 0,T;L^2_\rho(\dbR^n;\dbR))$,  as $m\to\i$ (see Proposition  \ref{Le-Wmk-Wk}) and Lemma \ref{le-norm}, we have
$$\ba{ll}
 \ds \dbE\int_t^T\int_{\dbR^n}|\bar Y_{r}^{k,m,t,x,u }- W^{k}(r,X_{r}^{t,x,u})|^2 \rho(x)\mathrm dx\mathrm dr %= \dbE\int_t^T  \int_{\dbR^n}| W_m^{k}(r,X_{r}^{t,x,u}) -  W^{k}(r,X_{r}^{t,x,u})|^2  \rho(x)\mathrm dx\mathrm dr
 \\
\ns\ds \les C   \int_t^T\int_{\dbR^n} |W_m^{k}(r,x)-   W^{k}(r,x)|^2  \rho(x)\mathrm dx\mathrm dr \to 0,\text { as }m\to\i.
\ea$$
That is, $\{\bar Y_\cd^{k,m,t,\cd,u}\}_{m\in\dbN^+ }$ converges strongly to $W^{k}(\cd,X_{\cd}^{t,\cd,u}))$ in $\cM^{2}_{\dbF^t}(t,T;L^2_\rho(\dbR^n;\dbR))$. By the uniqueness of the limit, we get $
\widetilde Y_\cd^{k,t,\cdot,u}
=
W^k(\cdot,X_\cdot^{t,\cdot,u})
$ in $
\mathcal M_{\dbF^t}^{2}
(t,T;L_\rho^2(\mathbb R^n;\mathbb R))
 $. Thereby,
 $\wt Y_s^{k,t,x,u}= W^{k}(s,X_{s}^{t,x,u})$, $\mathrm d P\otimes \mathrm ds\otimes\rho(x)\mathrm  dx\text{-a.e.}$
Then,  the convergence of $\{\bar Y_\cd^{k,m,t,\cd,u}\}_{m\in\dbN^+}$ to $\{\wt Y_\cd^{k,t,\cd,u}\}_{m\in\dbN^+}$ turns out to be  strong in $\cM^{2}_{\dbF^t}(t,T;L^2_\rho(\dbR^n;\dbR))$.
Moreover, by Lemma \ref{W-k-pro-1}, $\wt Y^{k,t,x,u}\in \cS^{2}_{\dbF^t}(t,T; \dbR )$.

By rewriting \eqref{equ-2} into the following forward form, we get, for   $\rho(x)dx$-a.e. $x\in\mathbb R^n$,
$$\ba{ll}
 \ds  \bar A_{s}^{k,m,t,x,u} =-\bar Y_s ^{k,m,t,x,u}+\bar Y_t ^{k,m,t,x,u} -\int_t^s
 f_m^k \big(r,X_r^{t,x,u} ,\bar Y_r ^{k,m,t,x,u},\bar Z_r^{k,m,t,x,u},u_r \big)\mathrm dr \\
\ns\ds\qq\qq\q +\int_t^s\bar Z_{r}^{k,m,t,x,u}\mathrm  dB_r,\q  s\in[t,T] , \q P\text{-a.s.}
\ea$$
Taking $m\to\infty$ in the weak sense, we obtain, for every fixed
$s\in[t,T]$,
\bel{bar-Zkm-Ak}
\bar A_s^{k,m,t,\cdot,u}
\rightharpoonup
\widetilde A_s^{k,t,\cdot,u}
\mbox{ in }
L_{\mathcal F_s^t}^{2}
\bigl(\Omega;L_\rho^2(\mathbb R^n;\mathbb R)\bigr),
\ee
where
\bel{BSDE-(i)-4}
\widetilde A_s^{k,t,x,u}
:=
-\widetilde Y_s^{k,t,x,u}
+\widetilde Y_t^{k,t,x,u}
-\int_t^s
\widetilde f^{k,u}(r,x)\mathrm   dr
+\int_t^s
\widetilde Z_r^{k,t,x,u}\mathrm   dB_r.
\ee
 Note that, $s\mapsto \widetilde A_s^{k,t,x,u}$ admits a continuous version, because
$\widetilde Y_s^{k,t,x,u}=W^k(s,X_s^{t,x,u})$ is continuous, the Lebesgue
integral is continuous, and the stochastic integral has a continuous
modification.
We claim that $\wt A_{\cd}^{k,t,x,u} $ is also increasing.
  Indeed, for  fixed  $t\les s\les r\les T$, and  any nonnegative
$
\eta\in L_{\mathcal F_r^t}^{2}
\bigl(\Omega;L_\rho^2(\mathbb R^n;\mathbb R)\bigr),
$
it holds that
\bel{BSDE-(i)-4-1}
\mathbb E\int_{\mathbb R^n}
\eta(x)
\left(
\bar A_r^{k,m,t,x,u}
-
\bar A_s^{k,m,t,x,u}
\right)
\rho(x)\,\mathrm d x
\ges 0.
\ee
Moreover, the weak convergence of $\bar A^{k,m,t,\cd,u}$ at time $r$ yields $$
\mathbb E
\int_{\mathbb R^n}
\eta(x)\bar A_r^{k,m,t,x,u}\rho(x)\mathrm dx
\to
\mathbb E
\int_{\mathbb R^n}
\eta(x)\widetilde A_r^{k,t,x,u}\rho(x)\mathrm dx,\q \mbox{as }m\to\i.
$$
 For the term at time $s$, set
$
\eta_s
:=
\mathbb E[\eta|\mathcal F_s^t],
$
where the conditional expectation is understood in the
$L_\rho^2(\mathbb R^n;\mathbb R)$-valued sense. Then
$
\eta_s\in
L_{\mathcal F_s^t}^{2}
\bigl(\Omega;L_\rho^2(\mathbb R^n;\mathbb R)\bigr),
$ $
\eta_s\ges0,
$
and
$$\ba{ll}
\ns\ds
\mathbb E\int_{\mathbb R^n}
\eta(x)\bar A_s^{k,m,t,x,u}\rho(x)\,\mathrm  dx
=
\mathbb E\int_{\mathbb R^n}
\eta_s(x)\bar A_s^{k,m,t,x,u}\rho(x)\,\mathrm d x\\
\ns\ds\to
\mathbb E\int_{\mathbb R^n}
\eta_s(x)\widetilde A_s^{k,t,x,u}\rho(x)\,\mathrm dx=
\mathbb E\int_{\mathbb R^n}
\eta(x)\widetilde A_s^{k,t,x,u}\rho(x)\,\mathrm dx,\q \mbox{as }m\to\i.
\ea$$

Passing to the limit in \eqref{BSDE-(i)-4-1}, we get
$\ds
\mathbb E\int_{\mathbb R^n}
\eta(x)
\big(
\widehat A_r^{k,t,x,u}
-
\widehat A_s^{k,t,x,u}
\big)
\rho(x)\,\mathrm dx
\ges0.
$
Since the nonnegative random variable $\eta$ is arbitrary, it follows that
$\ds
\widehat A_r^{k,t,x,u}
-
\widehat A_s^{k,t,x,u}
\ges0,
$ $
\dbP\otimes\rho(x)\mathrm dx\text{-a.e.}
$
Hence, $\widehat A^{k,t,x,u}$ is increasing.
Since $\widetilde A_t^{k,t,x,u}=0$, and \eqref{bar-Zkm-Ak}, from Mazur's Lemma we get
$$
\mathbb E\int_{\mathbb R^n}
|
\widetilde A_T^{k,t,x,u}
|^2
\rho(x)\mathrm dx
\les
\liminf_{m\to\infty}
\mathbb E\int_{\mathbb R^n}
 |
\bar A_T^{k,m,t,x,u}
 |^2
\rho(x)\mathrm dx
<\infty.
$$
Consequently,
$
\widehat A^{k,t,\cdot,u}
\in
A_{\dbF^t}^{2}
\bigl(t,T;L_\rho^2(\mathbb R^n;\mathbb R)\bigr),
$
and, for $\rho(x)\mathrm dx$-a.e. $x$,
$
\widehat A^{k,t,x,u}\in
A_{\dbF^t}^{2}(t,T;\mathbb R).
$
So, for $\rho(x)\mathrm dx$-a.e. $x\in\dbR^n$, the triple   $(\wt Y ^{k,t,x,u}, \wt Z ^{k,t,x,u} ,\wt A ^{k,t,x,u})\in  \cS^{2}_{\dbF^t}(t,T; \dbR  )\times \cM^{2}_{\dbF^t}(t,T; \dbR^n )\times \cA_{\dbF^t}^{2}(t,T;\mathbb R)$ satisfies the following BSDE,
\bel{BSDE-(i)-wtYZA}  \wt Y_s ^{k,t,x,u}=  \wt Y_T ^{k,t,x,u} +\int_s^T
 \wt f^{k,u}(r,x)  dr   + \wt A_{T}^{k,t,x,u}-\wt A_{s}^{k,t,x,u}-  \int_s^T \wt Z_{r}^{k,t,x,u}\mathrm dB_r, \ s\in[t,T],\  P\mbox{-a.s.}
 \ee

Next, applying It\^o's formula to $ |\bar Y^{k,m,t,x,u}  -\wt Y ^{k,t,x,u}|^2$, we get
\bel{Ito-bar-ti-Y}\ba{ll}
\ns\ds \dbE\int_{\dbR^n}\[ |\bar Y^{k,m,t,x,u} _s -\wt Y ^{k,t,x,u}_s|^2+\int_s^T|\bar Z^{k,m,t,x,u}_r  -\wt Z ^{k,t,x,u}_r|^2\mathrm dr\] \rho(x)\mathrm dx  \\
%
%\ns\ds =\dbE\int_{\dbR^n} \[ |W_m^{k}(T,X_{T}^{t,x,u}) - W^{k}(T,X_{T}^{t,x,u})|^2\\
%%
%\ns\ds\qq  +\int_s^T 2 (\bar Y^{k,m,t,x,u} _r-\wt Y ^{k,t,x,u}_r) (f_m^k \big(r,X_r^{t,x,u} ,\bar Y^{k,m,t,x,u} _r,\bar Z^{k,m,t,x,u} _r,u_r \big)- \wt F^{k,u}(r,x))\mathrm dr\\
%%
%\ns\ds\qq +\int_s^T 2 (\bar Y^{k,m,t,x,u} _r-\wt Y ^{k,t,x,u}_r)  \mathrm d(\bar A^{k,m,t,x,u}_r  -\wt A ^{k,t,x,u}_r )  \]\rho(x)\mathrm dx \\
%%
\ns\ds \les\dbE \int_{\dbR^n} \[ |W_m^{k}(T,X_{T}^{t,x,u}) - W^{k}(T,X_{T}^{t,x,u})|^2\\
\ns\ds\qq  +\int_s^T 2 |\bar Y^{k,m,t,x,u} _r-\wt Y ^{k,t,x,u}_r|\cd|f_m^k  (r,X_r^{t,x,u} ,\bar Y_r ^{k,m,t,x,u},\bar Z_r^{k,m,t,x,u},u_r  )- \wt f^{k,u}(r,x)|\mathrm dr\\
\ns\ds\qq +\int_s^T 2|\bar Y^{k,m,t,x,u} _r-\wt Y ^{k,t,x,u}_r| (\mathrm d  \bar A^{k,m,t,x,u}_r  +   \mathrm d\wt A ^{k,t,x,u}_r) \]\rho(x)\mathrm dx .
%
%\ns\ds \les \int_{\dbR^n}  |W_m^{k}(T,x) - W^{k}(T,x)|^2\rho(x)\mathrm dx\\
%%
%\ns\ds\qq  +\dbE \int_{\dbR^n}\int_s^T 2 |\bar Y^{k,m,t,x,u} _r-\wt Y ^{k,t,x,u}_r|\cd|f_m^k \big(r,X_r^{t,x,u} ,\bar Y_r ^{k,m,t,x,u},\bar Z_r^{k,m,t,x,u},u_r \big)- \wt F^{k,u}(r,x)|\mathrm dr\\
%%
%\ns\ds\qq +\int_s^T 2|\bar Y^{k,m,t,x,u} _r-\wt Y ^{k,t,x,u}_r|   \bar A^{k,m,t,x,u}_r  +\int_s^T 2|\bar Y^{k,m,t,x,u} _r-\wt Y ^{k,t,x,u}_r|   \mathrm d\wt A ^{k,t,x,u}_r \]\rho(x)\mathrm dx \\
\ea\ee
Using the Lemmas \ref{W-m-k-de-b2} and  \ref{le-norm},   the Propositions \ref{Le-Wmk-Wk} and \ref{Pro-2.1}, we get
$$\ba{ll}
\ns\ds\dbE \int_{\dbR^n} \int_s^T   |\bar Y^{k,m,t,x,u} _r-\wt Y ^{k,t,x,u}_r|\cd|f_m^k \big(r,X_r^{t,x,u} ,\bar Y_r ^{k,m,t,x,u},\bar Z_r^{k,m,t,x,u},u_r \big)- \wt f^{k,u}(r,x)|\rho(x)\mathrm dr\mathrm dx \\
\ns\ds\les   \(\dbE \int_{\dbR^n}\int_t^T  |W_m^{k}(r,X_{r}^{t,x,u}) - W^{k}(r,X_{r}^{t,x,u})| ^2\rho(x)\mathrm dr\mathrm dx \)^\frac 12  \\
\ns\ds\qq\cd  \(\dbE \int_{\dbR^n}\int_t^T  |f_m^k \big(r,X_r^{t,x,u} ,\bar Y_r ^{k,m,t,x,u},\bar Z_r^{k,m,t,x,u},u_r \big)- \wt f^{k,u}(r,x)|^2\rho(x) \mathrm dr \mathrm dx \)^\frac 12
\\
\ns\ds  \les  C_{T,k} \(  \int_{\dbR^n}\int_t^T   |W^{k}_m(r,x)-W^{k}(r,x)|^2\rho(x)\mathrm dr\mathrm dx \)^\frac 12  \cd  \(1+\dbE \int_{\dbR^n}\int_t^T  |  \wt f^{k,u}(r,x)|^2\rho(x)\mathrm dr\mathrm dx \)^\frac 12
\\
\ns\ds  \to0, \mbox{ as }m\to\i.
\ea$$
Similarly, from Lemma \ref{W-m-k-de-b2}  and Remark \ref{Re-A-mk}, we  have
$$\ba{ll}
\ns\ds\dbE \int_{\dbR^n}  \int_s^T  |\bar Y^{k,m,t,x,u} _r-\wt Y ^{k,t,x,u}_r |(\mathrm d  \bar A^{k,m,t,x,u}_r  +   \mathrm d\wt A ^{k,t,x,u}_r) \rho(x)\mathrm dx \\
\ns\ds\les   \(\dbE \int_{\dbR^n}\sup\limits_{r\in[t,T]}  |W^{k}_m(r,X_{r}^{t,x,u})-W^{k}(r,X_{r}^{t,x,u})|^2\rho(x) \mathrm d r  \mathrm dx \)^\frac 12\cd \( \dbE \int_{\dbR^n}(|\bar A^{k,m,t,x,u}_T |^2+|\wt A^{k,t,x,u}_T |^2) \rho(x)\mathrm dx \)^\frac 12  \\
  \ns\ds\les C_T  \(  \int_{\dbR^n}\sup\limits_{r\in[t,T]}  |W^{k}_m(r,x)-W^{k}(r,x)|^2\rho(x)\mathrm d r \mathrm dx \)^\frac 12\(1 +  \dbE  \int_{\dbR^n} |\wt A^{k,t,x,u}_T |^2 \rho(x)\mathrm dx \)^\frac 12 \to0, \  \mbox{as }m\to\i.
\ea$$
 Therefore,  by taking the limit in \eqref{Ito-bar-ti-Y}  we obtain
\bel{Z-mk-Zk}\lim\limits_{m\to\i}\dbE\int_{\dbR^n}\int_t^T|\bar Z^{k,m,t,x,u}_r  -\wt Z ^{k,t,x,u}_r|^2\rho(x)\mathrm dr \mathrm dx =0.\ee
%
% That is,
%the convergence  of  $\{\bar Z_\cd^{k,m,t,\cd,u }\}_{m\in\dbN^+}$  to  $\bar Z_\cd^{k,m,t,\cd,u }$ is strong  in $\cM^{2}_{\dbF^t}(t,T;L^2_\rho(\dbR^n;\dbR^n)) $. Furthermore, combined with
%

Combined with the Lipschitz continuity   of $f_m^k$ with respect to $y,z$    and $f_m^k\to f^k$ (see Remark \ref{Re-fmk-conv}), we get %
$$ \lim\limits_{m\to\i} \dbE\int_{\dbR^n}\!\int_t^T\!|f_m^k (r,X_r^{t,x,u},\bar Y_r^{k,m,t,x,u},\bar Z_r^{k,m,t,x,u },u_r)-f ^k (r,X_r^{t,x,u},\wt Y_r^{k, t,x,u},\wt Z_r^{k, t,x,u },u_r) |^2\rho(x)\mathrm dr\mathrm dx=0,$$
which yields
     $\wt f^{k,u} (r,x )=f^k (r,X_r^{t,x,u},\wt Y_r^{k,t,x,u},\wt Z_r^{k,t,x,u},u_r), $ $  \mathrm d P\otimes \mathrm  dr\otimes\rho(x)\mathrm  dx\text{-a.e.}$
Therefore, BSDE \eqref{BSDE-(i)-wtYZA} turns out to be  \eqref{BSDE-Wk}.
 Moreover, by the forward representations of $\bar A^{k,m,t,x,u}$ and
$\widehat A^{k,t,x,u}$,  for all $k\in\dbN^+,$ $s\in[t,T],$
\bel{Amk-Ak-strong}\lim\limits_{m\to\i}\dbE\int_{\dbR^n}|\bar A_{s}^{k,m,t,x,u}-\wt A_{s}^{k, t,x,u}|^2 \rho(x)\mathrm dx=0.\ee
The uniqueness of $ \wt A ^{k,t,x,u}$   is clear (refer to the proof in Proposition \ref{Pro-2.1}).

Next, we claim $\{\nabla_x W _m^k(\cd,\cd) \}_{m\in\dbN^+}$ is a Cauchy sequence in $L^2(t,T;L^2_\rho(\dbR^n;\dbR^n))$.
In fact, due to {\bf (ND)},  \eqref{W-mk-Y} and \eqref{Z-mk-Zk}, for any $m_1,m_2\in\dbN^+$, we know
\bel{Wmk-Wk-strong}\ba{ll}
 \ds  \int_t^T\!\!\int_{\dbR^n} | \nabla_x W _{m_1} ^k(r,x)  -  \nabla_x W_{m_2}^{k}(r,x)|^2  \rho(x)\mathrm dx\mathrm dr\\
 \ns\ds  \les C\int_t^T\!\!\int_{\dbR^n} |\si^\top (r,x  ) \nabla_x W _{m_1} ^k(r,x)  - \si^\top (r,x  ) \nabla_x W_{m_2}^{k}(r,x)|^2  \rho(x)\mathrm dx\mathrm dr\\
\ns\ds\les C\dbE\int_t^T\!\!\int_{\dbR^n}  |\si^\top (r,X_r^{t,x;u  }  )  \nabla_x W_{m_1}^k (r,X_r^{t,x;u  })  -\sigma^\top (r,X_r^{t,x;u  } ) \nabla _xW_{m_2}^{k}(r,X_r^{t,x;u  })|^2 \rho(x)\mathrm dx\mathrm dr\\
\ns\ds= C   \dbE\int_t^T\!\! \int_{\dbR^n}|\bar Z_r^{k,m_1,t,x,u}    -\bar Z_r^{k,m_2t,x,u  }|^2  \rho(x)\mathrm dx\mathrm dr\to 0 , \mbox{ as }m_1,m_2\to\i.
\ea\ee
Combined with  Proposition \ref{Cor-DWk to W}, the uniqueness of the limit implies
\bel{DWmk-to-Wk}  \lim\limits_{m\to\i}\int_t^T\!\!\int_{\dbR^n} | \nabla_x W _{m  } ^k(r,x)  -  \nabla_x W ^{k}(r,x)|^2  \rho(x)\mathrm dx\mathrm dr=0   .
\ee

Finally, combined with \eqref{Z-mk-Zk}, as   $m\to\i$ (extracting a subsequence    if necessary), we  get
\bel{si-wt-Z}\ba{ll}
 \ds \dbE\int_t^T\!\!\int_{\dbR^n} |\si^\top (r,X_r^{t,x,u  } )  \nabla _x W ^k (r,X_r^{t,x;u  })  -\wt Z_r^{k,t,x,u }|^2  \rho(x)\mathrm dx\mathrm dr\\
\ns\ds\les 2\dbE\int_t^T\!\!\int_{\dbR^n} \[|\si^\top (r,X_r^{t,x;u  }  )  \nabla_x W^k (r,X_r^{t,x;u  })  -\sigma^\top (r,X_r^{t,x;u  } ) \nabla _xW_m^{k}(r,X_r^{t,x;u  })|^2\\
\ns\ds\qq\qq\qq \q+|\si^\top (r,X_r^{t,x;u } ) \nabla_x W_m^{k}(r,X_r^{t,x;u  })  - \wt Z_r^{k,t,x,u} |^2\]\rho(x)\mathrm dx\mathrm dr\\
\ns\ds\les C  \int_t^T\!\! \int_{\dbR^n}  \! |  \nabla_x W  ^k(r,x)  -  \nabla_x W_m^{k}(r,x)|^2 \rho(x)\mathrm dx\mathrm dr +\dbE\int_t^T\!\! \int_{\dbR^n}\! |\bar Z_r^{k,m,t,x,u}    -\wt Z_r^{k,t,x,u  }|^2  \rho(x)\mathrm dx\mathrm dr\to 0. \!\!\!\!\!\!
\ea\ee
 So,
$
  \wt Z_s^{k, t,x,u }=\si^\top (s,X_s^{t,x,u } )\nabla_x W ^k(s,X_s^{t,x,u  }) ,  $  $\mathrm d P\otimes \mathrm ds\otimes\rho(x)\mathrm dx$-a.e.
\end{proof}

Before going further, we focus on the characterization  of the process $\wt A_\cd^{k,t,x,u  }$.
  For this, we make the following abbreviations, for $ (r,x,y,p,u)\in [0,T]\times\dbR^n\times \dbR\times\dbR^n\times U$,
    $$\ba{ll}
  \ns\ds \L_m^k(r,x,y,p,u) :=  b(r,x,u )  \cd p   +f   _m^k  \big(r,x,y,\si^\top (r,x)p,u  \big)    ,\\
    \ns\ds \L^k(r,x,y,p,u) :=  b(r,x,u ) \cd  p   +f   ^k  \big(r,x,y,\si^\top (r,x)p,u  \big)   ,\\
    \ns\ds \L (r,x,y,p,u) := b(r,x,u ) \cd  p   +f     \big(r,x,y,\si^\top (r,x)p,u  \big)   .\ea$$

\bl\label{Le-A-km-A}\sl Suppose {\bf(A1$'$)}, {\bf (A2)}, {\bf (A3)} and   {\bf(ND)}.   Then for all $k\in\dbN^+$, $s\in[t,T]$,  $u(\cd)\in\cU_{t,T}^t$, and for
$\rho(x)\mathrm dx$-a.e. $x\in\mathbb R^n$, we have
 \bel{A-k}\ba{ll}
\ns\ds \wt A_{s}^{k,t,x,u} =  \int_t^s\big[\sup\limits_{v\in U}\L^k (r,X_r^{t,x,u } ,(W^k ,\nabla_x W^k) (r,X_r^{t,x,u }),v ) \\
\ns\ds\qq\qq\qq\qq  -\L^k (r,X_r^{t,x,u } ,(W ^k ,\nabla_x W ^k)(r,X_r^{t,x,u }),u_r) \big]\mathrm dr,\ P\mbox{-a.s.}
\ea\ee

\el

\begin{proof}
%First, $\wt A ^{k,t,x,u}\in \cA_{\dbF^t}^{2,u}(t,T;\dbR)$ and $\widehat  A ^{ t,x,u}\in \cA_{\dbF^t}^{2,u}(t,T;\dbR)$ is obvious under the given conditions.
For convenience, we set
$$\ba{ll}
\ns\ds \sA_{s}^{k,t,x,u} :=  \int_t^s\big[\sup\limits_{v\in U}\L^k (r,X_r^{t,x,u } ,(W^k ,\nabla_x W^k) (r,X_r^{t,x,u }),v ) \\
\ns\ds\qq\qq\qq\qq  -\L^k (r,X_r^{t,x,u } ,(W ^k ,\nabla_x W ^k)(r,X_r^{t,x,u }),u_r) \big]\mathrm dr ,\q s\in[t,T].
\ea$$
Due to {\bf(A3)}, \eqref{Int-A-mk} is in fact
$$   \ba{ll}
\ns\ds
  \bar A_{s}^{k,m,t,x,u} =  \int_t^s\big[\sup\limits_{v\in U}\L_m^k (r,X_r^{t,x,u } ,(W_m^k ,\nabla_x W_m^k)(r,X_r^{t,x,u }),v )   -\L_m^k (r,X_r^{t,x,u } ,(W_m^k ,\nabla_x W_m^k) (r,X_r^{t,x,u }),u_r) \big]\mathrm dr.
 \ea $$
 Then, for all $s\in[t,T]$, $u(\cd)\in \cU_{t,T}^t$ and $k\in\dbN^+$,
\bel{barAmk-sA} \ba{ll}
\ns\ds \dbE\int_{\dbR^n}|\bar A_{s}^{k,m,t,x,u}-\sA_{s}^{k, t,x,u}|^2 \rho(x)\mathrm dx\\
%
%\ns\ds \les C_T\dbE\int_{\dbR^n}\int_t^T\Big(| \sup\limits_{u\in U}\L_m^k (r,X_r^{t,x,u } ,(W_m^k ,\nabla_x W_m^k)(r,X_r^{t,x,u }),u) \\
%%
%\ns\ds\hskip 2.8cm - \sup\limits_{u\in U} \L ^k (r,X_r^{t,x,u } ,(W^k ,\nabla_x W^k) (r,X_r^{t,x,u }),u ) |^2  \\
%%
%\ns\ds\hskip 2.5cm   +  |\L_m^k (r,X_r^{t,x,u } ,(W_m^k ,\nabla_x W_m^k)(r,X_r^{t,x,u }),u_r)  \\
%%
%\ns\ds\hskip 2.8cm- \L ^k (r,X_r^{t,x,u } ,(W^k ,\nabla_x W^k)(r,X_r^{t,x,u }),u_r ) |^2\Big) \rho(x)\mathrm dr \\
%%
\ns\ds \les C_T\dbE\int_{\dbR^n}\int_t^T \sup\limits_{v\in U} |\L_m^k (r,X_r^{t,x,u } ,(W_m^k ,\nabla_x W_m^k)(r,X_r^{t,x,u }),v)  \\
\ns\ds\hskip 3.2cm -  \L ^k (r,X_r^{t,x,u } ,(W^k ,\nabla_x W^k) (r,X_r^{t,x,u }),v ) |^2 \rho(x)\mathrm dr\mathrm dx \\
\ns\ds \les C_T \int_{\dbR^n}\int_t^T\sup\limits_{v\in U}  |  \L_m^k (r,x ,(W_m^k ,\nabla_x W_m^k) (r,x),v) -  \L ^k (r,x ,(W ^k ,\nabla_x W ^k) (r,x),v ) |^2\rho(x) \mathrm dr\mathrm dx \\
\ns\ds \les C_T  \int_{\dbR^n}\int_t^T\Big(\sup\limits_{v\in U} |  \L_m^k (r,x ,(W_m^k ,\nabla_x W_m^k) (r,x),v) -  \L _m^k (r,x ,(W ^k ,\nabla_x W ^k) (r,x),v ) |^2 \\
\ns\ds\q   \hskip 2cm+\sup\limits_{v\in U} |  \L_m^k (r,x ,(W ^k ,\nabla_x W^k) (r,x),v) -  \L ^k (r,x ,(W ^k ,\nabla_x W ^k) (r,x),v ) |^2\Big)\rho(x) \mathrm dr\mathrm dx \\
\ns\ds\les C_{T,k}\(\|  W^{k}_{m}  \cd,\cd) - W^{k}  \|_{\sW_x^1}^2   + \int_{\dbR^n}\int_t^T   \sup\limits_{v\in U} | (f_m^k-f^k) (r,x , W ^k (r,x),\si^\top(r,x)\nabla_x W^k  (r,x),v)   |^2 \rho(x) \mathrm dr\mathrm dx  \)\\
\ns\ds  \to0,\ \mbox{ as } m\to\i,
\ea\ee
  where we have used Lemma \ref{le-norm}, Remark \ref{Re-fmk-conv}, Proposition  \ref{Le-Wmk-Wk} and \eqref{DWmk-to-Wk}.

Combined  with \eqref{Amk-Ak-strong} and the uniqueness of the limit, we get $
\widetilde A_s^{k,t,\cdot,u}
=
\mathscr A_s^{k,t,\cdot,u}
$ in $
L_{\mathcal F_s^t}^{2}
(\Omega;L_\rho^2(\mathbb R^n;\mathbb R)).
$
Since both   admit a continuous version  in $s$, the equality \eqref{A-k} holds, for all $s\in[t,T]$, $\rho(x)\mathrm dx$-a.e., $P$-a.s.
  \end{proof}

Next, we study   the  properties of BSDE \eqref{BSDE-Wk}.
 For convenience, we set
 \bel{wt-K}  \wt K_s ^{k,t,x,u}:=k\int_t^s\big(\wt Y_r ^{k,t,x,u}-h(r,X_r^{t,x,u})\big)^-\mathrm dr,\q s\in[t,T], \q x\in\dbR^n .
\ee

\bl\label{Le-wt-K}\sl Assume {\bf(A1$'$)}, {\bf (A2)}, {\bf (A3)} and  {\bf(ND)}.  There exists some constant $C>0$ independent of $k\in\dbN^+$ such that
 \bel{wt-YZKA}\ba{ll}
 \ds\dbE\int_{\dbR^n}\sup\limits_{s\in[t,T]} |\wt Y_s ^{k,t,x,u}|^2 \rho(x)\mathrm dx+\dbE\int_t^T\int_{\dbR^n}|\wt Z_r ^{k,t,x,u}|^2\rho(x)\mathrm dx\mathrm dr\\
\ns\ds +  \int_{\dbR^n} \dbE\big[(\wt K_T ^{k,t,x,u} )^2 +  (\wt A_T^{k,t,x,u} )^2\big]\rho(x)\mathrm dx    \les  C \(1+\int_{\dbR^n}|x|^2\rho(x)\mathrm dx \).
\ea\ee
Moreover, \bel{wt-Yk-h}
\lim\limits_{k\to\i}\dbE\int_{\dbR^n} \int_t^T\big( \wt Y_s ^{k,t,x,u}-h(s,X_s^{t,x,u} )\big)^-\mathrm d \wt K_s ^{k,t,x,u}  \rho(x)\mathrm dx=0  .\ee

\el

\begin{proof}
First, we focus on \eqref{wt-YZKA}.
With the introduced $\wt K  ^{k,t,x,u}$, BSDE \eqref{BSDE-Wk} can be  rewritten as
\bel{wt Y-2}\ba{ll}
 \ds \wt Y_s ^{k,t,x,u}=\F(X_T^{t,x,u})+\int_s^T
f\big(r,X_r^{t,x,u} ,\wt Y_r ^{k,t,x,u},\wt Z_r^{k,t,x, u},u_r \big)\mathrm dr + \wt K_T ^{k,t,x,u}-\wt K_s ^{k,t,x,u}\\
 \ns\ds\qq\qq +  \wt A_T^{k,t,x,u}- \wt A_{s}^{k,t,x,u} -\int_s^T \wt Z_{r}^{k,t,x,u}\mathrm dB_r,\q  s\in[t,T].
\ea\ee
 By Lemma \ref{W-k-pro-1}-(iii) and  $\wt Y_s^{k,t,x,u}=  W^{k}(s,X_{s}^{t,x,u})$,    a.e. $s\in [t,T]$, $x\in\dbR^n$, $P$-a.s.,
 the following holds
 \bel{Y-k<}
  % \ns\ds |\wt Y_s ^{k,t,x,u}| =|W^k(s,X_s ^{t,x,u})|\les C(1+|X_s ^{t,x,u}|),\\
   %
 \dbE  \int_{\dbR^n}\sup\limits_{s\in[t,T]}|\wt Y_s ^{k,t,x,u}|^2 \rho(x)\mathrm dx    \les C_T  . \ee
Using   \eqref{Y-k<}, as well as $ \wt K_T ^{k,t,x,u}  \ges 0$ and $ \wt A_T ^{k,t,x,u}\ges 0$, $P$-a.s., we have
\bel{K-A}\ba{ll}
 \ds \int_{\dbR^n}\dbE\big[ (\wt K_T ^{k,t,x,u})^2  +  (\wt A_T^{k,t,x,u})^2\big] \rho(x)\mathrm dx  \les  \int_{\dbR^n}\dbE\big[(\wt K_T ^{k,t,x,u}  + \wt A_T^{k,t,x,u} )^2\big]\rho(x)\mathrm dx  \\
\ns\ds \les C_1 \int_{\dbR^n}\dbE\[ 1+\sup\limits_{r\in[t,T]}|X_r^{t,x,u}|^2+   |\wt Y_t ^{k,t,x,u}|^2   + \int_t^T
 |\wt Z_r^{k,t,x, u} |^2 \mathrm dr \] \rho(x)\mathrm dx \\
%p
\ns\ds \les C_1  \( 1+\int_{\dbR^n}|x|^2\rho(x)\mathrm dx +  \dbE \int_t^T\int_{\dbR^n} |\wt Z_r^{k,t,x, u} |^2 \rho(x)  \mathrm dx\mathrm dr  \) ,
\ea\ee
where $C_1$ is independent of $k$.

By applying It\^o's formula to $| \wt Y_s ^{k,t,x,u}|^2$, we get
$$\ba{ll}
 \ds  \dbE\int_{\dbR^n}|\wt Y_s ^{k,t,x,u}|^2\rho(x)\mathrm dx+\dbE\int_t^T\int_{\dbR^n}|\wt Z_r ^{k,t,x,u}|^2\rho(x)\mathrm dx\mathrm dr\\
\ns\ds=\dbE\int_{\dbR^n} \(|\F( X_T^{t,x,u})|^2+2 \int_t^T\wt Y_r ^{k,t,x,u} f\big(r,X_r^{t,x,u} ,\wt Y_r ^{k,t,x, u},\wt Z_r^{k,t,x, u},u_r \big)\mathrm dr\\
\ns\ds\qq\qq +2 \int_t^T\wt Y_r ^{k,t,x,u} \mathrm d(\wt K_r ^{k,t,x,u}+\wt A_r ^{k,t,x,u})\)\rho(x)\mathrm dx\\

\ns\ds \les C_2\(1+ \dbE\int_{\dbR^n}  \int_t^T |\wt Y_r ^{k,t,x,u}| \mathrm \rho(x)dr\mathrm dx\)\\
\ns\ds\q +2\dbE\int_{\dbR^n}\int_t^T  h(r,X_r ^{t,x,u}) \mathrm d\wt K_r ^{k,t,x,u} \rho(x)\mathrm d x+2\dbE\int_{\dbR^n} \int_t^T\wt Y_r ^{k,t,x,u} \mathrm d \wt A_r ^{k,t,x,u}\rho(x)\mathrm d x \\
\ns\ds \les C_2\(1 +\dbE\int_t^T\int_{\dbR^n}|\wt Y_r ^{k,t,x,u}|^2\rho(x)\mathrm d x\mathrm dr\)   +\l+\frac1\l\int_{\dbR^n}\dbE[( \wt K_T ^{k,t,x,u} )^2]\rho(x)\mathrm d x\\
\ns\ds \q+ \l \int_{\dbR^n}\dbE\[\sup\limits_{s\in[t,T]}|\wt Y_r ^{k,t,x,u} |^2 \]\rho(x)\mathrm dx+\frac{1}{\l} \int_{\dbR^n}\dbE[( \wt A_T ^{k,t,x,u})^2]\rho(x)\mathrm dx.
\ea$$
By selecting $\l=4 C_1$, and using \eqref{K-A}, \eqref{Y-k<}, we get
$$
\ds  \dbE\int_t^T\int_{\dbR^n}|\wt Z_r ^{k,t,x,u}|^2\rho(x)\mathrm dx\mathrm dr\les  C_3\(1+\int_{\dbR^n}|x|^2\rho(x)\mathrm dx \)  .
 $$
Combining the above with  \eqref{K-A} and \eqref{Y-k<}, we get
 \eqref{wt-YZKA}.
Note that, in the  above, $C_T$, $C_1$, $C_2$ and $C_3$    do not depend on $k$.

  Next,   \eqref{wt-Yk-h}   can be derived from  \eqref{wt-YZKA} and
\bel{lim-wt-Y-h}
\lim\limits_{k\to\i}\dbE\int_{\dbR^n} \sup\limits_{s\in[t,T]}| (\wt Y_s ^{k,t,x,u}-h(s,X_s^{t,x,u} ))^-|^2\rho(x)\mathrm dx=0.\ee
 Here we sketch the proof of \eqref{lim-wt-Y-h}.
First, for  $Y^{k,t,x,u}$ in \eqref{BSDE-k} introduced  as the penalization sequence of $Y^{t,x,u}$, we know, as $k\to\i$,
$$(Y_s^{k,t,x,u}-h(s,X_s^{t,x,u}))^-\downarrow 0, \q s\in [t,T],\   P\mbox{-a.s.}$$
(see  the proof of  Lemma 6.1 on Page 723  in \cite{KKPPQ-1997}).
Moreover, by   standard arguments of BSDE theory,  we  have
$$W^k(s,X_s^{t,x,u})\ges  Y_s^{k,s,X_s^{t,x,u},u}=Y_s^{k,t,x,u},\ s\in[t,T], \ P\mbox{-a.s.}$$
Then,  as $k\to\i$,
 $$( \wt Y_s ^{k,t,x,u}- h(s,X_s^{t,x,u}))^-=(W^k (s,X_s^{t,x,u})- h(s,X_s^{t,x,u}))^-\downarrow 0 ,\ s\in[t,T] ,\  x\in\dbR^n,\   P\mbox{-a.s.}$$
  Moreover,  Dini's theorem implies that the convergence is uniform  in $s\in[t,T]$. On the other hand, for all $s\in[t,T]$, $x\in\dbR^n$, $P$-a.s.,
$$\ba{ll}
\ns\ds (\wt Y_s ^{k,t,x,u}-h(s,X_s^{t,x,u} ))^- \les (h(s,X_s^{t,x,u} )-\wt Y_s ^{0,t,x,u})^+= (h(s,X_s^{t,x,u} )-W^1 (s,X_s^{t,x,u}))^+\\
\ns\ds \les |h(s,X_s^{t,x,u} )|+|W^1 (s,X_s^{t,x,u})|.\ea$$
Hence, we can apply the dominated convergence theorem to get \eqref{lim-wt-Y-h}.
\end{proof}

Finally, we present the   characterization of $W(\cd,X_{\cd}^{t,x,u})$.

\bp\label{Pro-2.3}  \sl Suppose {\bf(A1$'$)}, {\bf (A2)}, {\bf (A3)} and  {\bf(ND)} hold true. Then the following assertions hold.

(i) For every $t\in[0,T]$,   and $u(\cdot)\in\mathcal U_{t,T}^t$,  $\rho(x)dx$-a.e., there exists    a unique  process  $  \h V^{t,x,u}\in\cA_{\dbF^t}^{2}(t,T;\dbR)  $   such that, for
$$ W(s,X_{s}^{t,x,u}) =  \h Y_{s}^{t,x,u},\q  \si^\top\big(s,X_s^{t,x,u}  \big)\nabla_x W\big(s,X_{s}^{t,x,u}\big)   =\h Z_{s}^{t,x,u},\ \mathrm  d P\otimes \mathrm ds\otimes\rho(x)\mathrm dx\text{-a.e.},$$
the couple
    $( \h Y^{t,x,u} ,\h Z^{t,x,u})\in  \cS^{2}_{\dbF^t}(t,T; \dbR )\times \cM^{2}_{\dbF^t}(t,T; \dbR^n )$
is the unique solution of  the following BSDE
\bel{p}\ba{ll}
 \ds \h   Y_s ^{t,x,u}=W(T,X_T^{t,x,u})+\int_s^T
f\big(r,X_r^{t,x,u} ,\h Y_r ^{t,x, u},\h Z_r^{t,x, u},u_r \big)\mathrm dr  \\
   \ns\ds\qq\qq+ \h V_T ^{t,x,u}-\h V_s ^{t,x,u}-\int_s^T \h Z_{r}^{t,x,u}\mathrm dB_r,\qq s\in[t,T],\quad P\text{-a.s.}
\ea\ee

(ii) The process $\h V^{t,x,u} $admits the decomposition $  \h V_\cd^{t,x,u} =  \h K_\cd^{t,x,u}+ \h A_\cd^{t,x,u} $, where $\widehat A^{t,x,u}$ and $\widehat K^{t,x,u}$ are the
 limits of $\widetilde A^{k,t,x,u}$ and
$\widetilde K^{k,t,x,u}$ in the following sense,
$$\ba{ll}
\ns\ds
\lim_{k\to\infty}
\mathbb E\int_{\mathbb R^n}
\sup_{s\in[t,T]}
|\widetilde A_s^{k,t,x,u}-\widehat A_s^{t,x,u}|^2\rho(x)\mathrm dx=0,\\
\ns\ds \lim_{k\to\infty}
\mathbb E\int_{\mathbb R^n}
\sup_{s\in[t,T]}
|\widetilde K_s^{k,t,x,u}-\widehat K_s^{t,x,u}|^2\rho(x)\mathrm dx=0.
\ea$$
 Moreover, for $\rho(x)\mathrm dx$-a.e. $x\in\mathbb R^n$,
 \bel{hY-h-V}  \ba{ll}
\ds\widehat  A_s^{ t,x,u} =  \int_t^s\big[\sup\limits_{v\in U}\L (r,X_r^{t,x,u } ,(W ,\nabla_x W)  (r,X_r^{t,x,u }),v ) -\L (r,X_r^{t,x,u } ,(W ,\nabla_x W)  (r,X_r^{t,x,u }),u_r) \big] \mathrm dr,
\ea\ee
 for all $s\in[t,T]$, $P$-a.s. In addition,
$$\dbE\int_{\dbR^n}\int_t^T( \h Y_s ^{t,x,u}-h(s,X_s^{t,x,u} ))\mathrm d\h K_s ^{t,x,u} \rho(x)\mathrm dx=0.$$
   \ep

\begin{proof}
  (i)
From Lemma  \ref{W-k-pro-1}-(ii) and $\wt Y_s^{k,t,x,u}=  W^{k}(s,X_{s}^{t,x,u})$,   for any $(s,\o)\in [t,T]\times\O$ and $x\in\dbR^n$,  we see that $\{\wt Y_s ^{k,t,x,u}\}_{k\in\dbN^+}$ is   increasing w.r.t.$\ k$ and   converges  pointwise,  the
  limit process is denoted  by   $\h Y_s^{t,x,u} $. From     \eqref{wt-YZKA} and the dominated convergence theorem  we know  that the convergence is strong in $\cM^{2}_{\dbF^t}(t,T;L^2_\rho(\dbR^n;\dbR))$.
Moreover, combining   Proposition \ref{Le-Wmk-Wk} with the uniqueness of the limit, we have  $\h Y_s^{t,x,u} = W(s,X_s^{t,x,u })$,  a.e. $s\in [t,T]$, $x\in\dbR^n$, $P$-a.s.

For fixed $(\omega,x)$, the set
$
\Gamma_{\omega,x}
:=
\left\{
(s,X_s^{t,x,u}(\omega)):s\in[t,T]
\right\}
 $
is compact in $[t,T]\times\mathbb R^n$.   As $W^k(s,X_s^{t,x,u}(\omega)) \uparrow W (s,X_s^{t,x,u}(\omega)) $, Dini's theorem implies
that
$$
\sup_{s\in[t,T]}
\left|
W^k(s,X_s^{t,x,u}(\omega))
-
W(s,X_s^{t,x,u}(\omega))
\right|
\longrightarrow0.
$$
Moreover, by the uniform boundedness of $W^k$ and $W$,
and the dominated convergence theorem,
\bel{Yk-Y-sup}
\lim_{k\to\infty}
\mathbb E\int_{\mathbb R^n}
\sup_{s\in[t,T]}
\big|
\widetilde Y_s^{k,t,x,u}
-
\widehat Y_s^{t,x,u}
\big|^2
\rho(x)\mathrm dx
=0.
\ee

Next, by rewriting \eqref{wt Y-2} into the     forward form, we get
$$\ba{ll}
 \ds     \wt V_{s}^{k, t,x,u}  := \wt K_{s}^{k, t,x,u} +\wt A_{s}^{k, t,x,u} =-\wt Y_s ^{k, t,x,u}+\wt Y_t ^{k,t,x,u} -\int_t^s
 f \big(r,X_r^{t,x,u} ,\wt Y_r ^{k ,t,x,u},\wt Z_r^{k,t,x,u},u_r \big)\mathrm dr \\
\ns\ds\qq\qq\qq\qq\qq\qq\qq +\int_t^s\wt Z_{r}^{k, t,x,u}\mathrm  dB_r,\q  s\in[t,T] , \ P\mbox{-a.s.}
\ea$$
Combined with   the weak  compactness  of  $\{\wt Z_\cd^{k,t,\cd,u}\}_{k\in\dbN^+}$,  and $\{\wt V_{T}^{k, t,\cd,u}  \}_{k\in\dbN^+}$  in $\cM^{2}_{\dbF^t}(t,T;L^2_\rho(\dbR^n;\dbR^n))$ and $L^{2,u}_{\cF^t_T}(\O;L^2_\rho(\dbR^n;\dbR)) $ (see \eqref{wt-YZKA}), resp.,
   we have the   weak convergence $\widetilde V_s^{k,t,\cdot,u}
\rightharpoonup
\widehat V_s^{t,\cdot,u}$ in $L^{2}_{\cF_s ^t }(\O;L^2_\rho(\dbR^n;\dbR))$,  as $k\to\i,$ where
$$  \h V_s^{t,x,u}:= -  \h Y_s ^{t,x,u}+   \h Y_t ^{t,x,u} -\int_t^s
  f^{ u}(r,x) \mathrm dr     +  \int_t^s   \h Z_{r}^{t,x,u}\mathrm dB_r, \ s\in[t,T],\  P\mbox{-a.s.},
$$
 and  $f^u$ denotes the weak limit of
 $
f\big(
\cdot,X_\cdot^{t,\cdot,u},
\widetilde Y_\cdot^{k,t,\cdot,u},
\widetilde Z_\cdot^{k,t,\cdot,u},
u_\cdot
\big).
$

The continuity of   $\widehat V^{t,x,u}$ follows from the above representation. The monotonicity follows by the same argument as
in the proof of Proposition \ref{Pro-2.2}.
Moreover, $\widehat V_t^{t,x,u}=0$, and
$$
\mathbb E\int_{\mathbb R^n}
|\widehat V_T^{t,x,u}|^2\rho(x)\mathrm dx
\les
\liminf_{k\to\infty}
\mathbb E\int_{\mathbb R^n}
|\widetilde V_T^{k,t,x,u}|^2\rho(x)\mathrm dx
<\infty.
$$
Consequently, for $\rho(x)\mathrm dx$-a.e. $x$,
$
\widehat V^{t,x,u}
\in
\mathcal A_{\dbF^t}^{2}(t,T;\mathbb R).
$

With the above preparation,  we can     apply Theorem 2.1  in  \cite{Peng-1999}.  Since $\h V_\cd^{t,x,u} $ is   continuous,    the result of Theorem 2.1  in  \cite{Peng-1999}    is applicable
with $p=2$; see \cite[Page 483]{Peng-1999}.
Therefore,
\bel{Zk-Z-int}\ba{ll}
\ns\ds   \lim\limits_{k\to\i}\dbE\int_{\dbR^n}\int_t^T|\wt Z^{k,t,x,u}_r  -\h Z ^{t,x,u}_r|^2 \rho(x)\mathrm dr\mathrm dx =0,\\
\ns\ds   \lim\limits_{k\to\i}\dbE\int_{\dbR^n}\int_t^T|f \big(r,X_r^{t,x,u} ,\wt Y_r ^{k ,t,x,u},\wt Z_r^{k ,t,x,u},u_r \big)   - f^{ u}(r,x)|^2 \rho(x)\mathrm dr\mathrm dx =0.
\ea\ee
Combined with the Lipschitz continuity of $f$ with respect to $y$ and $z$, we get
$$ f^{ u}(r,x) =f \big(r,X_r^{t,x,u} ,\h Y_r ^{ t,x,u},\h  Z_r^{ t,x,u},u_r \big) ,  \qquad
\mathrm dP\otimes \mathrm dr\otimes \rho(x)\mathrm dx\text{-a.e.} $$
Moreover, we have $\ds\lim\limits_{k\to\i}\dbE\int_{\dbR^n}\int_t^T|\wt V^{k,t,x,u}_r   -\h V ^{t,x,u}_r|^2 \rho(x) \mathrm dr  \mathrm dx =0.$
Consequently, taking the limit in BSDE \eqref{wt Y-2} yields  \eqref{p}.
%%
%%
%\bel{ p-V}\ba{ll}
% \ds \h   Y_s ^{t,x,u}=W(T,X_T^{t,x,u})+\int_s^T
% F \big(r,X_r^{t,x,u} ,\h Y_r ^{t,x, u},\h Z_r^{t,x, u},u_r \big)\mathrm dr \\
%   %
%   \ns\ds\qq\qq+ \h V_T ^{t,x,u}-\h V _s ^{t,x,u}   -\int_s^T \h Z_{r}^{t,x,u}\mathrm dB_r,\qq s\in[t,T],\ P\mbox{-a.s.}
%\ea\ee
%%
 %
 We remark that the uniqueness of $\h V_\cd^{t,\cd,u}$  is similar to the proof in Proposition \ref{Pro-2.1}.

Furthermore,  by the Burkholder-Davis-Gundy inequality, we get
$$
\begin{aligned}
&\mathbb E\int_{\mathbb R^n}
\sup_{s\in[t,T]}
|\widetilde V_s^{k,t,x,u}-\widehat V_s^{ t,x,u}|^2\rho(x)\mathrm dx  \\
&\les
C\mathbb E\int_{\mathbb R^n}\[
\sup_{s\in[t,T]}
|\widetilde Y_s^{k,t,x,u}-\widehat Y_s^{t,x,u}|^2  +\int_t^T
|\widetilde Z_r^{k,t,x,u}-\widehat Z_r^{t,x,u}|^2  \mathrm dr  \\
&\qquad\qq\q
+
 \int_t^T
\big|
f\big(
r,X_r^{t,x,u},
\widetilde Y_r^{k,t,x,u},
\widetilde Z_r^{k,t,x,u},
u_r
\big)
-
f\big(
r,X_r^{t,x,u},
\widehat Y_r^{t,x,u},
\widehat Z_r^{t,x,u},
u_r
\big)
\big|^2
\mathrm dr\]\rho(x)\mathrm dx .
\end{aligned}
$$
Therefore,  using \eqref{Yk-Y-sup} and \eqref{Zk-Z-int},
\bel{K+A-k-strong}\lim\limits_{k\to\i}\mathbb E\int_{\mathbb R^n}
\sup_{s\in[t,T]}
|\widetilde V_s^{k,t,x,u}-\widehat V_s^{ t,x,u}|^2\rho(x)\mathrm dx  =0.\ee

Similarly to the proofs of \eqref{Wmk-Wk-strong} and \eqref{si-wt-Z}, we  have
\bel{Nabla-Wk-W}
   \lim\limits_{k\to\i}\int_t^T\!\!\int_{\dbR^n} | \nabla_x W  ^k(r,x)  -  \nabla_x W  (r,x)|^2  \rho(x)\mathrm dx\mathrm dr=0   ,
\ee
and   $\si^\top\big(s,X_s^{t,x,u}  \big)\nabla _xW\big(s,X_{s}^{t,x,u}\big)=\h Z_s^{t,x,u} $, $P\otimes \mathrm  dr\otimes \rho(x)\mathrm dx\text{-a.e.}$

\ss

(ii) Now, we focus on the decomposition of $\h V ^{t,x,u} $.  Notice that from the definition of $f^k$ and $\h A ^{t,x,u} $ in \eqref{hY-h-V} , we have
  $$\ba{ll}
\ns\ds \dbE\int_{\dbR^n}\sup_{s\in[t,T]}|\wt A_{s}^{k, t,x,u}-\widehat A_{s}^{ t,x,u} |^2 \rho(x)\mathrm dx\\
\ns\ds \les C_T\dbE\int_{\dbR^n}\int_t^T \sup\limits_{v\in U} |\L  (r,X_r^{t,x,u } ,(W^k ,\nabla_x W^k) (r,X_r^{t,x,u }),v )   \\
\ns\ds\hskip 3.2cm -  \L (r,X_r^{t,x,u } ,(W  ,\nabla_x W ) (r,X_r^{t,x,u }),v ) |^2 \rho(x)\mathrm dr\mathrm dx  \\
\ns\ds \les C_T \int_{\dbR^n}\int_t^T\sup\limits_{v\in U}  |  \L  (r,x ,(W^k ,\nabla_x W^k) (r,x),v) -  \L  (r,x ,(W ,\nabla_x W ) (r,x),v) |^2\rho(x) \mathrm dr\mathrm dx \\
\ns\ds\les C_T\|  W^{k}    - W   \|_{\sW_x^1}^2  \to0,\q \mbox{as }  k\to\i.
\ea$$
  Then, putting $\h K^{t,x,u}_s: =\h V^{t,x,u}_s- \h A^{t,x,u}_s,$ $s\in[t,T],$ $x\in\dbR^n$,  $P$-a.s., from \eqref{K+A-k-strong}, we get
\bel{lim-Kk}
\lim\limits_{k\to\i}\dbE\int_{\dbR^n}\sup_{s\in[t,T]}|\wt K^{k,t,x,u}_r   -\h K^{t,x,u}_r|^2 \rho(x) \mathrm dx =0.\ee
Passing to a
subsequence if necessary, as  $k\to\i$,  we have
$$
\sup_{s\in[t,T]}
\big|
\widetilde K_s^{k,t,x,u}
-
\widehat K_s^{t,x,u}
\big|
\longrightarrow0,
\qquad
\mathrm d P\otimes\rho(x)\mathrm dx\text{-a.e.}
$$
Since each $\widetilde K^{k,t,x,u}$ is continuous and increasing, the limit $\widehat K^{t,x,u}$ is also continuous and increasing.
Then the associated Stieltjes measures converge weakly on
$[t,T]$, namely,
$$
\mathrm d\widetilde K_s^{k,t,x,u}
\Rightarrow
\mathrm d\widehat K_s^{t,x,u},
\qquad
\mathrm dP\otimes\rho(x)\mathrm dx\text{-a.e.}
$$
Therefore, for   the continuous process
$ (
\widehat Y _\cd^{t,x,u}
-
h( \cd,X_\cd^{t,x,u}))^-
$,
we have
$$
\int_t^T
( \h Y_s ^{t,x,u}-h(s,X_s^{t,x,u} ))^-\,\mathrm d\widetilde K_s^{k,t,x,u}
\to
\int_t^T
( \h Y_s ^{t,x,u}-h(s,X_s^{t,x,u} ))^-\,\mathrm d\widehat K_s^{t,x,u},
\quad
\mathrm d P\otimes\rho(x)\mathrm dx\text{-a.e.}
$$
 Furthermore, by the uniform boundedness of $\widehat Y$ and $h$, and the
uniform $L^2$-estimate of $\widetilde K_T^{k,t,x,u}$ and
$\widehat K_T^{t,x,u}$, the family
$
\Big\{
\Big|
\int_t^T
(\widehat Y_s^{t,x,u}-h(s,X_s^{t,x,u}))^-
\,d\widetilde K_s^{k,t,x,u}
-
\int_t^T
(\widehat Y_s^{t,x,u}-h(s,X_s^{t,x,u}))^-
\,d\widehat K_s^{t,x,u}
\Big|
\Big\}_{k\ges1}
$
is uniformly integrable with respect to $\mathrm d P\otimes\rho(x)\mathrm dx$. Hence,   Vitali's convergence
theorem yields
$$
\lim_{k\to\infty}
\mathbb E\int_{\mathbb R^n}
\Big|
\int_t^T
(\widehat Y_s^{t,x,u}-h(s,X_s^{t,x,u}))
\,\mathrm d\widetilde K_s^{k,t,x,u}
-
\int_t^T
(\widehat Y_s^{t,x,u}-h(s,X_s^{t,x,u}))
\,\mathrm d\widehat K_s^{t,x,u}
\Big|
\rho(x)\mathrm dx
=0.
$$

 On the other hand, from \eqref{wt-YZKA} and   \eqref{Yk-Y-sup}, we have
 $$\ba{ll}
\ns\ds \dbE \int_{\dbR^n}\int_t^T| \wt Y_s ^{k,t,x,u}-\h Y_s ^{t,x,u} | \mathrm d \wt K_s ^{k,t,x,u}\rho(x)\mathrm dx   \\
\ns\ds \les \big(\dbE \int_{\dbR^n}\sup\limits_{s\in[t,T]} |\wt Y_s ^{k,t,x,u}-\h Y_s ^{t,x,u}|^2  \rho(x)\mathrm dx \big)^\frac12 \big(\dbE  \int_{\dbR^n} |\wt K_T ^{k,t,x,u} | ^2\rho(x)\mathrm dx  \big)^\frac12
%%
%\ns\ds \les  C \big(\dbE \int_{\dbR^n}\sup\limits_{s\in[t,T]} |W^k(s, X_s ^{t,x,u})-W( s,X_s ^{t,x,u})|^2  \rho(x)\mathrm dx \big)^\frac12 \\
%%
%\ns\ds =C \big(\dbE \int_{\dbR^n}\sup\limits_{s\in[t,T]} |W^k(s, x)-W( s,x)|^2  \rho(x)\mathrm dx \big)^\frac12
 \to0,\q \mbox{as } k\to\i.
 \ea$$
Consequently,
$$
\begin{aligned}
&\mathbb E\int_{\mathbb R^n}
\int_t^T
(\widehat Y_s^{t,x,u}-h(s,X_s^{t,x,u}))
\,\mathrm d\widehat K_s^{t,x,u}
\rho(x)\mathrm dx       =
\lim_{k\to\infty}
\mathbb E\int_{\mathbb R^n}
\int_t^T
(\widetilde Y_s^{k,t,x,u}-h(s,X_s^{t,x,u}))
\,\mathrm d\widetilde K_s^{k,t,x,u}
\rho(x)\mathrm dx .
\end{aligned}
$$
 Recall  the definition of $\widetilde K^{k,t,x,u}$ and that
$$
\int_t^T
(\widetilde Y_s^{k,t,x,u}-h(s,X_s^{t,x,u}))
\,\mathrm d\widetilde K_s^{k,t,x,u}
 =-\int_t^T
(\widetilde Y_s^{k,t,x,u}-h(s,X_s^{t,x,u}))^-
\,\mathrm d\widetilde K_s^{k,t,x,u}.
$$
 Then by \eqref{lim-wt-Y-h} and \eqref{wt-YZKA},
we have
$$
\begin{aligned}
&\Big|\mathbb E\int_{\mathbb R^n}
\int_t^T
(\widetilde Y_s^{k,t,x,u}-h(s,X_s^{t,x,u}))
\,\mathrm d\widetilde K_s^{k,t,x,u}
\rho(x)\mathrm dx    \Big|   \\
&\les
\(
\mathbb E\int_{\mathbb R^n}
\sup_{s\in[t,T]}
\Big|
\big(
\widetilde Y_s^{k,t,x,u}
-
h(s,X_s^{t,x,u})
\big)^-
\Big|^2
\rho(x)\mathrm dx
\)^{1/2}    \cd
\(
\mathbb E\int_{\mathbb R^n}
|\widetilde K_T^{k,t,x,u}|^2\rho(x)\mathrm dx
\)^{1/2}
\to0.
\end{aligned}
$$
 Therefore,
$ \ds
\mathbb E\int_{\mathbb R^n}
\int_t^T
(\widehat Y_s^{t,x,u}-h(s,X_s^{t,x,u}))
\,\mathrm d\widehat K_s^{t,x,u}
\rho(x)\mathrm dx
=0.
$
\end{proof}

 \section{Sobolev weak solution of the HJB equation with obstacle}

In this section, we prove that the value function $W$, together with a suitable
positive Radon measure, is the unique Sobolev weak solution of the HJB
obstacle equation \eqref{HJB}. Under the standing assumption that $\si$ is
independent of the control variable $u$, we first introduce the definition
of Sobolev weak solution for \eqref{HJB}.

%In this section, we show that the value function $W$, together with a
%suitable positive Radon measure $\kappa$, is a Sobolev weak solution of the
%HJB obstacle equation \eqref{HJB}. We further establish a stochastic-flow
%representation of the solution pair and prove its uniqueness within the
%class of Sobolev weak solutions satisfying this representation.

 \bde\label{Def-weaksolution}\sl We say that $(W,\kappa) $ is the  Sobolev weak solution of the  HJB  equation with obstacle \eqref{HJB}, if

 \noindent {\rm{(i)}} $ W (\cd,\cd)\in \sW_x^1\cap C([0,T]\times \dbR^n;\dbR)$,  $W(\cd,\cd)\ges h(\cd,\cd)$ and $W(T,\cd)=\F(\cd)$;

 \noindent {\rm{(ii)}} $\k$ is a positive Radon measure such that $\ds\int_0^T\int_{\dbR^n}\rho(x)\mathrm d \k(t,x)<\i.$ Moreover, $\kappa$ is supported on the contact set $\{W=h\}$, that is,
$
\mathrm d\kappa=\mathbf 1_{\{W=h\}}\mathrm d\kappa .
$

    \noindent {\rm{(iii)}}  For any test function $\phi \in C^{1,\i} _c([0,T]\times\dbR^n;\dbR )$ and  $t\in [0,T]$,
 \bel{equ-0}\ba{ll}
\ds\int_t^T  \int_{\dbR^n}  W (r,x) \frac\partial{\partial r}\phi (r,x) \mathrm dx\mathrm dr+ \int_{\dbR^n}W(t,x) \phi (t,x)\mathrm dx - \int_{\dbR^n}   \Phi(x)   \phi (T,x)  \mathrm dx\\
\ns\ds=-  \int_t^T \int_{\dbR^n}\big( \nabla_x W (r,x)^\top a(r,x )  \nabla_x \phi (r,x)-  W (r,x) \mbox{div}[  A  (r,x   )\phi (r,x) ] \big)\mathrm dx\mathrm dr\\
\ns\ds \q  +  \int_t^T \int_{\dbR^n} \sup\limits_{u\in U} \big[  f \big(r,x, W (r,x),\si ^\top(r,x ) \nabla_x  W (r,x),u  \big) +b(r,x,u )\cd\nabla_xW (r,x) \big]   \cd\phi (r,x)\mathrm dx\mathrm dr\\
\ns\ds\q + \int_t^T \int_{\dbR^n} \phi (r,x) {\bf 1}_{\{W=h\}} (r,x) \mathrm d\k(r,x)  ,
 \ea\ee
where   $\ds A_i (r,x ):=\frac 12 \sum\limits_{k=1}^n \frac {\partial(\si\si^\top  (r,x))_{k,i}}{\partial x_k} $,
  $(r,x)\in[0,T]\times\dbR^n$, $i=1,\cds, n$.

 \ede

 \bt\label{Th-k}\sl Assume that  the conditions {\bf(A1$'$)}, {\bf (A2)}, {\bf (A3)}  and   {\bf(ND)} hold. Then:

   (i) There exists some positive   Radon measure $\k$  such that $(W,\k)$ is  the   Sobolev solution of HJB  equation with obstacle \eqref{HJB}, where  $ W(\cd,\cd)$ is the value function defined in \eqref{VF}.

(ii) For all    bounded and  measurable functions $\f,\psi:[0,T]\times\dbR^n\to \dbR^+  $ and $u(\cd)\in\cU^t_{t,T}$,
the measure $\k$ satisfies
\bel{kappa-1}\ba{ll}
\ns\ds\int_{\dbR^n}\!\!\int_t^T\!\!\!\f(s,\hat X_s^{t,x,u} )J^{\hat X}_s(t,x)\psi(s,x){\bf 1}_{\{W=h\}}(s,x) \mathrm d\k(s,x) =  \int_{\dbR^n}\!\!\int_t^T\!\!\!\f(s,x ) \psi(s,X_s^{t,x,u})  \mathrm d\h K_s^{t,x,u}\mathrm d x, \ P\mbox{-a.s.},\!\!\!\!\!\!\!\!\!
\ea\ee
where $\h K^{t,\cd,u}_\cd$ is introduced  in Proposition \ref{Pro-2.3}.
 \et

%\no {\bf  Proof of Theorem \ref{Th-k}}
\begin{proof}

First, by Proposition \ref{Cor-DWk to W}, the value function $W(\cd,\cd)\in \sW_x^1$  and it is clear that   $W(\cd,\cd)\ges h(\cd,\cd)$ and $W(T,x)=\Phi(x)$.
Due to Lemma \ref{Classical-W-mk},
for any  test function $\phi \in C^{1,\i}_{c }([0,T]\times\dbR^n;\dbR )$,
 \bel{HJB-mk-t}\ba{ll}
\ns\ds \frac\partial{\partial t}W^{k}_{m}(r,x)\phi(r,x)  + \tr [a (r,x)D_x^2 W^{k}_{m}(r,x)]\phi(r,x) \\
\ns\ds +\sup\limits_{u\in U}\big[ b(r,x,u )\cd \nabla_x W^{k}_{m}(r,x)  +f^{k}_{m} \big(r,x,W^{k}_{m} (r,x),\si^\top (r,x)\nabla_x W^{k}_{m} (r,x),u \big) \big]\phi(r,x) =0, \\
%
%\ns\ds =\frac\partial{\partial t}W_m^{k}(t,x) \phi(t,x)+\sup\limits_{\a\in \sA} \Big\{\mathscr{L}_t^{\a} W^{k}_{m}(t,x)+f_m^k \big(t,x,W^{k}_{m}(t,x),\si^\top  (t,x,\a(t,x))\nabla_x W^{k}_{m}(t,x),\a(t,x)\big) \Big\} \phi(t,x) =0,
 \ea\ee
holds for all $m,k\in\dbN^+$ and $(r,x)\in[0,T]\times\dbR^n$.

 Integrating   the above equality, we get
  \bel{first-ineq}
 \ba{ll}
 \ds  \int_t^T\int_{\dbR^n}  \frac\partial{\partial r} W^{k}_{m}(r,x) \phi(r,x)\mathrm dx\mathrm dr+\int_t^T\int_{\dbR^n} \tr [a(r,x)\nabla_x^2 W^{k}_{m}(r,x)]\phi(r,x)\mathrm dx\mathrm dr  \\
 \ns\ds +\int_t^T\int_{\dbR^n}\sup\limits_{u\in  U}\big[ b(r,x,u ) \cd\nabla_x W^{k}_{m}(r,x)   +f^{k}_{m} \big(r,x,W^{k}_{m} (r,x),\si^\top (r,x)\nabla_x W^{k}_{m} (r,x),u \big) \big]\phi(r,x)   \mathrm dx\mathrm dr =0 .
 \ea
 \ee
By      integration by parts,
$$\ba{ll}
 \ds \int_t^T\int_{\dbR^n} \frac\partial{\partial r} W^{k}_{m}(r,x) \phi(r,x)\mathrm dx\mathrm dr \\
\ns\ds
= \int_{\dbR^n}\Phi_m(x) \phi(T,x)\mathrm dx- \int_{\dbR^n}W^{k}_{m}(t,x) \phi(t,x)\mathrm dx-\int_t^T\int_{\dbR^n}W^{k}_{m}(r,x) \frac\partial{\partial r}\phi(r,x)\mathrm dx\mathrm dr , \ea$$
and
$$\ba{ll}
 \ds  \int_{\dbR^n}  \tr [a(r,x)\nabla_x^2 W^{k}_{m}(r,x)] \phi(r,x)\mathrm dx\\
\ns\ds= -\int_{\dbR^n}\big( \nabla_x W^{k}_{m} (r,x)^\top a (r,x )  \nabla _x\phi (r,x)- W^{k}_{m} (r,x) \mbox{div}  [ A (r,x ) \phi (r,x)] \big)\mathrm dx,
%
%%\ns\ds=-\int_{\dbR^n} \cL_r^{u} W^{k}_{m}(r,x)\phi(t,x)dx
 \ea$$
 %
% \bel{cL-A}\ba{ll}
%\ns\ds   \cL_r^{{u} } W (r,x)\cd \phi (r,x): = \nabla W (r,x)a (r,x,u)  \nabla \phi (r,x) +   W (r,x) \mbox{div}\big[ b (r,x ,u)-A  (r,x,u)\big]\phi (r,x) ,\\
%%
%\ns\ds
% A_i (r,x,u):= \sum\limits_{k=1}^n \frac {\partial(a   (r,x,u))_{k,i}}{\partial x_k}.\ea\ee
%
 where
$
%\ns\ds   \cL_r^{{u} }W^{k}_{m} (r,x)\cd \phi (r,x): = \nabla W^{k}_{m} (r,x)a (r,x,u)  \nabla \phi (r,x)\\
% %
% \ns\ds\hskip4.3cm+  W^{k}_{m} (r,x) \mbox{div}\big[ (b-A)(r,x,u)\big]\phi (r,x) ,\\
%%
\ds A_i (r,x ):=  \sum\limits_{k=1}^n \frac {\partial(a (r,x ))_{k,i}}{\partial x_k}$, $i=1,\cds,n$.

Therefore,  \eqref{first-ineq}   becomes
%
% \bel{ }
% \ba{ll}
% \ns\ds \int_{\dbR^n}W^{k}_{m}(t,x) \phi(t,x)dx\int_t^T\int_{\dbR^n}W^{k}_{m}(t,x) \frac{\partial}{\partial t}\phi(t,x)dxdt\\
% %
% \ns\ds\ges     \int_{\dbR^n}\Phi_m^{k}(x) \phi(T,x)dx\int_t^T\int_{\dbR^n} \mathscr{L}_t^m W^{k}_{m}(t,x) \phi(t,x)dxdt\\
%%
% \ns\ds \int_t^T\int_{\dbR^n}f^k_m\big(t,x,W^{k}_{m}(t,x),DW^{k}_{m}(t,x)\si (t,x,u),u\big) \phi(t,x)dxdt ,
% %
% \ea
% \ee
%and
% \bel{ }
% \ba{ll}
% \ns\ds  \int_{\dbR^n}W^{k}_{m}(t,x) \phi(t,x)dx\int_t^T\int_{\dbR^n}W^{k}_{m}(t,x) \frac{\partial}{\partial t}\phi(t,x)dxdt\\
% %
% \ns\ds\les \int_{\dbR^n}\Phi_m^{k}(x) \phi(T,x)dx \int_t^T\int_{\dbR^n} \mathscr{L}_t^m W^{k}_{m}(t,x)\phi(t,x)\\
% %
% \ns\ds\int_t^T\int_{\dbR^n}f^k_m \big(t,x,W^{k}_{m}(t,x),DW^{k}_{m}(t,x)\si(t,x,u),u\big)\phi(t,x)dxdt -\int_t^T\int_{\dbR^n}\e \phi(t,x) dxdt
% %
% \ea
% \ee
%
   \bel{first-ineq-2}
 \ba{ll}
 \ds \int_{\dbR^n}W^{k}_{m}(t,x) \phi(t,x)\mathrm dx+\int_t^T\int_{\dbR^n}W^{k}_{m}(r,x) \frac\partial{\partial r} \phi(r,x)\mathrm dx\mathrm dr-   \int_{\dbR^n}\Phi_m(x) \phi(T,x)\mathrm dx \\
 \ns\ds=- \int_t^T\!\! \int_{\dbR^n}\( \nabla_x W^{k}_{m} (r,x)^\top a (r,x )  \nabla _x\phi (r,x)- W^{k}_{m} (r,x) \mbox{div}  [A (r,x ) \phi (r,x)] \)\mathrm dx \mathrm dr \\
 \ns\ds\q+\int_t^T\!\!\int_{\dbR^n}\sup\limits_{u\in  U}\big[ b(r,x,u )\cd \nabla_x W^{k}_{m}(r,x)   +f^{k}_{m} \big(r,x,W^{k}_{m} (r,x),\si^\top (r,x)\nabla_x W^{k}_{m} (r,x),u\big) \big]\phi (r,x)\mathrm dx \mathrm dr .
 \ea
 \ee
As $W^{k}_{m} (\cd,\cd) \to W^{k}(\cd,\cd)$ in $\sW_x^1$  (refer to Propositions \ref{Le-Wmk-Wk} and \ref{Cor-DWk to W}, \eqref{DWmk-to-Wk}),  and  $(\F_m,f_m^k)\to(\F,f^k)$ uniformly as $m\to\i$, taking the limit as    $m\to\i$ in  \eqref{first-ineq-2} yields
  \bel{W-k-ges}
 \ba{ll}
 \ds \int_{\dbR^n}W^{k}(t,x) \phi(t,x)\mathrm dx+\int_t^T\int_{\dbR^n}W^{k}(r,x)\frac\partial{\partial r}\phi(r,x)\mathrm dx\mathrm dr- \int_{\dbR^n}\Phi (x) \phi(T,x)\mathrm dx  \\
 %
% \ns\ds=-  \int_{\dbR^n}\( \nabla_x W^{k} (r,x)^\top a (r,x )  \nabla _x\phi (r,x)- W^{k}(r,x) \mbox{div}  ( A (r,x ) \phi (r,x) )\)\mathrm dx\\
% %
% \ns\ds\q+\int_t^T\!\!\int_{\dbR^n}\sup\limits_{u\in \dbU}\[ b(r,x,u(r,x)) \nabla_x W^{k} (r,x)   +f^{k}  \big(t,x,W^{k}  (r,x),\si^\top (r,x)\nabla_x W^{k}  (r,x),u(r,x)\big) \]\phi (r,x)\mathrm dx \mathrm dr\\
% %
  \ns\ds=- \int_t^T\!\!\int_{\dbR^n}\( \nabla_x W^{k} (r,x)^\top a (r,x )  \nabla _x\phi (r,x)- W^{k}(r,x) \mbox{div}   [A (r,x ) \phi (r,x)] \)\mathrm dx \mathrm dr \\
 \ns\ds\q+\int_t^T\!\!\int_{\dbR^n}\sup\limits_{u\in  U}\big[ b(r,x,u  ) \cd \nabla_x W^{k} (r,x)   +f   \big(r,x,W^{k}  (r,x),\si^\top (r,x)\nabla_x W^{k}  (r,x),u \big) \big]\phi (r,x)\mathrm dx \mathrm dr\\
 \ns\ds \q  +\int_t^T\int_{\dbR^n}k\big(W^{k}(r,x )-h(r,x)\big)^- \phi(r,x)\mathrm dx\mathrm dr.
 \ea\ee
 Indeed,  as $m\to \i$,
$$\ba{ll}\ns\ds \int_t^T\int_{\dbR^n}\sup\limits_{u\in  U}\big[ b(r,x,u )\cd \nabla_x W^{k}_{m}(r,x)   +f^{k}_{m} \big(r,x,W^{k}_{m} (r,x),\si^\top (r,x)\nabla_x W^{k}_{m} (r,x),u \big) \big]\phi(r,x)\mathrm dx\mathrm dr\\
\ns\ds \to \int_t^T\!\!\int_{\dbR^n}\sup\limits_{u\in  U}\big[ b(r,x,u  )\cd \nabla_x W^{k} (r,x)   +f^k   \big(r,x,W^{k}  (r,x),\si^\top (r,x)\nabla_x W^{k}  (r,x),u \big) \big]\phi (r,x)\mathrm dx \mathrm dr,
\ea$$
which comes from  the uniform convergence $f_m^k\to f^k$, the uniform Lipschitz
continuity of $f_m^k$, as well as the strong convergence of $W_m^k$ and $\nabla_xW_m^k$.

Next,  we set $\k_k(\mathrm dt,\mathrm dx):= k\big(W^{k}-h \big)^-(t,x )\mathrm dt \mathrm d x $ and $\l_k(\mathrm dt,\mathrm dx):=\rho(x)\k_k(\mathrm dt,\mathrm dx)$. Thanks to Lemma \ref{le-norm}, the definition of  $\wt K_\cd ^{k,t,x,u}$ in \eqref{wt-K}  as well as estimate \eqref{wt-YZKA}, we have
$$\ba{ll}
\ns\ds \l_k([0,T]\times\dbR^n ) = \int_0^T\int_{\dbR^n} \l_k(\mathrm dt,\mathrm dx)=\int_0^T\int_{\dbR^n}k\big(W^{k}-h \big)^-(t,x )\rho(x)\mathrm d x\mathrm dt \\
\ns\ds \les C \int_{\dbR^n}\dbE[\wt K_T^{k,0,x,u}]   \rho(x) \mathrm d x\les C\(1+\int_{\dbR^n}|x|^2\rho(x)\mathrm dx \)<\i  ,
\ea$$
where  $C $ does not depend on $k$.
Thus,
 $\{\l_k([0,T]\times\dbR^n )\}_{k\in\dbN^+}$ is uniformly bounded. We claim that it is  also tight.
For this, we only have  to prove that,
 for every $\epsilon>0$, there exists some constant $\beta>0$ such that
\bel{lam-tight}\int_0^T\int_{\dbR^n} {\bf 1}_{\{|x|\ges 2\b\}}\l_k(\mathrm ds,\mathrm dx)\les \epsilon,\q  \mbox{for all } k\in\dbN^+.\ee
 Indeed, we have, $P$-a.s.,
  $$   \int_0^T\int_{\dbR^n} {\bf 1}_{\{|x|\ges 2\b\}}\l_k(\mathrm ds,\mathrm dx)  =I_{1}^{\b,k}(\o)+ I_{2}^{\b,k}(\o)=\dbE\[I_{1}^{\b,k}(\o)+I_{2}^{\b,k}(\o)\], $$
where  $$\ba{ll}\ns\ds I_{1}^{\b,k}(\o):= \int_0^T\int_{\dbR^n} {\bf 1}_{\{|x|\ges 2\b\}} {\bf 1}_{\{|\hat X_s^{0,x;u}-x|\ges \b\}}  \l_k(\mathrm ds,\mathrm dx) ,\\
\ns\ds  I_{2}^{\b,k}(\o):=\int_0^T\int_{\dbR^n} {\bf 1}_{\{|x|\ges 2\b\}} {\bf 1}_{\{|\hat X_s^{0,x;u}-x|< \b\}}  \l_k(\mathrm ds,\mathrm dx).\ea $$

By applying Lemma 8.5 in \cite{IW}, there exists some $\b_0>0$ depending on $T$ and the bounds of $b,\si$, such that for all $\b>\b_0$ ,
 $$  \dbE[I_{1}^{\b,k}(\o)]\les   \int_0^T\int_{\dbR^n} P(\sup\limits_{s\in[0,T]}|\hat X_s^{0,x;u}-x|\ges \b) \l_k(\mathrm ds,\mathrm dx)\les  C_1  e^{-C\b^2}  . $$
 Therefore, when $\b$ is sufficiently large, $ \ds \dbE[I_{1}^{\b,k}(\o)]\les \frac \epsilon2.$

 Next, when $|x|\ges 2\b $ and $|\hat X_s^{0,x;u}-x|\les \b$, we have $|\hat X_s^{0,x;u}|\ges \b$. So, by using Proposition \ref{Pro-2.3} and Lemma \ref{Le-wt-K}, we know that
\bel{I-2-b}\ba{ll}
\ns\ds  \dbE[I_{2}^{\b,k}(\o)]\les  \dbE \int_0^T\int_{\dbR^n}  {\bf 1}_{\{|\hat X_s^{0,x;u} |\ges \b\}}\l_k(\mathrm ds,\mathrm dx) \\
\ns\ds = \dbE \int_0^T\int_{\dbR^n}  {\bf 1}_{\{|\hat X_s^{0,x;u} |\ges \b\}}\rho(x)k\big(W^{k}-h \big)^-(s,x )\mathrm d x\mathrm ds\\
\ns\ds =  \dbE  \int_0^T\int_{\dbR^n}  {\bf 1}_{\{|y |\ges \b\}} {\rho(  X_s^{0,y,u})}{J_s^{X}(  0,  y )}k\big(W^{k}-h \big)^-(s, X_s^{0,y,u})\mathrm d y\mathrm ds\\
\ns\ds \les  \dbE  \int_{\dbR^n} \rho(y)\rho(y)^{-1} {\bf 1}_{\{|y |\ges \b\}}\sup\limits_{s\in [0,T]}[ J_s^{X}(  0,  y ){\rho( X_s^{0,y,u})} ]\wt K_T^{k,0,y,u}  \mathrm d y \\
\ea\ee
$$
\ba{ll}
\ns\ds \les  \[\dbE  \int_{\dbR^n} \(\rho(y)^{-1} {\bf 1}_{\{|y |\ges \b\}}\sup\limits_{s\in [0,T]}[ J_s^{X}(  0,  y ){\rho( X_s^{0,y,u})} ]\)^2\rho(y)\mathrm dy\]^\frac 12\[  \dbE  \int_{\dbR^n}  | \wt K_T^{k,0,y,u} |^2 \rho(y)  \mathrm d y\]^\frac12   \\
\ns\ds \les  C\[\dbE  \int_{ |y |\ges \b } \(\rho(y)^{-1}\sup\limits_{s\in [0,T]}[ J_s^{X}(  0,  y ){\rho( X_s^{0,y,u})} ]\)^2\rho(y) \mathrm dy\]^\frac 12  \les \frac \epsilon 2  \ea
$$
 holds true, if $\b$ is large enough and
\bel{J-rho}\dbE  \int_{\dbR^n} \(\rho(x)^{-1} \sup\limits_{s\in [0,T]}[ J_s^{X}(  0,  x ){\rho( X_s^{0,x,u})} ]\)^2\rho(x) \mathrm dx <\i.
\ee

Indeed, by   standard moment estimates for stochastic flows,
$$
\sup_{x\in\mathbb R^n}
\mathbb E\[
\sup_{s\in[0,T]}
\Big|
\frac{\rho(X_s^{0,x,u})}{\rho(x)}
\Big|^4
\]\les \sup_{x\in\mathbb R^n}
\mathbb E\[
\sup_{s\in[0,T]}
\big(1+|X_s^{0,x,u}-x|^2\big)^{4q}
\] <\infty .
$$
Moreover, since $J_s^X(0,x)=\det(D_xX_s^{0,x,u})$, the standard estimates for the derivative flow yield
$$
\sup_{x\in\mathbb R^n}
\mathbb E\[
\sup_{s\in[0,T]}|J_s^X(0,x)|^4
\]<\infty .
$$
Then,
$$
\begin{aligned}
&\q \sup_{x\in\mathbb R^n}
\mathbb E\[
\sup_{s\in[0,T]}
\Big|
\frac{\rho(X_s^{0,x,u})J_s^X(0,x)}{\rho(x)}
\Big|^2
\]\\
& \les
\Big\{\sup_{x\in\mathbb R^n}
\mathbb E\[
\sup_{s\in[0,T]}
\Big|
\frac{\rho(X_s^{0,x,u})}{\rho(x)}
\Big|^4
\]
\Big\}^{1/2}
\Big\{\sup_{x\in\mathbb R^n}
\mathbb E\[
\sup_{s\in[0,T]}|J_s^X(0,x)|^4
\Big]
\Big\}^{1/2}
<\infty .
\end{aligned}
$$
Hence, \eqref{J-rho} holds. Consequently,  \eqref{lam-tight} follows, and so  we get the tightness of $\{\l_k([0,T]\times\dbR^n )\}_{k\in\dbN^+}$.
%$$\ba{ll}
% %
%\ns\ds \dbE  \int_{\dbR^n} \(\sup\limits_{s\in [0,T]}[\rho(X_s^{t,x,u})J(\hat X_s^{t,x,u})]\)^2\rho(x)^{-1}\mathrm dx \\
%%
%\ns\ds \les    \int_{\dbR^n}  \big(\dbE  [ \sup\limits_{s\in [0,T]}|\rho(X_s^{t,x,u})|^4]\big)^\frac12 \cd  \big(\dbE  [ \sup\limits_{s\in [0,T]}|J(\hat X_s^{t,x,u})|^4] \big)^\frac12  \rho(x)^{-1}\mathrm dx  \\
%%
%\ns\ds \les  C  \int_{\dbR^n}  \big(\dbE  [ \sup\limits_{s\in [0,T]}|\rho(X_s^{t,x,u})|^4]\big)^\frac12   \rho(x)^{-1}\mathrm dx       .\ea $$

 By choosing a suitable subsequence (denoted by itself), thanks to the tightness,  we have the existence of some positive measure $\l$ such that $\{\l_k\}_{k\in\dbN^+}$ converges weakly to $\l$, as $k\to\i$. Setting $\mathrm d\k(t,x):=\rho(x)^{-1}\mathrm d\l(t,x)$, we know $\k$ is a positive measure satisfying$\ds\int_0^T\int_{\dbR^n}\rho(x)\mathrm d
\k(t,x)<\i$. Then, for  any  continuous function $\phi(\cd,\cd)$ with the compact support with respect to $x\in\dbR^n$, we have
$$\ba{ll}
\ns\ds\int_t^T\int_{\dbR^n}k\big(W^{k}(r,x )-h(r,x)\big)^- \phi(r,x)\mathrm dx\mathrm dr= \int_t^T\int_{\dbR^n}\phi(r,x)\mathrm d\k_k(r,x)\\
\ns\ds =\int_t^T\int_{\dbR^n} \frac{\phi(r,x)}{\rho(x)}\mathrm d\l_k(r,x)\to \int_t^T\int_{\dbR^n}\frac{\phi(r,x)}{\rho(x)}\mathrm d\l(r,x)=\int_t^T\int_{\dbR^n}\phi(r,x)\mathrm d\k(r,x),\ \mbox{as } k\to\i.

\ea$$
 Therefore, letting $k\to\i$ in \eqref{W-k-ges} and using the Propositions \ref{Le-Wmk-Wk} and \ref{Cor-DWk to W}, for every  $\phi \in C^{1,\i}_{c }([0,T]\times\dbR^n;\dbR )$,  we get
\bel{W-1-ges}
 \ba{ll}
 \ds \int_{\dbR^n}W(t,x) \phi(t,x)\mathrm dx+\int_t^T\int_{\dbR^n}W(r,x)\frac\partial{\partial r}\phi(r,x)\mathrm dx\mathrm dr- \int_{\dbR^n}\Phi (x) \phi(T,x)\mathrm dx  \\
 \ns\ds=-\int_t^T\!\!\int_{\dbR^n}\big( \nabla_x W  (r,x)^\top a (r,x )  \nabla _x\phi (r,x)- W(r,x) \mbox{div}  [ A (r,x ) \phi (r,x) ] \big)\mathrm dx \mathrm dr\\
 \ns\ds\q+\int_t^T\!\!\int_{\dbR^n}\sup\limits_{u\in  U}\big[ b(r,x,u ) \cd\nabla_x W  (r,x)   +f   \big(r,x,W   (r,x),\si^\top (r,x)\nabla_x W  (r,x),u \big) \big]\phi (r,x)\mathrm dx \mathrm dr\\
 \ns\ds \q  +\int_t^T\int_{\dbR^n}\phi(r,x)  \mathrm d\k(r,x).
 \ea\ee

 Next, we focus on the probabilistic  interpretation  of $\k$.
Fixing any $u(\cd)\in\cU_{t,T}^t$,  two continuous functions $\f, \psi
:[0,T]\times\dbR^n\to  \dbR^+  $   with compact support and a continuous function  $\Th:\dbR^n\to\dbR^+$ with compact support, we have
$$\ba{ll}
\ns\ds\int_{\dbR^n}\int_t^T\f(s,\hat X_s^{t,x,u} ) J^{\hat X}_s(t,x)\psi(s,x)\Th(x)\mathrm d\k(s,x)\\
\ns\ds=\lim\limits_{k\to\i} \int_{\dbR^n}\int_t^T\f(s,\hat X_s^{t,x,u} )J^{\hat X}_s(t,x)\psi(s,x)\Th(x) k\big(W^{k}(s,x )-h(s,x)\big)^- \mathrm d s\mathrm dx\\
\ns\ds=\lim\limits_{k\to\i} \int_{\dbR^n}\int_t^T\f(s,x ) \psi(s,X_s^{t,x,u})\Th(X_s^{t,x,u}) k\big(W^{k}(s,X_s^{t,x,u} )-h(s,X_s^{t,x,u})\big)^- \mathrm d s\mathrm dx \\
\ns\ds=\lim\limits_{k\to\i} \int_{\dbR^n}\int_t^T\f(s,x ) \psi(s,X_s^{t,x,u})\Th(X_s^{t,x,u}) \mathrm d\wt K_s^{k,t,x,u}\mathrm d x\\
\ns\ds=  \int_{\dbR^n}\int_t^T\f(s,x ) \psi(s,X_s^{t,x,u})\Th(X_s^{t,x,u}) \mathrm d\h K_s^{t,x,u}\mathrm d x,\q  P\mbox{-a.s.},
\ea$$
which comes from the convergence of $\wt K_\cd^{k,t,\cd,u}$   to  $\h K_\cd^{t,\cd,u}$ shown in the proof of Proposition \ref{Pro-2.3}.

By taking $\Th=\Th_R$ to be a regularization of the indicator function of the ball of radius $R$ and passing to the limits with $R\to\i$, we get
\bel{kappa}\ba{ll}
\ns\ds\int_{\dbR^n}\int_t^T\f(s,\hat X_s^{t,x,u} )J^{\hat X}_s(t,x)\psi(s,x) \mathrm d\k(s,x) =  \int_{\dbR^n}\int_t^T\f(s,x ) \psi(s,X_s^{t,x,u})  \mathrm d\h K_s^{t,x,u}\mathrm d x,\q  P\mbox{-a.s.}
\ea\ee
Moreover, by   the monotone class theorem, we get \eqref{kappa}  for all   bounded, measurable functions $\f,\psi:[0,T]\times\dbR^n\to \dbR^+ $.

Further, Proposition \ref{Pro-2.3} implies
 $\ds \int_t^T( W(s,X_s ^{t,x,u})-h(s,X_s^{t,x,u} ))\mathrm d\h K_s ^{t,x,u} =0, $  $\mathrm d P\otimes\rho(x)\mathrm dx$-a.e.
Combined  with $W(\cd,\cd)\ges h(\cd,\cd)$, we have  $\mathrm d\h K_s ^{t,x,u}={\bf 1}_{\{W=h\}}(s,X_s ^{t,x,u})\mathrm d\h K_s ^{t,x,u}$  as measures on $[t,T]$,    $\mathrm dP\otimes\rho(x)dx$-a.e.    Therefore, by taking $\psi(s,x)={\bf 1}_{\{W=h\}}(s,x)$ in \eqref{kappa},  we get
\bel{kappa-2}\ba{ll}
\ns\ds\int_{\dbR^n}\int_t^T\f(s,\hat X_s^{t,x,u} )J^{\hat X}_s(t,x){\bf 1}_{\{W=h\}}(s,x) \mathrm d\k(s,x) =  \int_{\dbR^n}\int_t^T\f(s,x ) {\bf 1}_{\{W=h\}}(s,X_s ^{t,x,u})\mathrm d\h K_s^{t,x,u}\mathrm d x\\
\ns\ds =  \int_{\dbR^n}\int_t^T\f(s,x )  \mathrm d\h K_s ^{t,x,u}\mathrm d x=\int_{\dbR^n}\int_t^T\f(s,\hat X_s^{t,x,u} )J^{\hat X}_s(t,x) \mathrm d\k(s,x),\q  P\mbox{-a.s.}
\ea\ee
%
%By a standard monotone-class argument, we may choose a common full-measure set such that \eqref{kappa-2} holds for all bounded nonnegative Borel measurable functions $\varphi $.

For fixed $t$ and $u(\cdot)$, choose a common full-measure set
$\Omega_0$ such that, for every $\omega\in\Omega_0$,
$
\pi_\omega(s,x):=(s,\hat X_s^{t,x,u}(\omega))
$
is a Borel isomorphism of $[t,T]\times\mathbb R^n$ onto itself, and
$
J_s^{\widehat X}(t,x,\omega)>0,$ $
(s,x)\in[t,T]\times\mathbb R^n .
$
Fix $\omega\in\Omega_0$ and set
$$
\mathrm d\mu_\omega(s,x)
:=
J_s^{\widehat X}(t,x,\omega)\mathbf 1_{\{W=h\}}(s,x)\mathrm d\kappa(s,x),
\qquad
\mathrm d\nu_\omega(s,x)
:=
J_s^{\widehat X}(t,x,\omega)\mathrm d\kappa(s,x).
$$
By \eqref{kappa-2}, we have
$$
\int_{\dbR^n}\int_t^T
\varphi(\pi_\omega(s,x))\mathrm d\mu_\omega(s,x)
=
\int_{\dbR^n}\int_t^T
\varphi(\pi_\omega(s,x))\mathrm d\nu_\omega(s,x)
$$
for all bounded nonnegative  Borel measurable functions $\varphi$.

For every Borel set $B\subset [t,T]\times\mathbb R^n$, taking
$\varphi={\bf 1}_B$ gives
$
\mu_\omega(\pi_\omega^{-1}(B))
=
\nu_\omega(\pi_\omega^{-1}(B)).
$
Since $\pi_\omega$ is a Borel isomorphism, every Borel set $A$ can be written
as $A=\pi_\omega^{-1}(B)$ with $B=\pi_\omega(A)$. Hence
$
\mu_\omega(A)=\nu_\omega(A)
$
for every Borel set $A$, and therefore $\mu_\omega=\nu_\omega$.
Since
$
J^{\hat X}_s(t,x,\omega)>0,
$
we conclude that
$
\mathrm d\kappa(s,x)
=
{\bf 1}_{\{W=h\}}(s,x)\mathrm d\kappa(s,x).
$
Moreover, replacing $\mathrm d\kappa$ in the left-hand side of \eqref{kappa} by ${\bf 1}_{\{W=h\}}\mathrm  d\kappa$, we obtain the stated identity \eqref{kappa-1}.
 \end{proof}

To study the uniqueness of the Sobolev solution of \eqref{HJB}, we  need the following result.

\bl\label{Le-Uni}\sl Let $(W,\k)  $ be a Sobolev weak solution of  the HJB equation  with obstacle \eqref{HJB}. Then, for every $\phi \in C^{\i}_{c }(\dbR^n;\dbR )$ and  $u (\cd)\in\cU^t_{t,T}$, and all $s\in[t,T]$, the following holds, $P$-a.s.
$$\ba{ll}
\ds\int_s^T  \int_{\dbR^n}  W (r,x)  \mathrm d \Psi_t^u(r,x) \mathrm dx + \int_{\dbR^n}W(s,x) \Psi_t^u (s,x)\mathrm dx - \int_{\dbR^n}   \Phi(x)  \Psi_t^u (T,x)  \mathrm dx\\
\ns\ds=-   \int_s^T \int_{\dbR^n}\( \nabla_x W (r,x)^\top a(r,x )  \nabla_x \Psi_t^u (r,x)-  W (r,x) \mbox{div}  [A  (r,x   )\Psi_t^u (r,x)] \)\mathrm dx\mathrm dr\\
\ns\ds \q  +  \int_s^T \int_{\dbR^n} \sup\limits_{u\in U} \big[  f \big(r,x, W (r,x),\si ^\top(r,x ) \nabla_x  W (r,x),u  \big) +b(r,x,u  )\cd\nabla_xW (r,x) \big]   \cd\Psi_t^u (r,x)\mathrm dx\mathrm dr\\
\ns\ds\q + \int_s^T \int_{\dbR^n} \Psi_t^u (r,x) {\bf 1}_{\{W=h\}} (r,x) \mathrm d\k(r,x)  .
 \ea$$
 (Recall the definition of $ \Psi_t^u $ in \eqref{Psi-tu}).
\el

 The proof is an adaptation of the random test function argument of Bally and
Matoussi \cite[Proposition 2.3]{BM-2001}.  Since the regularity assumptions
on $b$ are uniform with respect to $u$ and the diffusion coefficient
$\sigma$ is independent of the control, the stochastic flow estimates and
the polygonal approximation argument used in \cite{BM-2001} remain valid
without essential changes. Hence the stated identity follows from the same
argument as in \cite[Proposition 2.3]{BM-2001}.

 \ss

Now we state the uniqueness result in the class of Sobolev weak solutions
satisfying the flow representation.

\bt\label{Unique}\sl
%Under the conditions {\bf(A1$'$)}, {\bf (A2)}, {\bf (A3)}  and   {\bf(ND)}.
Assume that $(\overline W,\overline \k)$ is a Sobolev solution of  the HJB equation \eqref{HJB} in the sense of Definition \ref{Def-weaksolution}.
Suppose
further that, for every $t\in[0,T]$ and $u(\cdot)\in\mathcal U^t_{t,T}$,
there exists some $\overline K^{t,x,u}_{\cdot}\in
\mathcal A^2_{\mathbb F^t}(t,T;\mathbb R)$ such that
\bel{kappa-wt-k}
 \int_{\dbR^n}\int_t^T\f(s,\hat X_s^{t,x,u} )J^{\hat X}_s(t,x)\psi(s,x){\bf 1}_{\{\overline W=h\}}(s,x) \mathrm d\overline \k(s,x) =  \int_{\dbR^n}\int_t^T\f(s,x ) \psi(s,X_s^{t,x,u})  \mathrm d\overline K_s^{t,x,u}   \mathrm d x ,
 \ee
 for all   bounded   measurable functions $\f,\ \psi:[0,T]\times\dbR^n\to \dbR^+  $, and  $u(\cd)\in \cU_{t,T}^t$.
 Then, $\overline W(\cd,\cd)= W(\cd,\cd)$, $\overline \k=  \k $.

 %In other words, there is a unique Randon regular measure with support $\{W=h\}$
%which satisfies \eqref{kappa-wt-k}.
\et

% \br{}\sl
% For the Sobolev solution discussed in Theorem \ref{Th-k}, the relation \eqref{kappa-wt-k}  holds true.
% \er

\begin{proof}
Fix $t\in[0,T]$.  By Lemma  \ref{Le-Uni},
for every  $\phi \in C^{\i}_{c}(\dbR^n;\dbR )$,    $u(\cdot)\in\mathcal U^t_{t,T}$ and $s\in [t,T],$   we have
  \bel{equ-0-s}\ba{ll}
\ds\int_s^T  \int_{\dbR^n}  \overline W (r,x)\mathrm d\Psi_t^u(r,x) \mathrm dx + \int_{\dbR^n}\overline W(s,x)\Psi_t^u(s,x)\mathrm dx -   \int_{\dbR^n}   \Phi(x)   \Psi_t^u(T,x)  \mathrm dx\\
  \ns\ds=-\int_s^T \int_{\dbR^n}\( \nabla_x \overline W  (r,x)^\top a (r,x )  \nabla _x\Psi_t^u (r,x)- \overline W(r,x) \mbox{div}[   A (r,x ) \Psi_t^u (r,x)] \)\mathrm dx \mathrm dr\\
 \ns\ds\q+\int_s^T \int_{\dbR^n}\sup\limits_{v\in  U}\big[f   \big(r,x,\overline W   (r,x),\si^\top (r,x)\nabla_x \overline W  (r,x),v \big) + b(r,x,v ) \cd\nabla_x \overline W  (r,x)   \big]\Psi_t^u(r,x)\mathrm dx \mathrm dr\\
\ns\ds\q + \int_s^T \int_{\dbR^n} \Psi_t^u(r,x) {\bf 1}_{\{\overline W=h\}} (r,x) \mathrm d\overline \k(r,x)    \\
  %
%\ns\ds=  -\int_{\dbR^n}\( \nabla_x \wt W  (r,x)^\top a (r,x )  \nabla _x\Psi_t^u (r,x)- \wt W(r,x) \mbox{div}  ( A (r,x ) \Psi_t^u (r,x)) \)\mathrm dx\\
% %
% \ns\ds\q+\int_t^T\!\!\int_{\dbR^n} \[ b(r,x,u ) \nabla_x \wt W  (r,x)   +f   \big(t,x,\wt W   (r,x),\si^\top (r,x)\nabla_x \wt W  (r,x),u \big) \]\Psi_t^u(r,x)\mathrm dx \mathrm dr\\
% %
% %
%\ns\ds\q + \int_t^T \int_{\dbR^n} \Psi_t^u(r,x) {\bf 1}_{\{\wt W=h\}} (r,x) \mathrm d\wt \k(r,x) + \int_t^T \int_{\dbR^n}\L(r,x,u ) \Psi_t^u(r,x)   \mathrm d x \mathrm dr \\
%
\ns\ds= -\int_s^T \int_{\dbR^n}\( \nabla_x \overline W  (r,x)^\top a (r,x )  \nabla _x\Psi_t^u (r,x)-\overline W(r,x) \mbox{div}[    A  (r,x )) \Psi_t^u (r,x) ]\)\mathrm dx \mathrm dr\\
 \ns\ds\q+\int_s^T \int_{\dbR^n} \big[ f   \big(r,x,\overline W   (r,x),\si^\top (r,x)\nabla_x \overline W  (r,x),u _r\big) +b(r,x,u_r ) \cd\nabla_x \overline W  (r,x)   \big]\Psi_t^u(r,x)\mathrm dx \mathrm dr\\
\ns\ds\q + \int_s^T \int_{\dbR^n} \Psi_t^u(r,x) {\bf 1}_{\{\overline W=h\}} (r,x) \mathrm d\overline \k(r,x)  + \int_s^T \int_{\dbR^n}\bar\L(r,x,u_r ) \Psi_t^u(r,x)   \mathrm d x \mathrm dr  , \q P\mbox{-a.s.},
 \ea\ee
  where for $(r,x,u)\in [t,T]\times\dbR^n\times U$,
   $$\ba{ll}
  \ns\ds \bar\L(r,x,u ):=\sup\limits_{v\in  U} \L (r,x,\overline W  (r,x) , \nabla_x \overline W  (r,x) ,v)      -\L (r,x,\overline W  (r,x) , \nabla_x \overline W  (r,x) ,   u  )\ges 0   .\ea$$

 By using Lemma \ref{lem-1.1},
  we get
\bel{equ-9} \ba{ll}
 \ds  -\int_{\dbR^n} \int_s^T   \si^\top (r,x  )\nabla \overline W (r,x)  \Psi_t^u(r,x)\mathrm dB_r\mathrm  dx\\
\ns\ds=-\sum_{j=1}^n\sum_{i=1}^n\int_{\dbR^n} \int_s^T \frac{\partial }{\partial x_i}\overline W (r,x)\si_{ij}(r,x )\Psi_t^u(r,x)  \mathrm d(B_r)^j\mathrm dx\\
\ns\ds= \sum_{j=1}^n\sum_{i=1}^n\int_{\dbR^n}  \int_s^T  \overline W (r,x) \frac{\partial  }{\partial x_i}\(\si_{ij} (r,x ) \Psi_t^u(r,x)\)   \mathrm d(B_r)^j\mathrm dx\\
\ns\ds=\int_{\dbR^n}\int_s^T  \overline W(r,x)\cd \(\sum_{i,j=1}^n \frac{\partial^2}{\partial x_i\partial x_j}\big( a_{ij }(r,x )\Psi_t^u(r,x)\big)-
\sum_{i=1}^n
\frac{\partial}{\partial x_i}
\left(b_i(r,x,u_r)\Psi_t^u(r,x)\right)\)\mathrm dr \mathrm dx\\
\ns\ds \q-\int_{\dbR^n}\int_s^T\overline  W (r,x)   \mathrm d\Psi_t^u(r,x)   \mathrm dx\\
%
%\ns\ds= -\int_{\dbR^n}\int_t^T  \cL_r^{u}\wt W (r,x)\cd \Psi_t^u(r,x)  \mathrm dr\mathrm dx-\int_{\dbR^n}\int_t^T\wt W (r,x) \mathrm d\Psi_t^u(r,x) \mathrm dx\\
%%
\ns\ds=  -\int_{\dbR^n}\int_s^T  \(\nabla_x \overline   W (r,x)^\top a (r,x )  \nabla_x \Psi_t^u (r,x)-\overline   W (r,x) \mbox{div}\big[  A  (r,x ))  \Psi_t^u(r,x)\big]\) \mathrm dr\mathrm dx\\
\ns\ds\q +\int_{\dbR^n}\int_s^T b(r,x,u_r)  \cd \nabla_x \overline   W (r,x) \Psi_t^u(r,x) \mathrm dr\mathrm dx-\int_{\dbR^n}\int_s^T\overline W (r,x) \mathrm d\Psi_t^u(r,x) \mathrm dx,\q P\mbox{-a.s.}
\ea\ee
Therefore, \eqref{equ-0-s} becomes
$$\ba{ll}
\ds \int_{\dbR^n}  \overline W(s,x) \Psi_t^u (s,x) \mathrm dx-  \int_{\dbR^n} \! \F(x)\Psi_t^u (T,x) \mathrm dx   \\
\ns\ds =  \int_s^T \!\int_{\dbR^n}  f^\prime  \big(r,x,\overline W(r,x),\si (r,x ) ^\top\nabla_x \overline W(r,x),u _r\big)  \Psi_t^u(r,x) \mathrm dx\mathrm dr \\
\ds\q  -\int_{\dbR^n} \int_s^T   \si (r,x  )^\top\nabla_x \overline W (r,x) \Psi_t^u(r,x)\mathrm  dB_r \mathrm dx+ \int_s^T \int_{\dbR^n} \Psi_t^u(r,x) {\bf 1}_{\{\overline W=h\}} (r,x) \mathrm d\overline \k(r,x),
 \ea$$
where $f^\prime  \big(r,x,y,z, u\big):=f   \big(r,x,y,z, u\big)+ \bar\L(r,x,u)$, $(r,x,y,z, u)\in[0,T]\times\dbR^n\times\dbR\times\dbR^n\times U$.
  By using the method of variable transformation (refer  to \eqref{change}), \eqref{Psi-tu}  and \eqref{kappa-wt-k}, we get
   $$\begin{aligned}
\ds & \int_{\dbR^n} \overline W(s,X_s^{t,x,u})  \phi(x)\mathrm   dx  = \int_{\dbR^n}  \F(X_T^{t,x,u}) \phi(x) \mathrm  dx\\
\ns\ds& \   + \int_{\dbR^n}\int_s^T    f^\prime(r,X_r^{t,x,u},\overline W(r,X_r^{t,x,u}), \si^\top(r,X_r^{t,x,u} ) \nabla _x\overline  W(r,X_r^{t,x,u}),u_r)\mathrm dr  \phi(x) \mathrm  dx\\
\ns\ds&\  -  \int_{\dbR^n} \int_s^T \si ^\top(r,X_r^{t,x,u} ) \nabla_x \overline W (r,X_r^{t,x,u}) \mathrm dB_r  \phi(x) \mathrm  dx+\int_{\dbR^n}  \int_s^T   \mathrm d\overline K_r^{t,x,u}    \phi(x) \mathrm  dx,\ P \mbox{-a.s.}
 \end{aligned}$$
 Due to   the arbitrariness of  the function $\phi\in C^{\i}_c ( \dbR^n;\dbR )$  in the above equality,   for  all  $t\in[0,T]$,     $u(\cd)\in\cU^t_{t,T}$ and $s\in [t,T],$ we get
    \bel{equ-0-5}\begin{aligned}
\ds & \overline W(s,X_s^{t,x,u})= \F(X_T^{t,x,u})  +\int_s^T f ^\prime(r,X_r^{t,x,u},\overline W(r,X_r^{t,x,u}),
 \si^\top(r,X_r^{t,x,u} ) \nabla_x \overline  W(r,X_r^{t,x,u}),u_r ) \mathrm dr \\
 \ds&\qq\qq -  \int_s^T   \si^\top(r,X_r^{t,x,u}  )\nabla_x \overline W (r,X_r^{t,x,u})\mathrm dB_r + \overline  K_T^{t,x,u}-\overline  K_s^{t,x,u},\q  x\in\dbR^n.
%
% \ds  & \ges \F(X_T^{t,x,u})  \\
% %
% \ds&\ +\int_t^T f^k(r,X_r^{t,x,u},\wt W(r,X_r^{t,x,u}),
% \si^\top(r,X_r^{t,x,u} )  \nabla_x \wt W(r,X_r^{t,x,u}),u(r,X_r^{t,x,u}))\mathrm dr \\
%%
% \ds&  \
% -  \int_t^T   \si^\top(r,X_r^{t,x,u} ) \nabla_x \wt W (r,X_r^{t,x,u})\mathrm dB_r,\ P\mbox{-a.s.}
 %
 \end{aligned}\ee
%%
%where $ \ds\overline \dbK_s^{t,x,u}  :=\int_t^s   {\bf 1}_{\{\overline W=h\}} (r,X_r^{t,x,u})    \mathrm d\overline K_r^{t,x,u} $, $s\in[t,T]$.

Moreover, by using \eqref{kappa-wt-k}  we obtain
\bel{Con-0}\ba{ll}
\ns\ds
   \int_{\dbR^n}\int_t^T ( \overline W(r,X_r^{t,x,u})-h(r,X_r^{t,x,u}))  \mathrm d\overline K_r^{t,x,u} \mathrm d x\\
   %
%   \ns\ds =\int_{\dbR^n}\int_t^T ( \overline W(s,X_s^{t,x,u})-h(s,X_s^{t,x,u}))   {\bf 1}_{\{\overline W=h\}} (s,X_s^{t,x,u})    \mathrm d\overline K_s^{t,x,u}\mathrm d x\\
%   %
   \ns\ds =\int_{\dbR^n}\int_t^T (\overline W(r,x)-h(r,x)){\bf 1}_{\{\overline W=h\}}(r,x)J^{\hat X}_r(t,x) \mathrm d\overline \k(r,x) =0.
\ea\ee
Combined with $\overline W(\cd,\cd)\ges h(\cd,\cd)$, we see that $(\overline W(\cd,X_\cd^{t,x,u}),\si^\top(\cd,X_\cd^{t,x,u}  )\nabla_x\overline W (\cd,X_\cd^{t,x,u}) ,\overline K_\cd^{t,x,u}) $ is the unique triple satisfying RBSDE \eqref{RBSDE-1}  with the driver $f^\prime$.

By observing that   $f^\prime\ges f$ and
applying the comparison theorem of RBSDEs,  for all $(t,x)\in[0,T]\times\dbR^n$, $u(\cd)\in\cU^t_{t,T}$,  we get
 \bel{J-11}
\overline W(t,x)\ges Y_t^{ t,x,u}  .
\ee

%Due to $\dbU\subseteq\cA$, for any $u\in \dbU, $ we also have
%%
%\bel{J-11}
%\wt W(t,x)\ges  Y_t^{t,x,u},\q (t,x)\in[0,T]\times\dbR^n.
%\ee

\ss

On the other hand, since $U$ is compact and, for every $(r,x,y,p)$,    $\Lambda(r,x,y,p,\cd) $  is continuous on $U$, the measurable selection theorem yields that there exits a Borel measurable selector     $ \mathbbm{u} :[0,T]\times\dbR^n\times\dbR \times\dbR^n\to U $  such that
\bel{wt-u}\ba{ll}
 \ns\ds  \mathbbm{  u} (r,x,y,p)\in\argmax_{u\in U }\{\L (r,x,y,p,u) \}  ,\ (r,x,y,p)\in [0,T]\times\dbR^n\times\dbR \times\dbR^n.\ea\ee
In this case, $ \bar\L(r,x,\mathbbm{ u}(r,x,  \overline W  (r,x), \nabla_x \overline W  (r,x) )=0 $, $(r,x)\in[0,T]\times\dbR^n$.

 Setting $\mathbbm{\bar u}(r,x) :=\mathbbm{ u}(r,x,\overline W  (r,x), \nabla_x \overline  W  (r,x))$, $(r,x)\in [0,T]\times  \dbR^n $, we consider  the following SDE
 \be\label{SDE-c-wt-u}\left\{\ba{ll}
 \ds\!\!\!  \mathrm   dX_s
=b\big(s,X_s  ,\mathbbm{\bar u}  (s,X_s  )\big)\mathrm  ds
+\sigma \big(s, X_s    \big)\mathrm  dB_s,\q s\in [t,T],\\
 \ds\!\!\!  X_t =x.
\ea\right.
\ee
According to  Theorem 1 of \cite{V-1981},  under our conditions, \eqref{SDE-c-wt-u} admits the unique strong solution denoted by  $X_\cd^{t,x,\mathbbm{\bar u} }$.  Moreover,  $  \mathbbm{\bar u} (\cd,X_\cd^{t,x,\mathbbm{\bar u}}), $  is an admissible control.

  Therefore,  taking $  u_r=\mathbbm{\bar u} (r,X_r^{t,x,\mathbbm{\bar u}})$, $r\in[t,T]$
 in \eqref{equ-0-5} and  \eqref{Con-0}, we get
  \bel{equ-0-6}\begin{aligned}
\ds & \overline W(s,X_s^{t,x,\mathbbm{\bar u}})=  \F(X_T^{t,x,\mathbbm{\bar u}})+ \overline K_T^{t,x,\mathbbm{\bar u}}-\overline K_s^{t,x,\mathbbm{\bar u}} \\
\ds&+\int_s^T f  (r,X_r^{t,x,\mathbbm{\bar u}},\overline W(r,X_r^{t,x,\mathbbm{\bar u}}),
 \si^\top(r,X_r^{t,x,\mathbbm{\bar u}} ) \nabla_x \overline W(r,X_r^{t,x,\mathbbm{\bar u}}),\mathbbm{\bar u}(r,X_r^{t,x,\mathbbm{\bar u}}) )\mathrm dr \\
 \ds& \ -  \int_s^T   \si^\top(r,X_r^{t,x,\mathbbm{\bar u}}  )\nabla_x \overline W (r,X_r^{t,x,\mathbbm{\bar u}})\mathrm dB_r,\q s\in[t,T],
 \end{aligned}\ee
and  \bel{wt-0} \ds
   \int_{\dbR^n}\int_t^T (\overline W(r,X_r^{t,x,\mathbbm{\bar u}})-h(r,X_r^{t,x,\mathbbm{\bar u}}))  \mathrm d\overline K_r^{t,x,\mathbbm{\bar u}} \mathrm d x  =0.
\ee
%  , i.e.,
%%
% $(\Omega^\epsilon, \mathcal{F}^\epsilon, \dbF^\epsilon, P^\epsilon, B^\epsilon) $  such that an $\dbF^\epsilon$-adapted continuous process $X^{t,x,u_m^\epsilon   }$ satisfies \eqref{SDE-1-u}.
%
%
Considering RBSDE \eqref{RBSDE-1} with the control process $\mathbbm{\bar u} (\cd,X_\cd^{t,x,\mathbbm{\bar u}})$,  we get $\overline W(t,x)=  Y_t^{t,x,\mathbbm{\bar u}} $  from the uniqueness of the solution of RBSDE.
Combined with \eqref{J-11},  for  $(t,x)\in[0,T]\times \dbR^n$, we have
$$\overline W(t,x)= \sup\limits_{u(\cd) \in\cU^t_{ t,T}}Y_t^{t,x,u} = W(t,x) .$$

%That is,  the another Sobolev solution $\wt W(\cd,\cd)$ of \eqref{HJB}  is in fact  the value function of our control problem with reflection  (in Section 2.1) .
% Therefore  $W(\cd,\cd)=\wt W(\cd,\cd)$.
%Therefore, the uniqueness of the Sobolev solution  of \eqref{HJB} is proved.

 %

%That is,  the another Sobolev solution $\wt W(\cd,\cd)$ of \eqref{HJB}  is in fact  the value function of our control problem with reflection  (in Section 2.1) .
% Therefore  $W(\cd,\cd)=\wt W(\cd,\cd)$.
%Therefore, the uniqueness of the Sobolev solution  of \eqref{HJB} is proved.

Next, we show $\k=\bar \k$.   Using
$W=\overline W$ and $\ds\int_t^\cd\bar\L(r,X_r^{t,x,u},u_r )\mathrm  dr   =\widehat A_\cd^{t,x,u}$ in \eqref{hY-h-V},   equation \eqref{equ-0-5} becomes
 \bel{equ-0-5-1}\begin{aligned}
\ds &  W(t,x)= \F(X_T^{t,x,u}) +\int_t^T f  (r,X_r^{t,x,u}, W(r,X_r^{t,x,u}),
 \si^\top(r,X_r^{t,x,u} ) \nabla_x   W(r,X_r^{t,x,u}),u_r ) \mathrm dr \\
 \ds&\qq\qq -  \int_t^T   \si^\top(r,X_r^{t,x,u}  )\nabla_x W (r,X_r^{t,x,u})\mathrm dB_r+ \overline K_T^{t,x,u} +\widehat A_T^{t,x,u} .
 \end{aligned}\ee
According to   Proposition  \ref{Pro-2.3}, we get
$  \overline K ^{t,x,u}_\cd =\h K _\cd ^{t,x,u} ,$   $P$-a.s.

From \eqref{kappa-1} and  \eqref{kappa-wt-k}, we have
$$ \ba{ll}
 \ns\ds \int_{\dbR^n}\int_t^T\Psi_t^{u}(s,x){\bf 1}_{\{\overline W=h\}}(s,x) \mathrm d\overline \k(s,x) =  \int_{\dbR^n}\int_t^T\phi (x) {\bf 1}_{\{\overline W=h\}}(s,X_s^{t,x,u})  \mathrm d\overline K_s^{t,x,u}   \mathrm d x   \\
 \ns\ds =  \int_{\dbR^n}\int_t^T\phi (x)  \mathrm d\overline  K_s^{t,x,u}   \mathrm d x=  \int_{\dbR^n}\int_t^T\phi (x)  \mathrm d  \h K_s^{t,x,u}  \mathrm d x = \int_{\dbR^n}\int_t^T\Psi_t^{u}(s,x){\bf 1}_{\{  W=h\}}(s,x) \mathrm d  \k(s,x) .
\ea $$
Thus,
$
\mathbf 1_{\{\overline W=h\}}\mathrm d\overline\kappa
=
\mathbf 1_{\{W=h\}}\mathrm d\kappa .
$
Since $W=\overline W$, the two contact sets coincide. Moreover, by
Definition \ref{Def-weaksolution},
$$
\mathrm d\overline\kappa
=
\mathbf 1_{\{\overline W=h\}}\mathrm d\overline\kappa
=
\mathbf 1_{\{W=h\}}\mathrm d\kappa
=
\mathrm d\kappa .
$$
Therefore, $\overline\kappa=\kappa$. This completes the proof.
\end{proof}

Finally, we present an example to illustrate our theoretical result. For simplicity, we take the state dimension to be one.

 \begin{example}\sl
Let $U=[-1,2]$. Set $$
\eta(s):=\(s-\frac{T}{2}\)^+,\q  \ell(s):= \(\frac{T}{2}-s\)^+ ,
 \q s\in [0,T].$$
For any initial pair $(t,x)\in[0,T]\times\mathbb R$,
consider the controlled state equation
\bel{VEP-SDE}
\left\{\2n
\begin{aligned}
&\mathrm dX_s
 =
u_s\mathrm ds+\mathrm dB_s,\qquad s\in[t,T],\\
&X_t  =x,
\end{aligned}
\right.
\ee
and the following   RBSDE,
\bel{VEP-RBSDE}
 \left\{
  \ba{ll}
  \ds\!\!\! Y_s=\Phi(X_T)+\int_s^Tf(r,X_r ,Y_r ,Z_r )\mathrm dr+(K_T-K_s)-\int_s^T Z_r\mathrm dB_r,\q s\in [t,T],\\
  \ns\ds\!\!\! Y_s\ges h(s,X_s),\q \ae s\in [t,T],\\
  \ns\ds\!\!\! \int_t^T \big( Y_r-h(r,X_r) \big) \mathrm dK_r=0,
  \ea
 \right.
\ee
where  $
\Phi(x) =\left(\frac{T}{2}\right)^3-\frac12(1+\tanh x),
$   $
h(s,x) =-\frac12(1+\tanh x)
$, and
$$
\begin{aligned}
f(s,x,y,z)
& =
-3\eta^2(s)-\ell^3(s)
-\frac12\operatorname{sech}^2x(1+\tanh x)
+
\tanh y
-\tanh\(
\eta^3(s)-\frac12(1+\tanh x)
\)
  \\
&\quad
+
\tanh z
-\tanh\(
-\frac12\operatorname{sech}^2x
\),\qq (s,x,y,z)\in [0,T]\times \dbR\times \dbR\times \dbR.
\end{aligned}
$$
It is straightforward to verify that the above coefficients satisfy the standing assumptions. Hence   \eqref{VEP-SDE} and \eqref{VEP-RBSDE} are well-posed.

For $(t,x)\in[0,T]\times\dbR$, define   the cost functional  by $J(t,x;u(\cd)):=Y_t.$
The control problem is to maximize $J(t,x;u(\cdot))$ over all
$U$-valued $\mathbb F$-progressively measurable controls $u(\cdot)$.
We denote the corresponding value function by $V(\cdot,\cdot)$.

We introduce the candidate value function and the measure
$$
W(t,x):=\eta^3(t)-\frac12(1+\tanh x),
\qquad (t,x)\in[0,T]\times\mathbb R,
$$
and
 $
\mathrm d\kappa(t,x):=\ell^3(t)\mathrm dt\mathrm dx.
$
A direct calculation gives
\bel{Ex-W-tx}
W_t(t,x)=3\eta^2(t),
\qquad
W_x(t,x)=-\frac12\operatorname{sech}^2x,
\qquad
W_{xx}(t,x)=\operatorname{sech}^2x \tanh x.
\ee

(i) We first show that $W$ is the value function of the above control
problem, namely,
$
V(t,x) =W(t,x),
$ $ (t,x)\in[0,T]\times\mathbb R.
$
  For any admissible
control $u(\cdot)$, set
$$
\bar Y_s^{t,x,u}:=W(s,X_s^{t,x,u}),
\qquad
\bar Z_s^{t,x,u}:=W_x(s,X_s^{t,x,u}),
\qq
\bar K_s^{t,x,u}:=\int_t^s\ell^3(r)\mathrm dr,\quad s\in[t,T].
$$
By It\^o's formula and the definition of $f$, we get
$$
\begin{aligned}
\mathrm d\bar Y_s^{t,x,u}
&=
\[
W_t(s,X_s^{t,x,u})
+\frac12W_{xx}(s,X_s^{t,x,u})
+u_sW_x(s,X_s^{t,x,u})
\]\mathrm ds
+\bar Z_s^{t,x,u}\mathrm dB_s \\
&=
-\big[f(s,X_s^{t,x,u},\bar Y_s^{t,x,u},\bar Z_s^{t,x,u} )+\lambda(s)\big]\mathrm ds
-\mathrm d\bar K_s^{t,x,u}
+\bar Z_s^{t,x,u}\mathrm dB_s,
\end{aligned}
$$
where
$$
\l_s
:=
\sup_{v\in[-1,2]}vW_x(s,X_s^{t,x,u})
-u_sW_x(s,X_s^{t,x,u}) ,\q s\in [t,T].
$$
Since $\l(\cd)\ges 0$, the comparison theorem for reflected BSDEs
yields
$
Y_t^{t,x,u}\les \bar  Y_t^{t,x,u}=W(t,x).
$
Thus
$
J(t,x;u(\cdot))\les W(t,x),
$ $ u(\cdot)\in\mathcal U_{t,T}.
$
So, we obtain
$
V(t,x)\les W(t,x),
$ $(t,x)\in[0,T]\times\mathbb R.
$

On the other hand, since
$
W_x(t,x) \les0,
$
we have
$\ds
\sup_{v\in[-1,2]}vW_x(t,x)=-W_x(t,x),
$
and the supremum is attained at $v=-1$. Hence, for the admissible control
$
\overline u_s\equiv -1,$ $ s\in[t,T],
$
we have
$
A_s^{t,x,\overline u}=0,$ $ s\in[t,T].
$
Moreover,
$$
\bar Y_s^{t,x,\bar u}=W(s,X_s^{t,x,\bar u}),
\qquad
\bar Z_s^{t,x,\bar u}=W_x(s,X_s^{t,x,\bar u}),
\qquad
\bar K_s^{t,x,\bar u}=\int_t^s\ell^3(r)\mathrm dr
$$
satisfy the reflected BSDE \eqref{VEP-RBSDE}. Hence
$
J(t,x;\bar u)=Y_t^{t,x,\bar u}=W(t,x).
$
It follows that
$
V(t,x)\ges W(t,x).
$
Combining the two inequalities, we obtain
$$
V(t,x)=W(t,x),
\qquad (t,x)\in[0,T]\times\mathbb R.
$$

(ii) We now verify that $(W,\kappa)$
is a Sobolev weak solution of the following HJB obstacle problem in the sense of  Definition \ref{Def-weaksolution}
\bel{Ex-HJB}
\left\{\2n
\begin{aligned}
&\min\Big\{
 W(t,x)-h(t,x),\\
&-\frac{\partial W}{\partial t}(t,x)
-\sup_{u\in[-1,2]}
\(
\frac12 W_{xx}(t,x)+uW_x(t,x)
+f(t,x,W(t,x),W_x(t,x) )
\)
\Big\}=0,\\
&W(T,x)=\Phi(x).
\end{aligned}
\right.
\ee

Note \eqref{Ex-W-tx}, it is clear that
$W\in \sW_x^1$, $W\ges h$, and $W(T,x)=\Phi(x)$, $x\in\dbR$.
Since $\ell(t)>0$ only for $t<T/2$, while $W(t,x)=h(t,x)$ for
$t\les T/2$, we have
$
\mathrm d\kappa(t,x)=\mathbf 1_{\{W=h\}}(t,x)\mathrm d\kappa(t,x).
$
Moreover,
$$
\int_0^T\int_{\mathbb R}\rho(x)\mathrm d\kappa(t,x)
=
\int_0^{T/2}\ell^3(t)\mathrm dt\int_{\mathbb R}\rho(x)\mathrm dx
<\infty.
$$

It remains to check the weak formulation (iii). For any
$\phi\in C_c^{1,\infty}([0,T]\times\mathbb R;\mathbb R)$ and $t\in[0,T]$,
using $W(T,x)=\Phi(x)$ and integration by parts in time, the left-hand side of the weak formulation \eqref{equ-0} is
$$ \begin{aligned} &\int_t^T\int_{\mathbb R} W(r,x)\frac{\partial\phi}{\partial r}(r,x)\mathrm dx\mathrm dr + \int_{\mathbb R}W(t,x)\phi(t,x)\mathrm dx - \int_{\mathbb R}\Phi(x)\phi(T,x)\mathrm dx  = -\int_t^T\int_{\mathbb R} W_t(r,x)\phi(r,x)\mathrm dx\mathrm dr. \end{aligned} $$
Since $\sigma=1$, we have $a=1/2$ and $A=0$, and  the definition of $f$,
$$
\frac12W_{xx}(r,x)
+
\sup_{u\in[-1,2]}
\left\{
uW_x(r,x)+f(r,x,W(r,x),W_x(r,x) )
\right\}
=
-W_t(r,x)-\ell^3(r).
$$
Using integration by parts in the spatial variable and the compact support of $\phi$ in $x$,  the right-hand side of the weak formulation of \eqref{equ-0} is
$$
\begin{aligned}
& -\int_t^T\int_{\mathbb R}\frac12 W_x(r,x)\phi_x(r,x)\mathrm dx\mathrm dr
+
\int_t^T\int_{\mathbb R}
\sup_{u\in[-1,2]}
\left\{
f(r,x,W,W_x,u)+uW_x
\right\}\phi(r,x)\mathrm dx\mathrm dr  \\
&\quad
+
\int_t^T\int_{\mathbb R}\phi(r,x)\mathbf 1_{\{W=h\}}(r,x)\mathrm d\kappa(r,x)=
-\int_t^T\int_{\mathbb R}W_t(r,x)\phi(r,x)\mathrm dx\mathrm dr.
\end{aligned}
$$
This coincides with the left-hand side. Hence condition {\rm (iii)} in Definition 4.1 holds. Consequently, $(W,\kappa)$ is a Sobolev weak solution of the HJB equation with obstacle \eqref{Ex-HJB}.

\end{example}

%\begin{example}\label{example} \sl
  %

%

\end{document}